%% file: main.tex
\documentclass[11pt, reqno, a4paper]{amsart}
\usepackage[a4paper, margin=2.5cm]{geometry}
\usepackage{amsmath, amssymb, amsthm, mathtools}
\usepackage{physics}      
\usepackage{bm}
\usepackage{dsfont}       
\usepackage{graphicx, microtype, placeins, enumitem}
\usepackage{xcolor, tikz, pgfplots, subcaption}
\pgfplotsset{compat=1.18}
\usepackage[foot]{amsaddr}

\usetikzlibrary{calc,arrows.meta}
\usetikzlibrary{decorations.pathreplacing,shapes.geometric,positioning}

\definecolor{ominus}{HTML}{1D9E75}
\definecolor{oplus}{HTML}{D85A30}
\definecolor{magink}{HTML}{162833}
\definecolor{magmuted}{HTML}{465764}
\definecolor{magcool}{HTML}{244E70}
\definecolor{magwarm}{HTML}{E9A14B}
\definecolor{magmid}{HTML}{5A8BB0}
\definecolor{maglow}{HTML}{D98A3A}
\definecolor{maglam3}{HTML}{9FB1BC}
\definecolor{maggrid}{HTML}{E6E8EA}
\definecolor{magrust}{HTML}{A83B24}
\definecolor{oiSky}{HTML}{56B4E9}\definecolor{oiOrange}{HTML}{E69F00}
\definecolor{tolOlive}{HTML}{999933}
\definecolor{oiGreen}{HTML}{009E73}
\definecolor{oiBlue}{HTML}{0072B2}\definecolor{oiPurple}{HTML}{CC79A7}

\newcommand{\R}{\mathbb{R}}
\newcommand{\T}{\mathbb{T}}
\newcommand{\1}{\mathds{1}}     
\newcommand{\eps}{\varepsilon}
\renewcommand{\P}{\mathcal{P}}  
\newcommand{\K}{\mathcal{K}}    
\newcommand{\Aa}{\mathcal{A}}
\newcommand{\Ll}{\mathcal{L}}
\newcommand{\Rr}{\mathcal{R}}
\newcommand{\Qq}{\mathcal{Q}}
\newcommand{\Jj}{\Sigma_J}
\newcommand{\E}{\mathcal{E}}   
\newcommand{\X}{\mathcal{X}}    
\newcommand{\Y}{\mathcal{Y}}    
\AddToHook{begindocument/end}{%
  \let\textH\H
  \renewcommand{\H}{\TextOrMath{\textH}{\mathcal{H}}} 
  \let\textd\d
  \renewcommand{\d}{\TextOrMath{\textd}{\mathop{}\!\mathrm{d}}}
  \let\textb\b
  \renewcommand{\b}[1]{\TextOrMath{\textb{#1}}{{\bm{#1}}}}
}
\DeclareMathOperator*{\argmin}{arg\,min}
\DeclareMathOperator{\diam}{diam}
\DeclareMathOperator{\dist}{dist}
\DeclareMathOperator{\inter}{int}
\DeclareMathOperator{\diag}{diag}
\DeclareMathOperator{\supp}{supp}
\DeclareMathOperator{\adj}{adj}
\DeclareMathOperator{\prox}{prox}
\newcommand{\set}[1]{\left\{ #1 \right\}}
\newcommand{\tl}[1]{\widetilde{#1}}
\newcommand{\contr}{\mathbin{\vcentcolon}}

\usepackage[colorlinks=true, linkcolor=blue, urlcolor=blue!30!black,
            citecolor=green!50!black, bookmarks=false]{hyperref}
\usepackage{cleveref}
\newcommand{\crefpart}[2]{\hyperref[#2]{\Cref*{#1}\ref*{#2}}}
\usepackage{aliascnt}

\newcommand{\sharedtheorem}[2]{%
  \newaliascnt{#1}{theorem}%
  \newtheorem{#1}[#1]{#2}%
  \aliascntresetthe{#1}%
  \counterwithin*{#1}{section}}

\theoremstyle{plain}
\newtheorem{maintheorem}{Theorem}

\sharedtheorem{lemma}{Lemma}
\sharedtheorem{prop}{Proposition}
\sharedtheorem{cor}{Corollary}

\theoremstyle{definition}
\sharedtheorem{example}{Example}

\newtheorem*{assumption*}{\protect\assumptiontag}
\newcommand{\assumptiontag}{}
\makeatletter
\newenvironment{assumption}[1]
  {\renewcommand{\assumptiontag}{(#1)}\begin{assumption*}\phantomsection
   \protected@edef\@currentlabel{(#1)}%
   \protected@edef\cref@currentlabel{[assumption][1][]\@currentlabel}}
  {\end{assumption*}}
\makeatother

\theoremstyle{remark}
\sharedtheorem{rmk}{Remark}
\AddToHook{env/rmk/end}{\begingroup\qed\endgroup}
\AddToHook{env/example/end}{\begingroup\qed\endgroup}
\AddToHook{env/assumption/end}{\begingroup\qed\endgroup}

\crefname{maintheorem}{theorem}{theorems}
\Crefname{maintheorem}{Theorem}{Theorems}
\crefname{theorem}{theorem}{theorems}
\Crefname{theorem}{Theorem}{Theorems}
\crefname{lemma}{lemma}{lemmas}
\Crefname{lemma}{Lemma}{Lemmas}
\crefname{prop}{proposition}{propositions}
\Crefname{prop}{Proposition}{Propositions}
\crefname{cor}{corollary}{corollaries}
\Crefname{cor}{Corollary}{Corollaries}
\crefname{example}{example}{examples}
\Crefname{example}{Example}{Examples}
\crefname{rmk}{remark}{remarks}
\Crefname{rmk}{Remark}{Remarks}
\crefname{assumption}{assumption}{assumptions}
\Crefname{assumption}{Assumption}{Assumptions}

\title{Limits of Laguerre graph Laplacians and transport derivatives}
\author{Théo Lavier$^*$}
\address[*]{IMATH, Université de Toulon, France}
\email{theo.lavier@univ-tln.fr}

\author{Liam Llamazares-Elias$^\dagger$}
\address[$\dagger$]{Department of Mathematics and Statistics, Lancaster University, UK}
\email{l.llamazares@lancaster.ac.uk}


\date{}

\begin{document}

\begin{abstract}
In semi-discrete optimal transport, the negative Hessian of the Kantorovich functional is a weighted graph Laplacian on the Laguerre cells. For regular limiting transport, solutions and spectra of the mass-normalised Laplacian converge to those of the linearised Monge--Ampère Neumann operator as the discrete targets converge. For $C^1$ families of target densities, the limiting potential is $C^1$ into $L^2$, and the discrete parameter derivatives of potentials and averaged observations converge to their continuum limits. For transport onto separated target components, the limit energy gains an interface term weighted by the source density divided by the jump size. Experiments in 2D Monge--Ampère gravity illustrate the theory.
\end{abstract}

\maketitle

\input{sections/introduction}
\input{sections/setting}
\input{sections/fourestimates}
\input{sections/applications}
\input{sections/discontinuoustransport}

\section*{Acknowledgements}
Théo Lavier is supported by the Agence Nationale de la Recherche through the project SOCOT.
Liam Llamazares-Elias is supported by the Engineering and Physical Sciences Research Council through the Prob\_AI Hub.
The authors thank Guy Bouchitté, Thierry Champion, Nicolas Clozeau, and Beatrice Pelloni for helpful discussions.

\FloatBarrier
\clearpage
\appendix
\crefalias{section}{appendix}
\crefalias{subsection}{appendix}
\input{appendices/framework}
\input{appendices/liftedHessians}
\input{appendices/numerical_checks}
\FloatBarrier
\clearpage
\bibliographystyle{abbrv}
\bibliography{references}

\end{document}

%% file: sections/introduction.tex
\section{Introduction}\label{sec:introduction}

Semi-discrete optimal transport moves a source measure with a density onto finitely many target points, partitioning the source into Laguerre cells, one per target point, controlled by a weight vector. 
Many applications require the Jacobian of the cell masses with respect to the weights, which equals minus the Hessian of the Kantorovich functional. 
This matrix is the weighted Laplacian $L_N$ of the Laguerre adjacency graph, whose vertices are the cells and whose edges are their shared facets, and its kernel consists of the constant vectors. 
Solving linear systems with $L_N$ is central to damped Newton solvers for optimal transport \cite{Kitagawa:2019}, parameter differentiation of transport observations, semi-discrete schemes for the semi-geostrophic equations \cite{Bourne2022Semi-discreteEquations}, and cosmological $N$-body simulations \cite{Levy:2024}.

A concrete illustration is the evolution of large-scale mass in the Universe under \emph{Monge--Ampère gravity} \cite{Levy:2024}, where a uniform early-Universe density is transported onto $N$ point-mass galaxies and every inner Newton step solves a linear system with $L_N$ (\Cref{fig:intro-mag}). 
As gravity drains empty cosmic voids between filaments, the limiting transport map develops jump discontinuities or tears. 
Kitagawa, Mérigot and Thibert suggested comparing the Newton systems for large $N$ with the continuum Monge--Ampère equation \cite[Remark~1.3]{Kitagawa:2019}. 
This paper identifies the limiting Neumann operator and proves convergence of its solutions and spectrum as $N\to\infty$, both in the regular regime and for tears separating disjoint target components.
Tears with free ends, such as those along connected cosmic-web filaments, lie outside our hypotheses and remain open.

\input{figures/mag_cosmic_web_fig}

\subsection*{Related work}
We place our results in the context of semi-discrete Laplacians, finite-volume schemes, discontinuous transport maps, and transport differentiation.

\emph{Semi-discrete Laplacians and Poincaré inequalities.}
At fixed $N$, de Gournay, Kahn and Lebrat \cite{deGournay2019} and Kitagawa, Mérigot and Thibert \cite{Kitagawa:2019} differentiate semi-discrete transport. 
When every cell has mass at least $\delta>0$, Kitagawa, Mérigot and Thibert show that the Kantorovich functional is strongly concave on zero-sum weights with constant bounded below by a multiple of $\delta^3$ \cite[Theorem~5.1]{Kitagawa:2019}, and Bansil and Kitagawa \cite[Theorem~1.10]{Bansil:2022} bound weight changes in terms of cell-mass changes. 
Both bounds deteriorate as $N\to\infty$. 
To differentiate the weights in \Cref{lem:review-discrete-derivative}, we need only local invertibility of the cell-mass map, which follows because its Jacobian $L_N$ is invertible on zero-sum vectors by the Poincaré inequality (\Cref{lem:poincare}).

Mérigot, Delalande and Chazal \cite[Proposition~3.4]{Merigot:2020} proved an $N$-uniform Poincaré inequality for the mass-normalised Laplacian on a uniform source, and Delalande \cite[Proposition~2.4]{Delalande:2022} extended it to densities bounded above and below whenever every cell has positive mass. 
Our \Cref{lem:poincare} is therefore known up to a constant, and we add the compactness estimate (\Cref{lem:compactness}) from the same translation argument in \cite{Merigot:2020}.

At the continuum level, Delalande and Mérigot obtain our limiting energy by computing second derivatives of smooth strongly convex potentials \cite[Proposition~2.2 and Equation~(8)]{delalande2023quantitative}. Here we prove that the discrete graph minimisers converge globally on $\X$ to the minimiser of this continuum energy, including up to $\partial\X$.

\emph{Finite-volume methods and planar graphs.}
Viewing the Hessian of the Kantorovich functional as a finite-volume Laplacian on the Laguerre tessellation is standard in numerical practice \cite{DeGoes:2015,Levy:2022,Bourne2022Semi-discreteEquations}.
Classical finite-volume convergence proofs \cite{Eymard:2000,Droniou:2014} discretise a prescribed diffusion matrix $A$ on a mesh with one sampling point inside each cell, requiring segments between neighbouring points to align with the flux direction $A\vu{n}$ across a shared facet with unit normal $\vu{n}$.
Here the limiting diffusion matrix emerges from the transport map itself rather than being prescribed, and the natural sampling points, the target seeds pulled back by the inverse limiting transport map, need not lie inside their cells. 
Moreover, flux alignment holds only asymptotically, and we assume no shape regularity on the cells.

Basok, Chelkak, Laslier and Russkikh \cite[Theorems~1--2]{Basok2026} prove convergence of Dirichlet solutions and Green functions to a linearised Monge--Ampère equation on planar graphs where each interior vertex is a weighted average of its neighbours. 
For a uniform two-dimensional source, our graphs share this property at interior cells when vertices are placed at the seeds, and changing from target to source coordinates turns their limit energy into ours. 
Both results allow a merely measurable Hessian under two-sided bounds, while ours treats forced Neumann problems on the whole source domain with non-constant densities in every dimension.

\emph{Discontinuous optimal transport.}
Kitagawa and McCann \cite{Kitagawa:2019b} establish the structure and regularity of transport discontinuities under assumptions on the target components. 
We instead assume regular transport onto each target component, deduce the geometry of the jump set, and identify how the transport jump couples the two sides in the limit.

\emph{Differentiation and statistical stability.}
For smooth domains and densities at the continuum level, Caja-Lopez, Delgadino and Kitagawa \cite[Theorem~1.5]{CajaLopez2026} and González-Sanz and Sheng \cite[Theorem~3.2]{GonzalezSanzSheng2024} differentiate the Brenier potential with respect to the target density, showing that its derivative solves the linearised Monge--Ampère equation forced by the target log-density derivative evaluated along the transport map. 
Neither paper treats semi-discrete approximations. 
We prove uniform convergence of the discrete parameter derivatives on compact parameter sets, which in the limit also shows that the continuum potential is $C^1$ into $L^2(\mu)$ without requiring a smooth domain.

González-Sanz, Mordant and Sheng \cite[Proposition~4.1 and Theorem~2.4]{GonzalezMordantSheng2026} obtain asymptotic expansions and fluctuation limits for empirical targets through the same operator. 
Because a small approximation error in the potential does not control its parameter derivative, their expansion does not yield convergence of discrete parameter derivatives. 
Conversely, their empirical perturbations are signed measures with atoms, which lie outside our $L^2$-weakly convergent forcing data. 
At fixed $N$, the covariance in the central limit theorem of del Barrio, González-Sanz and Loubes \cite[Theorem~4.2]{DelBarrio:2024} involves the inverse of $L_N$ on the orthogonal complement of the constants. See also Sadhu, Goldfeld and Kato \cite{sadhu2024stability} for linear map functionals.

\subsection*{Our results}

The source measure $\mu$ has a continuous positive density on a convex body, and the discrete targets lie in a fixed compact set and converge narrowly. 
We impose no uniform lower bound on cell masses or seed separation, and no restriction on cell shapes.
\begin{itemize}[leftmargin=1.5em, itemsep=4pt]
    \item \emph{Regular transport (\Cref{thm:main} and \Cref{cor:euclidean-spectrum}).} When the limiting Brenier potential $\varphi$ has distributional Hessian $H=D^2\varphi$ bounded above and below by positive multiples of the identity, Assumption~\ref{hyp:R}, the solutions, eigenvalues, and projections across spectral gaps of the mass-normalised graph operator converge to those of the linearised Monge--Ampère Neumann operator with diffusion matrix $H^{-1}$. For $N$ equal masses, the smallest positive Euclidean eigenvalue of $L_N$ satisfies $\lambda^{\mathrm{euc}}_{N,2}\sim\lambda_2/N$, where $\lambda_2$ is the smallest positive eigenvalue of the limit operator. This identifies the sharp leading constant in the $O(N^{-1})$ Euclidean spectral gap of $L_N$, or equivalently, the local strong-concavity constant of the Kantorovich functional on zero-sum weights at the optimum. Pulling the seeds back via the inverse transport map $\nabla\varphi^*$, where $\varphi^*$ is the Legendre conjugate of $\varphi$, is essential for attaining the limit energy, since cell centroids can give the wrong limit even in one dimension (\Cref{ex:centroids}).
    \item \emph{Transport derivatives and inference (\Cref{thm:derivatives} and \Cref{cor:gaussian-inference}).} For a $C^1$ family of positive target densities whose limiting potentials satisfy \ref{hyp:R} at each parameter value, differentiating the discrete mass constraints yields the mass-normalised graph equations. Passing to the limit proves that the mean-zero limiting potentials are $C^1$ into $L^2(\mu)$ and that their discrete parameter derivatives converge uniformly on compact parameter sets, transferring by integration by parts to averaged transport observations. For observations with additive Gaussian noise, convergence of the averaged observations yields total-variation and Hellinger convergence of exact non-linear posteriors for any Borel prior on the parameter domain. Derivative convergence further yields uniform convergence of negative log-likelihood gradients and Fisher information matrices on compact sets, together with convergence of linearised Gaussian approximations, including linearised Laplace approximations at convergent maximum a posteriori (MAP) estimators.
    \item \emph{Discontinuous transport maps (\Cref{thm:jumps}).} Under the component regularity and separation hypotheses of \ref{hyp:J}, the tear $\Sigma$ where the transport map jumps between disconnected components is a $C^{1,1}$ hypersurface away from junctions where three or more component regions meet, and the limiting energy adds the interface term $\int_\Sigma \rho[u]^2/\abs{[\nabla\varphi]}\d\H^{d-1}$. Each subgradient segment $\partial\varphi(\b{x})$ pulls back under $\nabla\varphi^*$ to a single point $\b{x}\in\Sigma$, and interpolating linearly between the two traces along each segment attains this interface energy.
\end{itemize}
A single translation estimate gives compactness in both regimes, and testing against smooth fluxes gives a lower bound for every limiting Brenier potential. 
Attaining this bound for a general potential, including tears with free ends as in \Cref{fig:intro-mag}, and deriving quantitative convergence rates remain open.

\subsection*{Outline}

\Cref{sec:setting} introduces semi-discrete optimal transport and the associated Laguerre graphs, and states our three main results.
\Cref{sec:laguerre-variable-density} proves the four estimates and \Cref{thm:main} on regular transport.
\Cref{sec:review-sensitivity} proves \Cref{thm:derivatives} on transport derivatives and \Cref{cor:gaussian-inference} on Bayesian inference.
\Cref{sec:laguerre-jumps} treats discontinuous transport maps and proves \Cref{thm:jumps}.
\Cref{app:framework} proves the abstract convergence proposition and illustrates it on a periodic grid.
\Cref{app:interface} derives the structure of the jump set from \ref{hyp:J} and introduces the lifted Hessian measures.
\Cref{app:numerical-checks} collects our numerical experiments, including convergence checks and the Monge--Ampère gravity illustrations.

\subsection*{Formal verification}

We have formally verified all theorems, propositions, corollaries, and lemmas in this paper, together with \Cref{ex:centroids}, in Lean~4\footnote{\url{https://github.com/LiamLlamazares/cont-pseudo-inv-lean}} using Mathlib, isolating cited results from the literature as explicit assumptions.

%% file: figures/mag_cosmic_web_fig.tex
\begin{figure}[!htb]
\centering
\begin{subfigure}[t]{0.295\textwidth}
  \centering
  \begin{tikzpicture}[baseline=(box.north)]
    \node[inner sep=0pt, anchor=north] (box) {\includegraphics[width=44mm,height=44mm]{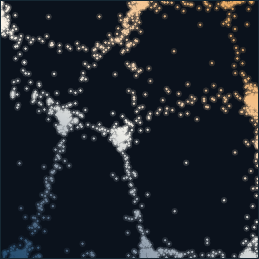}};
    \node[anchor=north, font=\scriptsize, text=magmuted] at ([yshift=-2.8mm]box.south) {$N = 1600,\quad t = 3.12$};
    \path ([yshift=-8.8mm]box.south);
  \end{tikzpicture}
  \caption{Evolved cosmic web}\label{fig:intro-mag-a}
\end{subfigure}%
\hfill
\begin{subfigure}[t]{0.295\textwidth}
  \centering
  \begin{tikzpicture}[baseline=(box.north)]
    \node[inner sep=0pt, anchor=north] (box) {\includegraphics[width=44mm,height=44mm]{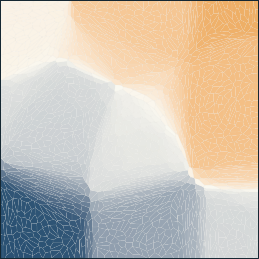}};
    \node[inner sep=0pt, anchor=north] (cb) at ([yshift=-1.8mm]box.south) {\includegraphics[width=44mm,height=2.0mm]{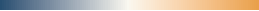}};
    \node[anchor=north west, inner sep=0pt, font=\scriptsize, text=magmuted] at ([yshift=-1.1mm]cb.south west) {$-2.1$};
    \node[anchor=north,      inner sep=0pt, font=\scriptsize, text=magmuted] at ([yshift=-1.1mm]cb.south)      {$0$};
    \node[anchor=north east, inner sep=0pt, font=\scriptsize, text=magmuted] at ([yshift=-1.1mm]cb.south east) {$+2.1$};
    \path ([yshift=-8.8mm]box.south);
  \end{tikzpicture}
  \caption{Cell function $I_N\b{e}_{N,2}$}\label{fig:intro-mag-b}
\end{subfigure}%
\hfill
\begin{subfigure}[t]{0.37\textwidth}
  \centering
  \begin{tikzpicture}[baseline=(ax.north)]
    \begin{axis}[
      name=ax,
      width=46mm,
      height=44mm,
      scale only axis,
      xmin=0, xmax=3.38,
      ymin=7.8, ymax=10.25,
      axis x line*=bottom,
      axis y line*=left,
      axis line style={magink, line width=0.6pt},
      tick align=outside,
      major tick length=2.4pt,
      tick style={magink, line width=0.5pt},
      tick label style={font=\scriptsize, text=magmuted},
      xtick={0, 1, 2, 3},
      ytick={8.0, 8.5, 9.0, 9.5, 10.0},
      yticklabels={$8.0$, $8.5$, $9.0$, $9.5$, $10.0$},
      ymajorgrids=true,
      grid style={maggrid, line width=0.4pt},
      xlabel={Time $t$},
      xlabel style={font=\scriptsize, text=magink, yshift=1pt},
      clip=false,
    ]
      \addplot[magmuted, dashed, line width=0.65pt, domain=0:3.38] {9.8696044};
      \node[anchor=south east, font=\scriptsize, text=magmuted, inner sep=1pt]
        at (axis cs:3.36, 9.91) {$\pi^2$ (uniform)};

      \addplot[maglam3, line width=0.95pt] coordinates {
        (0.0000,9.85366) (0.0650,9.85211) (0.1300,9.85035) (0.1950,9.84835) (0.2600,9.84608)
        (0.3250,9.84350) (0.3900,9.84056) (0.4550,9.83724) (0.5200,9.83346) (0.5850,9.82917)
        (0.6500,9.82430) (0.7150,9.81878) (0.7800,9.81253) (0.8450,9.80545) (0.9100,9.79745)
        (0.9750,9.78842) (1.0400,9.77828) (1.1050,9.76690) (1.1700,9.75422) (1.2350,9.74013)
        (1.3000,9.72450) (1.3650,9.70716) (1.4300,9.68811) (1.4950,9.66719) (1.5600,9.64429)
        (1.6250,9.61947) (1.6900,9.59242) (1.7550,9.56303) (1.8200,9.53139) (1.8850,9.49739)
        (1.9500,9.46104) (2.0150,9.42253) (2.0800,9.38286) (2.1450,9.34209) (2.2100,9.30090)
        (2.2750,9.25899) (2.3400,9.21607) (2.4050,9.17217) (2.4700,9.12709) (2.5350,9.08089)
        (2.6000,9.03335) (2.6650,8.98414) (2.7300,8.93302) (2.7950,8.88046) (2.8600,8.82774)
        (2.9250,8.77677) (2.9900,8.72834) (3.0550,8.68317) (3.1200,8.64146) (3.1850,8.60327)
        (3.2500,8.56987) (3.3150,8.54033) (3.3800,8.51324)
      };
      \addplot[maglow, dotted, line width=1.0pt] coordinates {
        (0.0000,9.73038) (0.0650,9.72852) (0.1300,9.72641) (0.1950,9.72401) (0.2600,9.72130)
        (0.3250,9.71822) (0.3900,9.71472) (0.4550,9.71076) (0.5200,9.70626) (0.5850,9.70117)
        (0.6500,9.69541) (0.7150,9.68889) (0.7800,9.68152) (0.8450,9.67320) (0.9100,9.66382)
        (0.9750,9.65326) (1.0400,9.64142) (1.1050,9.62821) (1.1700,9.61364) (1.2350,9.59781)
        (1.3000,9.57891) (1.3650,9.55749) (1.4300,9.53223) (1.4950,9.50393) (1.5600,9.47210)
        (1.6250,9.43859) (1.6900,9.40272) (1.7550,9.36425) (1.8200,9.32404) (1.8850,9.28383)
        (1.9500,9.24207) (2.0150,9.19773) (2.0800,9.15030) (2.1450,9.10584) (2.2100,9.07098)
        (2.2750,9.03274) (2.3400,8.99069) (2.4050,8.94284) (2.4700,8.88754) (2.5350,8.82923)
        (2.6000,8.77012) (2.6650,8.70956) (2.7300,8.64653) (2.7950,8.58614) (2.8600,8.52697)
        (2.9250,8.47530) (2.9900,8.42487) (3.0550,8.37461) (3.1200,8.32339) (3.1850,8.27742)
        (3.2500,8.24154) (3.3150,8.21802) (3.3800,8.20103)
      };
      \addplot[magmid, dashed, line width=0.95pt] coordinates {
        (0.0000,9.79975) (0.0650,9.79782) (0.1300,9.79562) (0.1950,9.79312) (0.2600,9.79029)
        (0.3250,9.78707) (0.3900,9.78343) (0.4550,9.77929) (0.5200,9.77460) (0.5850,9.76929)
        (0.6500,9.76327) (0.7150,9.75646) (0.7800,9.74876) (0.8450,9.74006) (0.9100,9.73026)
        (0.9750,9.71929) (1.0400,9.70717) (1.1050,9.69344) (1.1700,9.67799) (1.2350,9.66072)
        (1.3000,9.64169) (1.3650,9.61995) (1.4300,9.59631) (1.4950,9.57091) (1.5600,9.54356)
        (1.6250,9.51423) (1.6900,9.48220) (1.7550,9.44695) (1.8200,9.40933) (1.8850,9.36934)
        (1.9500,9.32747) (2.0150,9.28402) (2.0800,9.23867) (2.1450,9.19549) (2.2100,9.15235)
        (2.2750,9.10891) (2.3400,9.06572) (2.4050,9.02028) (2.4700,8.97212) (2.5350,8.92327)
        (2.6000,8.87186) (2.6650,8.81573) (2.7300,8.75569) (2.7950,8.69337) (2.8600,8.63201)
        (2.9250,8.57154) (2.9900,8.50959) (3.0550,8.44551) (3.1200,8.38553) (3.1850,8.33262)
        (3.2500,8.28836) (3.3150,8.24704) (3.3800,8.20207)
      };
      \addplot[magcool, line width=1.35pt] coordinates {
        (0.0000,9.85043) (0.0650,9.84842) (0.1300,9.84614) (0.1950,9.84356) (0.2600,9.84062)
        (0.3250,9.83728) (0.3900,9.83350) (0.4550,9.82920) (0.5200,9.82433) (0.5850,9.81881)
        (0.6500,9.81255) (0.7150,9.80545) (0.7800,9.79742) (0.8450,9.78834) (0.9100,9.77810)
        (0.9750,9.76655) (1.0400,9.75357) (1.1050,9.73905) (1.1700,9.72283) (1.2350,9.70480)
        (1.3000,9.68485) (1.3650,9.66296) (1.4300,9.63891) (1.4950,9.61260) (1.5600,9.58406)
        (1.6250,9.55303) (1.6900,9.51929) (1.7550,9.48273) (1.8200,9.44381) (1.8850,9.40287)
        (1.9500,9.36118) (2.0150,9.32040) (2.0800,9.28114) (2.1450,9.24212) (2.2100,9.20210)
        (2.2750,9.16012) (2.3400,9.11506) (2.4050,9.06632) (2.4700,9.01422) (2.5350,8.95881)
        (2.6000,8.90032) (2.6650,8.83863) (2.7300,8.77453) (2.7950,8.70967) (2.8600,8.64729)
        (2.9250,8.59141) (2.9900,8.54215) (3.0550,8.49721) (3.1200,8.45394) (3.1850,8.41089)
        (3.2500,8.36827) (3.3150,8.32693) (3.3800,8.28671)
      };

      \addplot[only marks, mark=*, mark size=1.8pt,
               mark options={fill=magwarm, draw=magink, line width=0.6pt}]
        coordinates {(3.1200, 8.453941)};

      \node[anchor=south east, font=\scriptsize, text=magmuted, inner sep=1pt]
        at (axis cs:3.36, 8.63) {$\lambda_{N,3}$};
      \node[anchor=north east, font=\scriptsize, text=magcool, inner sep=1pt]
        at (axis cs:3.36, 8.21) {$\lambda_{N,2}$};

      \draw[magcool, line width=1.35pt] (axis cs:0.16, 8.50) -- (axis cs:0.56, 8.50)
        node[right=2pt, font=\scriptsize, text=magink] {$n = 40$};
      \draw[magmid, dashed, line width=0.95pt] (axis cs:0.16, 8.27) -- (axis cs:0.56, 8.27)
        node[right=2pt, font=\scriptsize, text=magmuted] {$n = 12$};
      \draw[maglow, dotted, line width=1.0pt] (axis cs:0.16, 8.04) -- (axis cs:0.56, 8.04)
        node[right=2pt, font=\scriptsize, text=magmuted] {$n = 8$};
    \end{axis}
    \path ([yshift=-8.8mm]ax.south);
  \end{tikzpicture}
  \captionsetup{margin={6mm,0mm}}
  \caption{Lowest positive eigenvalues}\label{fig:intro-mag-c}
\end{subfigure}
\caption{Two-dimensional Monge--Ampère gravity on $[0,1]^2$ \cite{Levy:2024} (\Cref{sec:mag-cosmic-web}). \subref{fig:intro-mag-a} Evolved positions of $N=1600$ equal-mass galaxies at $t=3.12$, coloured by the first non-constant eigenvector $\b{e}_{N,2}$ of the mass-normalised Laplacian $NL_N$. \subref{fig:intro-mag-b} Piecewise-constant cell function $I_N\b{e}_{N,2}$ on the uniform early-Universe source (\Cref{sec:graphs}), smooth within filament basins and jumping sharply across opening voids. \subref{fig:intro-mag-c} Smallest positive eigenvalues $\lambda_{N,2}$ for $N=n^2$ and $\lambda_{N,3}$ for $n=40$ falling below the uniform Neumann gap $\pi^2$ as voids open, with the orange dot marking $t=3.12$. Because the filaments stay connected, these tears have free ends and lie outside \ref{hyp:J} (\Cref{sec:laguerre-jumps}).}
\label{fig:intro-mag}
\end{figure}

%% file: sections/setting.tex
\section{Setting and Main Results}\label{sec:setting}

\subsection{Semi-discrete optimal transport}\label{sec:sdot}

Semi-discrete optimal transport moves a measure with a density onto finitely many points.
Throughout, $\P(\X)$ is the set of Borel probability measures on $\X$, and similarly for other compact sets.
\begin{assumption}{H1}\label{hyp:A1}
    The source space $\X\subset\R^d$ is compact and convex with non-empty interior.
    The source measure $\mu\in\P(\X)$ has a continuous positive density $\rho\in C^0(\X)$, so $\d\mu(\b{x})=\rho(\b{x})\d\b{x}$.
    The target space $\Y\subset\R^d$ is compact.
    Each discrete target $\nu_N=\sum_{i=1}^N m^i\delta_{\b{z}^i}\in\P(\Y)$ has distinct seeds $\b{z}^i\in\Y$ and positive masses $m^i$.
\end{assumption}

The seeds are distinct only by convention, since coincident seeds can be merged by adding their masses.
We write $\Y_N=\{\b{z}^1,\dots,\b{z}^N\}\subset\Y$ for the support of $\nu_N$, and $\b{m}=(m^1,\dots,m^N)$.
The cost $c:\R^d\times\R^d\to\R$ is quadratic,
\[
    c(\b{x},\b{y})=\tfrac12\abs{\b{x}-\b{y}}^2 .
\]

Let $\nu\in\P(\Y)$.
A transport plan from $\mu$ to $\nu$ is a measure $\gamma\in\P(\X\times\Y)$ whose marginals are $\mu$ and $\nu$.
The Kantorovich problem is to minimise
\[
    \int_{\X\times\Y}c\d\gamma
\]
over all transport plans $\gamma$ from $\mu$ to $\nu$.
The minimum is the optimal transport cost from $\mu$ to $\nu$.
A transport map is a map $\b{T}:\X\to\Y$ with $\b{T}_\#\mu=\nu$.
It is optimal when the plan $(\mathrm{id},\b{T})_\#\mu$ attains the minimum.

The dual problem is posed over continuous functions on the target.
For $w\in C^0(\Y)$, the $c$-transform $w^c:\X\to\R$ is
\begin{equation}\label{eq:c-transform}
    w^c(\b{x})=\min_{\b{y}\in\Y}\qty(c(\b{x},\b{y})-w(\b{y})).
\end{equation}
It is continuous by uniform continuity of $c-w$ on compact $\X\times\Y$, and it is the largest function on $\X$ satisfying $w^c(\b{x})+w(\b{y})\leq c(\b{x},\b{y})$ on $\X\times\Y$.
Integrating against any transport plan shows that the dual objective
\begin{equation}\label{eq:kantorovich-dual}
    \int_{\X} w^c\d\mu+\int_\Y w\d\nu
\end{equation}
never exceeds the optimal transport cost.
Since $\X$ and $\Y$ are compact and $c$ is continuous, Kantorovich duality ensures that \eqref{eq:kantorovich-dual} attains a maximum over $w\in C^0(\Y)$ equal to the optimal transport cost \cite{Santambrogio:2015}.
A maximiser $w$ is called a Kantorovich potential, and its $c$-transform $w^c$ is the dual potential.

Since $\nu_N$ is supported on $\Y_N$, we may take the finite set $\Y_N$ as the target space.
A function $w$ on $\Y_N$ is then a vector of weights $\b{w}\in\R^N$, with $w^i=w(\b{z}^i)$.
The minimum in \eqref{eq:c-transform} runs over $N$ points, and $\X$ splits into the sets where each point is optimal.
For $\b{w}\in\R^N$, write $\b{w}^c(\b{x}):=\min_{1\leq i\leq N}\qty(c(\b{x},\b{z}^i)-w^i)$ for its $c$-transform, and define the $i$th Laguerre cell by
\begin{equation}\label{eq:laguerre-cell}
    L^i(\b{w})=\qty{\b{x}\in\X : c(\b{x},\b{z}^i)-w^i\leq c(\b{x},\b{z}^j)-w^j\ \text{for all } j}.
\end{equation}
The quadratic terms cancel in $c(\b{x},\b{z}^i)-c(\b{x},\b{z}^j)$.
Each cell is therefore the intersection of $\X$ with finitely many half-spaces, so it is compact and convex.
The intersection of two distinct cells lies in a hyperplane, which is $\mu$-negligible.
Adding the same constant to every weight leaves the cells unchanged.

The dual objective \eqref{eq:kantorovich-dual} is the Kantorovich functional $\K:\R^N\to\R$,
\begin{equation}\label{eq:kantorovich}
    \K(\b{w})=\int_{\X}\min_{1\leq i\leq N}\qty(c(\b{x},\b{z}^i)-w^i)\d\mu+\b{m}\cdot \b{w}=\sum_{i=1}^N \qty[\int_{L^i(\b{w})}(c(\b{x},\b{z}^i)-w^i)\d\mu+m^iw^i].
\end{equation}
By Kantorovich duality on $\X\times\Y_N$, the functional $\K$ attains its maximum, which equals the optimal transport cost from $\mu$ to $\nu_N$ \cite{Merigot:2021}.

The functional $\K$ is concave, since a minimum of affine functions of $\b{w}$ is concave.
Kitagawa, Mérigot and Thibert \cite[Theorem~1.1]{Kitagawa:2019} prove that it is also differentiable, with partial derivatives
\begin{equation}\label{eq:gradient-K}
    \partial_{w^i}\K(\b{w})=m^i-\mu\qty(L^i(\b{w})),
    \qquad
    1\leq i\leq N.
\end{equation}
Their hypotheses hold here: $\rho$ is bounded on compact $\X$, each $c(\cdot,\b{z}^i)$ is smooth, and the gradients $\nabla_{\b{x}}c(\b{x},\b{z}^i)=\b{x}-\b{z}^i$ are distinct because the seeds are distinct.
Since $\K$ is concave and differentiable, $\b{w}$ maximises $\K$ if and only if $\mu(L^i(\b{w}))=m^i$ for all $i$.
We fix such a maximiser $\b{w}$ and write $L^i=L^i(\b{w})$.
Each cell has mass $m^i>0$ and hence non-empty interior, so the map $\b{T}_N:\X\to\Y_N$ equal to $\b{z}^i$ on $\inter L^i$ is defined $\mu$-almost everywhere, and by \cite[Corollary~1.2]{Kitagawa:2019} it is an optimal transport map from $\mu$ to $\nu_N$.

Expanding the square in \eqref{eq:c-transform} and taking the term $\tfrac12\abs{\b{x}}^2$, which does not depend on $\b{y}$, out of the minimum gives
\begin{equation}\label{eq:brenier-from-kantorovich}
    \tfrac12\abs{\b{x}}^2-w^c(\b{x})=\max_{\b{y}\in\Y}\qty(\b{x}\cdot\b{y}-\tfrac12\abs{\b{y}}^2+w(\b{y})).
\end{equation}
The right-hand side is a maximum of affine functions of $\b{x}$ whose slopes lie in the compact set $\Y$.
So it is a convex and Lipschitz function on all of $\R^d$.
For the discrete Kantorovich potential $\b{w}$ fixed above, it defines the discrete Brenier potential $\varphi_N:\R^d\to\R$,
\begin{equation}\label{eq:discrete-potential}
    \varphi_N(\b{x}):=\tfrac12\abs{\b{x}}^2-\min_{1\leq i\leq N}\qty(c(\b{x},\b{z}^i)-w^i)=\max_{1\leq i\leq N}\qty(\b{x}\cdot\b{z}^i-\tfrac12\abs{\b{z}^i}^2+w^i),
    \qquad
    \b{x}\in\R^d.
\end{equation}
On $\X$, $\varphi_N=\tfrac12\abs{\b{x}}^2-\b{w}^c$, and the $i$th affine function is maximal exactly on $L^i$.
Hence $\nabla\varphi_N=\b{z}^i$ in the interior of $L^i$, and
\[
    \nabla\varphi_N=\b{T}_N\;\mu\text{-a.e.},
    \qquad
    (\nabla\varphi_N)_\#\mu=\nu_N.
\]

If the maps $\b{T}_N$ converge in $L^2(\mu;\R^d)$ to a map $\b{T}$, then $\nu_N=(\b{T}_N)_\#\mu$ converges narrowly to $\b{T}_\#\mu$.
So the following assumption is necessary for the transport maps to converge.
\begin{assumption}{H2}\label{hyp:A2}
    The discrete targets $\nu_N\in\P(\Y)$ converge narrowly to a measure $\nu\in\P(\Y)$.
    That is,
    \begin{equation*}
        \lim_{N\to \infty}\int_\Y \psi \d \nu_N=\int_\Y \psi \d \nu, \qquad \psi \in C^0(\Y).
    \end{equation*}
\end{assumption}

We assume nothing else about the discrete targets.
There is no lower bound on the masses, no separation of the seeds, and no condition on the shape of the cells.

Let $w$ be a Kantorovich potential for the limit target $\nu$.
Define the convex function $\varphi:\X\to\R$ by $\varphi(\b{x})=\tfrac12\abs{\b{x}}^2-w^c(\b{x})$.
By \eqref{eq:brenier-from-kantorovich}, it is the restriction to $\X$ of a convex Lipschitz function on $\R^d$.
Applying Brenier's theorem \cite[Theorem~1.17 and its proof]{Santambrogio:2015} on a closed ball containing $\X\cup\Y$, using that $\mu$ has a density by \ref{hyp:A1}, shows that $\nabla\varphi$ is an optimal transport map with $(\nabla\varphi)_\#\mu=\nu$.
We call $\varphi$ a Brenier potential.
Because $\mu$ has a density, it vanishes on sets of Hausdorff dimension $d-1$, so McCann's theorem \cite{McCann:1995} determines $\nabla\varphi$ uniquely $\mu$-almost everywhere, hence almost everywhere on $\inter\X$ since $\rho>0$.
As $\inter\X$ is connected and $\varphi$ is continuous on $\X$, $\varphi$ is unique up to an additive constant.

Since $\varphi$ is convex, its second derivative in each direction is a non-negative distribution on $\inter\X$, hence a Radon measure \cite{Evans:2015}.
So $D^2\varphi$ is a matrix-valued locally finite Radon measure on $\inter\X$, and $\nabla\varphi$ has locally bounded variation \cite{Ambrosio:2000}.
We write $H$ for the density of its absolutely continuous part,
\[
    D^2\varphi=H\d\b{x}+\text{a part singular with respect to the Lebesgue measure}.
\]
By Alexandrov's theorem \cite{Evans:2015}, $\varphi$ is twice differentiable at almost every $\b{x}\in\inter\X$, with second derivative $H(\b{x})$.

Adding a constant to a Kantorovich potential subtracts the same constant from its dual potential.
This leaves the dual objective unchanged, as $\mu$ and $\nu$ have mass one, and shifts the Brenier potential by that constant.
So we may fix $\b{x}_0\in\inter\X$ and normalise
\[
    \varphi_N(\b{x}_0)=\varphi(\b{x}_0)=0.
\]
On $\X$, $\tfrac12\abs{\b{x}}^2-\varphi_N=\b{w}^c$ and $\tfrac12\abs{\b{x}}^2-\varphi=w^c$ are dual potentials equal to $\tfrac12\abs{\b{x}_0}^2$ at $\b{x}_0$.
The function $\b{y}\mapsto\min_{\b{x}\in\X}\qty(c(\b{x},\b{y})-\b{w}^c(\b{x}))$ on $\Y$ is a continuous Kantorovich potential for $\nu_N$ on $\X\times\Y$ whose $c$-transform equals $\b{w}^c$ on $\X$ (cf.\ \cite[Proposition~1.11]{Santambrogio:2015}).
Stability of Kantorovich potentials \cite[Theorem~1.52]{Santambrogio:2015}, together with \ref{hyp:A1}, \ref{hyp:A2}, uniqueness of $\varphi$, and our normalisation at $\b{x}_0$, then gives uniform convergence of the full sequence:
\begin{equation}\label{eq:potentials-converge}
    \eps_N:=\norm{\varphi_N-\varphi}_{L^\infty(\X)}\longrightarrow0.
\end{equation}
By \cite[Theorems~25.5 and~24.5]{Rockafellar:1970}, $\varphi$ is differentiable almost everywhere on $\inter\X$, and at every differentiability point $\b{x}$ the uniform convergence $\varphi_N\to\varphi$ forces any selection of subgradients of $\varphi_N$ at $\b{x}$ to converge to $\nabla\varphi(\b{x})$.
Since $\b{T}_N(\b{x})\in\partial\varphi_N(\b{x})$ for $\mu$-almost every $\b{x}$ and takes values in the compact set $\Y$, dominated convergence gives
\begin{equation}\label{eq:maps-converge}
    \b{T}_N\longrightarrow\nabla\varphi\quad\mu\text{-almost everywhere and in }L^2(\mu;\R^d).
\end{equation}

\subsection{Graphs}\label{sec:graphs}\label{sec:hessian}\label{sec:vertices}\label{sec:formal}\label{sec:reconstruction}
We associate a weighted graph and Laplacian to the Laguerre tessellation and embed its discrete functions into $L^2(\mu)$ to compare them with continuum limits.

The Laguerre tessellation defines a graph whose vertices are the cells $L^i$ for $i\in\{1,\dots,N\}$, and whose edges connect cells sharing a facet of positive area. 
Write $F^{ij}:=L^i\cap L^j$ for $i\neq j$, say that $i$ and $j$ are neighbours ($i\sim j$) when $\H^{d-1}(F^{ij})>0$, and set $E:=\qty{\qty{i,j}:i\sim j}$. By \eqref{eq:laguerre-cell}, each facet $F^{ij}$ lies in the hyperplane $f^{ij}$ defined by
\[
    \b{x}\cdot(\b{z}^j-\b{z}^i)=\tfrac12\qty(\abs{\b{z}^j}^2-\abs{\b{z}^i}^2)+w^i-w^j,
\]
with outward unit normal to $L^i$ given by
\begin{equation}\label{eq:normal}
    \vu{n}^{ij}=\frac{\b{z}^j-\b{z}^i}{\abs{\b{z}^j-\b{z}^i}}.
\end{equation}
Because every cell has positive mass, distinct facets meet transversally \cite[Proposition~4.5]{Kitagawa:2019}, so every triple cell intersection $L^i\cap L^j\cap L^k$ and every non-neighbour intersection $L^i\cap L^j$ lies in an affine subspace of dimension at most $d-2$. Therefore, up to an $\H^{d-1}$-null set, $\partial L^i\cap\inter\X$ is the disjoint union of the facets $F^{ij}$ with $j\sim i$. Faces lying on $\partial\X$ carry no edges, encoding a discrete Neumann boundary condition.

There are two natural spatial embeddings for the vertices. Placing vertex $i$ at the seed $\b{z}^i$ embeds the graph in target space as a subgraph of the weighted Delaunay triangulation \cite{Aurenhammer:1987}, with every edge $[\b{z}^i,\b{z}^j]$ orthogonal to $F^{ij}$ by \eqref{eq:normal}. To sample functions defined on the source $\X$, we instead pull the seeds back through the limiting Legendre transform $\varphi^*(\b{y}):=\max_{\b{x}\in\X}\qty(\b{x}\cdot\b{y}-\varphi(\b{x}))$.

\begin{figure}[ht]
    \centering
    \begin{tikzpicture}[>=Stealth, font=\small,
      seed/.style={circle,fill=black,inner sep=1.4pt},
      pb/.style={circle,fill=blue!70!black,inner sep=1.4pt},
      cen/.style={circle,draw=red!70!black,fill=white,thick,inner sep=1.3pt}]
        \draw[gray,rounded corners=6pt] (-0.4,-0.4) rectangle (6.2,4.3);
        \node[gray] at (-0.1,4.0) {$\X$};
        \coordinate (A) at (3.36,0.8); \coordinate (B) at (2.64,3.2);
        \filldraw[fill=blue!8,draw=black,thick]   (A)--(B)--(1.2,3.5)--(0.3,2.2)--(0.8,0.6)--cycle;
        \filldraw[fill=orange!10,draw=black,thick] (A)--(4.8,0.4)--(5.6,2.0)--(4.9,3.4)--(B)--cycle;
        \node at (0.95,1.15) {$L^i$}; \node at (4.55,0.85) {$L^j$};
        \draw[dashed,gray!70!black] ($(A)!1.33!(B)$) -- ($(A)!-0.33!(B)$) node[right,black] {$f^{ij}$};
        \draw[line width=1.6pt,green!45!black] (A)--(B);
        \draw[green!35!black,thin] ($(A)!0.12!(B)$) -- (2.2,0.05) node[left] {$F^{ij}=L^i\cap L^j$};
        \draw[->,thick] ($(A)!0.72!(B)$) -- ++(0.77,0.23) node[right] {$\vu{n}^{ij}$};
        \node[cen] at (1.78,1.93) {};
        \node[cen] at (4.16,2.03) {};
        \node[pb,label={[blue!70!black]above right=-1pt:$\b{x}^i$}] (xi) at (2.05,2.55) {};
        \node[pb,label={[blue!70!black]above:$\b{x}^j$}]      (xj) at (5.50,2.95) {};
        \draw[gray,rounded corners=6pt] (8.4,-0.4) rectangle (13.0,4.3);
        \node[gray] at (12.7,-0.1) {$\Y$};
        \node[seed,label=below:$\b{z}^i$] (zi) at (9.6,1.6) {};
        \node[seed,label=above:$\b{z}^j$] (zj) at (11.6,2.2) {};
        \draw[dotted,thick] (zi)--(zj);
        \node[circle,fill=black,inner sep=1pt,label={left:$\b{x}$}] (x) at (1.3,2.9) {};
        \draw[->,thick] (x) to[out=60,in=120] node[above,pos=0.5] {$\b{T}_N=\nabla\varphi_N$} (zi);
        \draw[->,thick,blue!70!black] (zj) to[out=-112,in=-42,looseness=1.15] node[below right,pos=0.28] {$\b{x}^j=\nabla\varphi^*(\b{z}^j)$} (xj);
    \end{tikzpicture}
    \caption{Two neighbouring Laguerre cells $L^i$ and $L^j$ in $\X$ (left) and their seeds $\b{z}^i,\b{z}^j$ in $\Y$ (right).
    The shared facet $F^{ij}=L^i\cap L^j$ lies in the hyperplane $f^{ij}$ with outward unit normal $\vu{n}^{ij}$ parallel to $\b{z}^j-\b{z}^i$.
    Red circles mark the cell centroids, and blue dots mark the pulled-back seeds $\b{x}^i,\b{x}^j$.
    As shown for $\b{x}^j$, a pulled-back seed need not lie in its own cell.}
    \label{fig:cell-anatomy}
\end{figure}
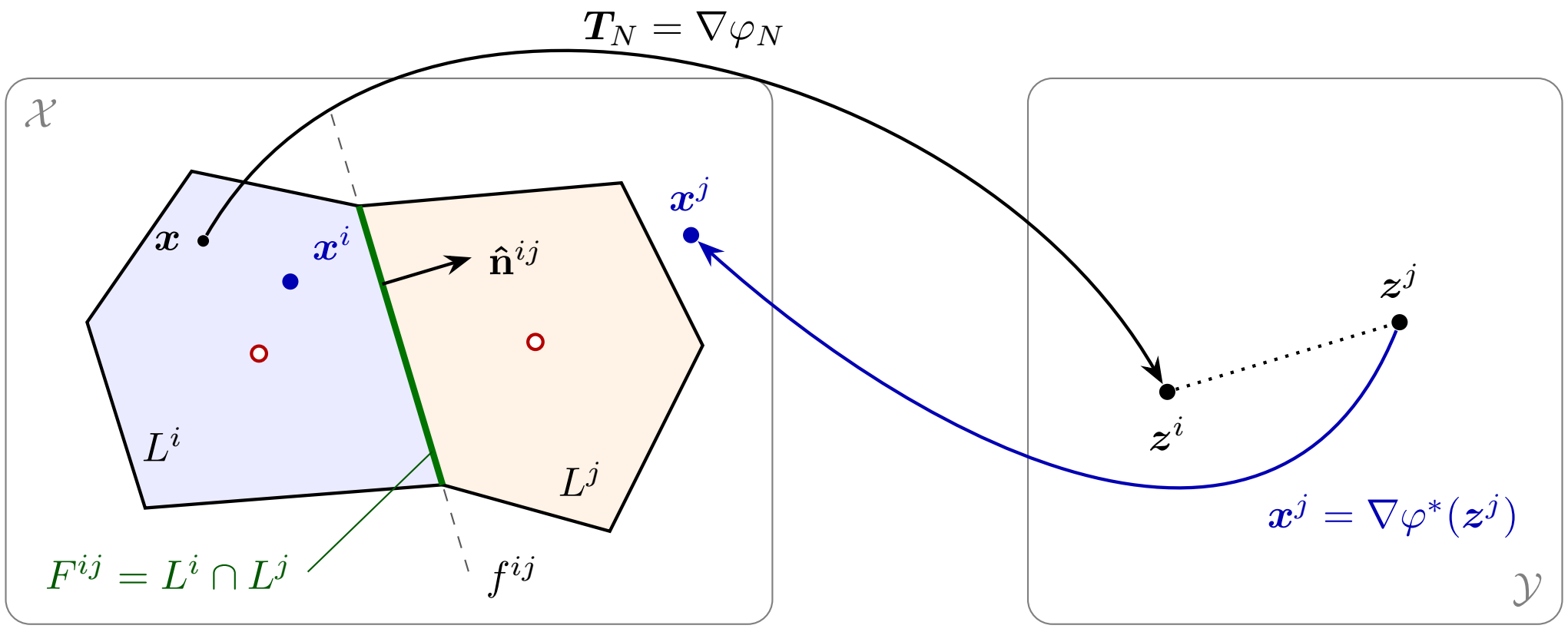

Whenever $\varphi$ is $\lambda$-strongly convex, that is, $D^2\varphi\geq\lambda I$ in the sense of distributions on $\inter\X$ for some $\lambda>0$, the conjugate of $\varphi^*$ is $\varphi$ extended by $+\infty$ outside $\X$, which is proper, lower semicontinuous, and $\lambda$-strongly convex. Applying \cite[Propositions~11.3 and~12.60]{Rockafellar:1998} to $\varphi^*$ shows that $\varphi^*$ is differentiable on $\R^d$ with $\nabla\varphi^*(\b{y})$ equal to the unique maximiser of $\b{x}\cdot\b{y}-\varphi(\b{x})$ on $\X$. In particular, for every $\b{x}\in\inter\X$ and $\b{y}\in\R^d$,
\begin{equation}\label{eq:subgradient-inverse-main}
    \nabla\varphi^*(\b{y})=\b{x}\iff\b{y}\in\partial\varphi(\b{x}).
\end{equation}
Moreover, $\nabla\varphi^*$ is $\lambda^{-1}$-Lipschitz and satisfies
\begin{equation}\label{eq:cocoercive}
    \qty(\nabla\varphi^*(\b{y})-\nabla\varphi^*(\b{y}'))\cdot(\b{y}-\b{y}')\geq\lambda\abs{\nabla\varphi^*(\b{y})-\nabla\varphi^*(\b{y}')}^2,\qquad\b{y},\b{y}'\in\R^d.
\end{equation}
We define the \emph{pulled-back seeds} in $\X$ by
\begin{equation}\label{eq:pulled-back-seeds}
    \b{x}^i:=\nabla\varphi^*(\b{z}^i),
\end{equation}
illustrated together with two neighbouring cells in \Cref{fig:cell-anatomy}.

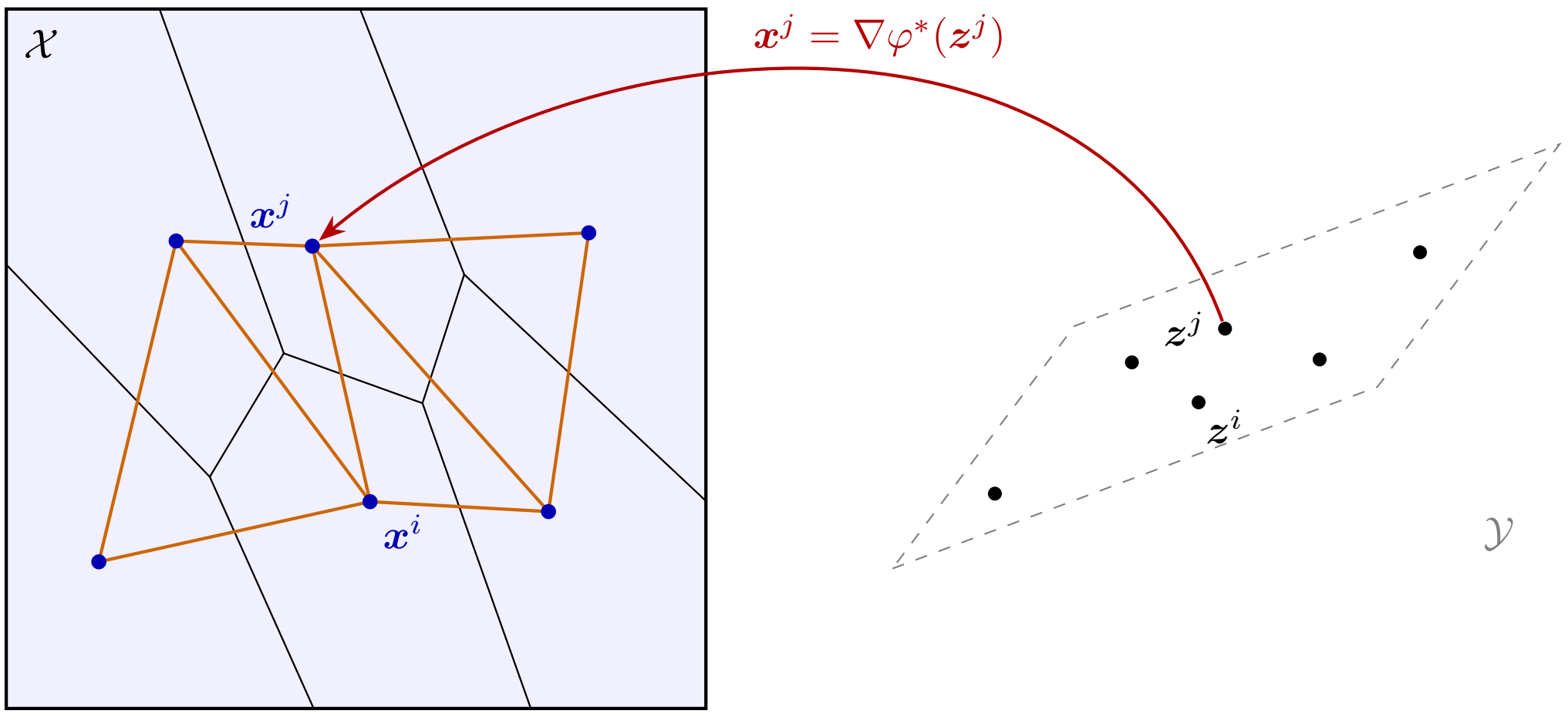
\begin{figure}[ht]
    \centering
    \begin{tikzpicture}[>=Stealth,font=\small,
      cell/.style={fill=blue!6,draw=black,thin,line join=round},
      edge/.style={orange!80!black,thick},
      pb/.style={circle,fill=blue!70!black,inner sep=1.3pt},
      seed/.style={circle,fill=black,inner sep=1.2pt}]
        \filldraw[cell] (0.000,0.000)--(2.637,0.000)--(1.746,1.987)--(0.000,3.809)--cycle;
        \filldraw[cell] (1.315,6.000)--(0.000,6.000)--(0.000,3.809)--(1.746,1.987)--(2.381,3.047)--cycle;
        \filldraw[cell] (2.637,0.000)--(4.499,0.000)--(3.570,2.619)--(2.381,3.047)--(1.746,1.987)--cycle;
        \filldraw[cell] (3.035,6.000)--(1.315,6.000)--(2.381,3.047)--(3.570,2.619)--(3.928,3.723)--cycle;
        \filldraw[cell] (4.499,0.000)--(6.000,0.000)--(6.000,1.781)--(3.928,3.723)--(3.570,2.619)--cycle;
        \filldraw[cell] (6.000,1.781)--(6.000,6.000)--(3.035,6.000)--(3.928,3.723)--cycle;
        \draw[edge] (0.794,1.258)--(1.457,4.010);
        \draw[edge] (0.794,1.258)--(3.120,1.774);
        \draw[edge] (1.457,4.010)--(3.120,1.774);
        \draw[edge] (1.457,4.010)--(2.625,3.966);
        \draw[edge] (3.120,1.774)--(2.625,3.966);
        \draw[edge] (3.120,1.774)--(4.650,1.689);
        \draw[edge] (2.625,3.966)--(4.650,1.689);
        \draw[edge] (2.625,3.966)--(4.995,4.080);
        \draw[edge] (4.650,1.689)--(4.995,4.080);
        \node[pb] (x0) at (0.794,1.258) {};
        \node[pb] (x1) at (1.457,4.010) {};
        \node[pb] (x2) at (3.120,1.774) {};
        \node[pb] (x3) at (2.625,3.966) {};
        \node[pb] (x4) at (4.650,1.689) {};
        \node[pb] (x5) at (4.995,4.080) {};
        \node[blue!70!black,below right=-1pt] at (x2) {$\b{x}^i$};
        \node[blue!70!black,above left=1pt] at (x3) {$\b{x}^j$};
        \draw[thick] (0,0) rectangle (6,6); \node at (0.3,5.7) {$\X$};
        \draw[gray,dashed] (7.600,1.200)--(11.760,2.760)--(13.320,4.840)--(9.160,3.280)--cycle;
        \node[gray] at (12.80,1.50) {$\Y$};
        \node[seed] (z0) at (8.478,1.843) {};
        \node[seed] (z1) at (9.653,2.969) {};
        \node[seed] (z2) at (10.225,2.626) {};
        \node[seed] (z3) at (10.452,3.258) {};
        \node[seed] (z4) at (11.263,2.994) {};
        \node[seed] (z5) at (12.124,3.913) {};
        \node[below right=-3pt] at (z2) {$\b{z}^i$}; \node[left=1pt] at (z3) {$\b{z}^j$};
        \draw[->,thick,red!70!black] (z3) to[out=110,in=40] node[above,pos=0.45] {$\b{x}^j=\nabla\varphi^*(\b{z}^j)$} (x3);
    \end{tikzpicture}
    \caption{A Laguerre tessellation of $\X$ (left) and its dual graph, showing each cell $L^i$, its pulled-back seed $\b{x}^i=\nabla\varphi^*(\b{z}^i)$, and its target seed $\b{z}^i$ in $\Y$ (right).
    Edges join cells sharing a facet of positive area, carry weight $\tau^{ij}$ in $L_N$, and need not be orthogonal to the facets.
    Boundary faces carry no edges.}
    \label{fig:graph}
\end{figure}

Increasing $w^j$ shifts the hyperplane $f^{ij}$ into $L^i$ at speed $\abs{\b{z}^j-\b{z}^i}^{-1}$, decreasing $\mu(L^i)$ at rate
\begin{align}\label{eq:Laplacian-term-def}
    \tau^{ij}:=\frac{m^{ij}}{\abs{\b{z}^j-\b{z}^i}},
    \qquad
    m^{ij}:=\int_{F^{ij}}\rho\d\H^{d-1},
\end{align}
where $m^{ij}>0$ is the facet mass and $\tau^{ij}>0$ is its edge weight \cite{Eymard:2000}. 
By \eqref{eq:gradient-K}, the Jacobian of the cell-mass map is minus the Hessian of $\K$.
Because $\rho$ is continuous on the compact convex set $\X$, the cost differences $c(\cdot,\b{z}^j)-c(\cdot,\b{z}^i)$ are affine, and every cell has positive mass, the transversality condition of \cite[Proposition~4.5]{Kitagawa:2019} holds near $\b{w}$.
By \cite[Propositions~B.1 and~B.3]{Kitagawa:2019} (see also \cite{Merigot:2021}), the cell masses therefore have continuous partial derivatives, and this Jacobian defines the symmetric weighted graph Laplacian (\Cref{fig:graph})
\begin{equation}\label{eq:graph-laplacian}
    (L_N)_{ij}:=\partial_{w^j}\mu(L^i(\b{w}))=\qty(-D^2_{\b{w}\b{w}}\K)_{ij}=
        \begin{cases}
            \sum_{k\sim i}\tau^{ik}, & i=j, \\
            -\tau^{ij}, & i\sim j, \\
            0, & \text{otherwise}.
        \end{cases}
\end{equation}
Its quadratic form is the discrete graph energy $Q_N:\R^N\to[0,\infty)$,
\begin{equation}\label{eq:graph-energy}
    Q_N(\b{u}):=\b{u}\cdot L_N\b{u}=\sum_{\qty{i,j}\in E}\tau^{ij}\qty(u^j-u^i)^2,
    \qquad
    \b{u}\in\R^N.
\end{equation}
Alongside $L_N=-D^2_{\b{w}\b{w}}\K$, the distributional Hessian of the discrete Brenier potential $\varphi_N$ is the facet-supported matrix measure
\begin{equation}\label{eq:discrete-hessian}
    D^2\varphi_N=\sum_{\qty{i,j}\in E}\abs{\b{z}^j-\b{z}^i}\vu{n}^{ij}\otimes\vu{n}^{ij}\H^{d-1}\restriction_{F^{ij}}
    \qquad\text{on }\inter\X.
\end{equation}
Each $D^2\varphi_N$ is symmetric positive semidefinite, and on any compact $K\subset\inter\X$ its total variation satisfies $\tr(D^2\varphi_N)(K)\leq\int_{\inter\X}\chi\d(\tr D^2\varphi_N)=\int_{\X}\varphi_N\Delta\chi\d\b{x}$, where $\chi\in C_c^\infty(\inter\X)$ is non-negative with $\chi\equiv 1$ on $K$.
Uniform convergence $\varphi_N\to\varphi$ therefore gives uniform local mass bounds and weak-$*$ convergence $D^2\varphi_N\rightharpoonup^* D^2\varphi$ against $C_c^0(\inter\X;\R^{d\times d})$.

Introduce the mass matrix $M_N:=\diag(m^1,\dots,m^N)$, the mass inner product $\langle\b{u},\b{v}\rangle_m:=\sum_{i=1}^N m^iu^iv^i$ with norm $\norm{\cdot}_m$, and the mass mean $\bar{\b{v}}:=\langle\b{v},\b{1}\rangle_m$, where $\b{1}=(1,\dots,1)^\top$. 
Data naturally appear per unit mass. 
For example, differentiating $\mu(L^i(\b{w}(t)))=m^i(t)$ gives $L_N\dot{\b{w}}=M_N\b{b}$ with $b^i=\dot m^i/m^i$. 
The mass-normalised operator $A_N:=M_N^{-1}L_N$ is self-adjoint for $\langle\cdot,\cdot\rangle_m$. 
Its kernel consists solely of the constant vectors (\Cref{lem:poincare}), so every mean-zero datum $\b{b}_N$ admits a unique mean-zero solution to the graph equation
\begin{align}\label{eq:graph-equation}\tag{GE}
    L_N\b{u}_N=M_N\b{b}_N,\qquad \bar{\b{u}}_N=\bar{\b{b}}_N=0.
\end{align}

We identify a graph vector $\b{u}_N\in\R^N$ with its piecewise-constant cell function $I_N\b{u}_N:=\sum_{i=1}^N u_N^i\1_{L^i}$ on $\X$. Since the cells partition $\X$ up to $\mu$-null sets with $\mu(L^i)=m^i$, the map $I_N$ is an isometry:
\begin{align}\label{eq:isometry}
    \langle I_N\b{u}_N,I_N\b{v}_N\rangle_{L^2(\mu)}=\langle\b{u}_N,\b{v}_N\rangle_m,
    \qquad
    \int_{\X} I_N\b{u}_N\d\mu=\bar{\b{u}}_N,
\end{align}
with orthogonal projection $I_NI_N^*f=\sum_{i=1}^N\qty(\frac{1}{m^i}\int_{L^i}f\d\mu)\1_{L^i}$ onto $I_N\R^N$, where $I_N^*$ is the adjoint of $I_N$. To pass from discrete to continuum energies $\Qq$, we say that $(\b{s}_N)$ is a \emph{recovery sequence} for $u\in D(\Qq)$ \cite{Braides:2002} when
\begin{align}\label{eq:recovery-sequence}
    I_N\b{s}_N\longrightarrow u\quad\text{strongly in }L^2(\mu),
    \qquad
    Q_N(\b{s}_N)\longrightarrow \Qq(u).
\end{align}

To anticipate the limiting energy in the smooth case, suppose $\varphi\in C^2$ with $H=D^2\varphi>0$. Since $D^2\varphi^*(\nabla\varphi(\b{x}))=H(\b{x})^{-1}$, expanding $\nabla\varphi^*$ at $\b{z}^i=\nabla\varphi(\b{x}^i)$ and using \eqref{eq:normal} gives
\begin{align}\label{eq:approx-diff-spatial}
    \b{x}^j-\b{x}^i=\abs{\b{z}^j-\b{z}^i}H(\b{x}^i)^{-1}\vu{n}^{ij}+o\qty(\abs{\b{z}^j-\b{z}^i}),
\end{align}
which is an asymptotic flux-orthogonality condition of finite-volume schemes \cite{Aavatsmark:2002,Eymard:2000}. Sampling a smooth function $u$ at $u^i=u(\b{x}^i)$ and setting $\b{a}=H^{-1}\nabla u$ gives $u^j-u^i\approx\abs{\b{z}^j-\b{z}^i}\,\b{a}(\b{x}^i)\cdot\vu{n}^{ij}$. Thus $\tau^{ij}(u^j-u^i)^2\approx m^{ij}\abs{\b{z}^j-\b{z}^i}\qty(\b{a}(\b{x}^i)\cdot\vu{n}^{ij})^2$, and writing $A\contr B:=\tr(A^\top B)$ for the Frobenius inner product, inserting \eqref{eq:discrete-hessian} yields formally
\[
    Q_N(\b{u})\approx\int_{\inter\X}\rho\,\b{a}\otimes\b{a}\contr\d D^2\varphi_N
    \longrightarrow
    \int_{\X} \rho\,\b{a}\otimes\b{a}\contr H\d\b{x}
    =\int_{\X}\nabla u\cdot H^{-1}\nabla u\d\mu.
\]
We thus obtain the candidate limiting quadratic form
\begin{align}\label{eq:cont-energy}
    \Qq(u)=\int_{\X}\nabla u\cdot H^{-1}\nabla u\d\mu,\qquad u\in H^1(\X),
\end{align}
whose associated self-adjoint operator $\Ll$ is the linearised Monge--Ampère operator with Neumann boundary condition, where $\vu{n}_{\X}$ is the outward unit normal on $\partial\X$,
\begin{equation}\label{eq:LMA}\tag{LMA}
\begin{aligned}
    \Ll u=-\rho^{-1}\nabla\cdot(\rho H^{-1}\nabla u)&=b &&\text{on }\X,\\
    H^{-1}\nabla u\cdot\vu{n}_{\X}&=0 &&\text{on }\partial\X,\\
    \int_{\X}u\d\mu &= 0.
\end{aligned}
\end{equation}

More generally, any closed, densely defined, non-negative quadratic form $\Qq$ on $L^2(\mu)$ with domain $D(\Qq)$ and polarisation $\Qq(\cdot,\cdot)$ determines a unique unbounded self-adjoint operator $\Ll:D(\Ll)\to L^2(\mu)$ \cite[Theorem~VIII.15]{Reed:1980}. 
Its domain $D(\Ll)\subset D(\Qq)$ consists of those $u\in D(\Qq)$ for which some $b\in L^2(\mu)$ satisfies
\begin{align}\label{eq:weak-operator}
    \Qq(u,v)=\int_{\X} bv\d\mu \qquad \text{for every } v\in D(\Qq),
\end{align}
with $\Ll u:=b$. Writing $\Ll u=b$ always means $u\in D(\Ll)$ solving \eqref{eq:weak-operator}. Unlike classical finite-volume proofs that rely on exact orthogonality and cell regularity \cite{Eymard:2000}, we pass to the limit variationally via \Cref{prop:convergence} without assuming either, which also yields spectral convergence.

\subsection{Main results}\label{sec:main-results}
We now state our three main convergence results, covering regular transport, transport derivatives, and discontinuous transport maps, followed by an outline of the proof strategy.

Regular transport requires two-sided Hessian bounds on $\varphi$.
\begin{assumption}{R}\label{hyp:R}
    There are $0<\lambda\leq\Lambda<\infty$ with $\lambda I\leq D^2\varphi\leq\Lambda I$ in the sense of distributions on $\inter\X$.
\end{assumption}

Under \ref{hyp:R}, $D^2\varphi=H\d\b{x}$ with $\lambda I\leq H\leq\Lambda I$ almost everywhere. 
For any $\delta>0$, standard mollifications $\varphi_\eps$ for $\eps<\delta$ satisfy $\lambda I\leq D^2\varphi_\eps\leq\Lambda I$ on $\{\b{x}\in\X:\dist(\b{x},\partial\X)\geq\delta\}$, so $\nabla\varphi_\eps$ is uniformly bounded and $\Lambda$-Lipschitz there. 
By Arzelà--Ascoli, $\nabla\varphi_\eps$ converges locally uniformly on $\inter\X$ to a $\Lambda$-Lipschitz classical gradient $\nabla\varphi$, which extends continuously to $\X$.

Assumption~\ref{hyp:R} holds, for instance, when $\X$ and $\supp\nu$ are convex domains with $C^{1,\beta}$ boundaries carrying positive $C^\alpha$ densities ($\alpha,\beta\in(0,1)$). Indeed, Collins and Tong \cite[Theorem~1.2]{Collins:2025} show that $\varphi\in C^{2,\min(\alpha,\beta)}(\X)$, giving the upper bound $D^2\varphi\leq\Lambda I$. The Monge--Ampère equation bounds $\det D^2\varphi=\rho/(p\circ\nabla\varphi)$ below by a positive constant, where $p$ is the density of $\nu$, which forces the eigenvalues of $D^2\varphi$ away from zero. Earlier global regularity results treated uniformly convex $C^2$ domains \cite{Caffarelli:1996} and convex $C^{1,1}$ domains with a uniform target \cite{Chen:2021}.

\begin{maintheorem}[Regular transport]\label{thm:main}
    Assume \ref{hyp:A1}, \ref{hyp:A2} and \ref{hyp:R}, and let $Q_N$ and $\Qq$ be the forms in \eqref{eq:graph-energy} and \eqref{eq:cont-energy}.
    \begin{enumerate}[label=(\roman*), ref=(\roman*)]
        \item\label{thm:main:i} \emph{Solutions.} Suppose $\bar{\b{b}}_N=0$ and $I_N\b{b}_N\rightharpoonup b$ in $L^2(\mu)$. The mean-zero solutions $\b{u}_N$ of \eqref{eq:graph-equation} and $u\in D(\Ll)$ of $\Ll u=b$ in the sense of \eqref{eq:weak-operator} satisfy
        \begin{align*} I_N\b{u}_N\longrightarrow u\ \text{in }L^2(\mu),\qquad Q_N(\b{u}_N)\longrightarrow \Qq(u), \end{align*}
        and $\norm{\b{u}_N-\b{s}_N}_m+Q_N(\b{u}_N-\b{s}_N)^{1/2}\to0$ for every recovery sequence $\b{s}_N$ of $u$.
        \item\label{thm:main:ii} \emph{Spectra.} Let $\lambda_{N,1}\leq\lambda_{N,2}\leq\cdots$ and $\lambda_1\leq\lambda_2\leq\cdots$ be the eigenvalues of $A_N$ and $\Ll$, counted with multiplicity. Whenever $\lambda_k<\lambda_{k+1}$, we have $\lambda_{N,k}<\lambda_{N,k+1}$ for all large $N$. Let $\Pi_k$ and $\Pi_{N,k}$ be the $L^2(\mu)$-orthogonal projections onto the spans of the first $k$ eigenfunctions of $\Ll$ and the first $k$ reconstructed eigenvectors of $A_N$, respectively. Then
        \begin{align*}
            \lambda_{N,k}&\longrightarrow\lambda_k &&\text{for every }k\geq1,\\
            \norm{\Pi_{N,k}-\Pi_k}_{L^2(\mu)\to L^2(\mu)}&\longrightarrow0 &&\text{whenever }\lambda_k<\lambda_{k+1}.
        \end{align*}
    \end{enumerate}
\end{maintheorem}

\begin{cor}[Euclidean spectrum of the Kantorovich Hessian]\label{cor:euclidean-spectrum}
Under the hypotheses of \Cref{thm:main}, let $\lambda^{\mathrm{euc}}_{N,1}\leq\lambda^{\mathrm{euc}}_{N,2}\leq\cdots\leq\lambda^{\mathrm{euc}}_{N,N}$ be the eigenvalues of $L_N$ for the Euclidean inner product. Then
\[
    \min_i m^i\,\lambda_{N,k}\leq\lambda^{\mathrm{euc}}_{N,k}\leq\max_i m^i\,\lambda_{N,k},
    \qquad 1\leq k\leq N.
\]
Moreover, the largest eigenvalue $\lambda_{N,N}$ of $A_N$ and the effective condition number $\lambda_{N,N}/\lambda_{N,2}$ on mean-zero vectors diverge as $N\to\infty$. For equal masses $m^i=1/N$, the two-sided bound becomes an equality, and in particular the Euclidean spectral gap satisfies $N\lambda^{\mathrm{euc}}_{N,2}\to\lambda_2$.
\end{cor}
\begin{proof}
Since $\min_i m^i\abs{\b{u}}^2\leq\norm{\b{u}}_m^2\leq\max_i m^i\abs{\b{u}}^2$, the min--max principle gives the two-sided bound, which is an equality when $m^i=1/N$ and yields $N\lambda^{\mathrm{euc}}_{N,2}=\lambda_{N,2}\to\lambda_2$. Finally, $\lambda_{N,N}\geq\lambda_{N,k}$ gives $\liminf_N\lambda_{N,N}\geq\lambda_k$ for every $k$, and $\lambda_k\to\infty$ because $\Ll$ has compact resolvent (\Cref{prop:convergence}), so $\lambda_{N,N}\to\infty$. Since $\lambda_{N,2}\to\lambda_2>0$, it follows that $\lambda_{N,N}/\lambda_{N,2}\to\infty$.
\end{proof}

\begin{rmk}[Natural data sequences]\label{rmk:natural-data}
    Two common choices of mean-zero discrete forcing satisfy the hypotheses $\bar{\b{b}}_N=0$ and $I_N\b{b}_N\rightharpoonup b$ of \Cref{thm:main} and \Cref{thm:jumps}.
    The first evaluates a continuous function $\beta\in C^0(\Y)$ at the seeds and subtracts its $\nu_N$-mean, setting $b_N^i=\beta(\b{z}^i)-\int_\Y\beta\d\nu_N$.
    Then $I_N\b{b}_N=\beta\circ\b{T}_N-\int_\Y\beta\d\nu_N\to\beta\circ\nabla\varphi-\int_{\X}(\beta\circ\nabla\varphi)\d\mu$ strongly in $L^2(\mu)$ by \eqref{eq:maps-converge} and \ref{hyp:A2}.
    The second takes the cell averages $b_N^i=\frac{1}{m^i}\int_{L^i}f\d\mu$ of a mean-zero function $f\in L^2(\mu)$.
    Then $\bar{\b{b}}_N=0$ and $I_N\b{b}_N=I_NI_N^*f\to f$ in $L^2(\mu)$ whenever the cell diameters tend to zero, which holds under either \ref{hyp:R} or \ref{hyp:J} by \eqref{eq:cells-shrink}.
\end{rmk}

\begin{rmk}[Arbitrary weights and Newton iterates]\label{rmk:non-optimal-weights}
Let $\b{w}_N$ be any weights whose cells have positive mass. These weights are optimal for the induced target $\tilde\nu_N=\sum_{i=1}^N\mu(L^i(\b{w}_N))\delta_{\b{z}^i}$. If the induced targets converge narrowly and their limiting Brenier potential satisfies \ref{hyp:R}, \Cref{thm:main} gives convergence of the graph solutions and spectra with the mass matrix formed from the current cell masses.

For example, suppose $w_N^i=w(\b{z}^i)$ for $w\in C^0(\Y)$, $\sup_{\b{y}\in\Y}\dist(\b{y},\Y_N)\to0$, and all cells $L^i(\b{w}_N)$ have positive mass. Uniform continuity on $\X\times\Y$ gives uniform convergence of the unnormalised maxima in \eqref{eq:discrete-potential} to $\varphi_w(\b{x})=\max_{\b{y}\in\Y}(\b{x}\cdot\b{y}-\tfrac12\abs{\b{y}}^2+w(\b{y}))$, so $\tilde\nu_N\rightharpoonup(\nabla\varphi_w)_\#\mu$ as in \eqref{eq:maps-converge}. In particular, for zero weights and $\Y=\X$, every seed lies in its own Voronoi cell with positive mass, $\varphi_w(\b{x})=\abs{\b{x}}^2/2$, and $\tilde\nu_N\rightharpoonup\mu$.
\end{rmk}

To differentiate optimal transport with respect to parameters in a $C^1$ family of positive target densities $p_{\b{\theta}}\in C^0(\Y)$, we discretise with fixed distinct seeds $\b{z}^1,\dots,\b{z}^N\in\Y$ and $C^1$ positive probability weights $m^i(\b{\theta})$.
In place of the pointwise normalisation at $\b{x}_0$, we normalise $\varphi_{N,\b{\theta}}$ and $\varphi_{\b{\theta}}$ to have zero $\mu$-mean. Subtracting the $\mu$-mean preserves \eqref{eq:potentials-converge}.
Differentiating the mass constraints $\mu(L^i(\b{w}(\b{\theta})))=m^i(\b{\theta})$ with respect to $\theta_a$ ($1\leq a\leq r$) yields
\[
    L_N\partial_{\theta_a}\b{w}=M_N\b{b}_{N,a},
    \qquad
    b_{N,a}^i:=\partial_{\theta_a}\log m^i=\frac{\partial_{\theta_a}m^i}{m^i}.
\]
Centring $\partial_{\theta_a}\b{w}$ by subtracting its mass mean therefore yields a solution of \eqref{eq:graph-equation} whose cell function equals $\partial_{\theta_a}\varphi_{N,\b{\theta}}$ (\Cref{lem:review-discrete-derivative}).
Throughout, $\nabla\varphi_{\b{\theta}}$ denotes the spatial gradient in $\b{x}\in\X$, while $\nabla_{\b{\theta}}\varphi_{\b{\theta}}:=(\partial_{\theta_1}\varphi_{\b{\theta}},\dots,\partial_{\theta_r}\varphi_{\b{\theta}})\in L^2(\mu;\R^r)$ denotes the parameter gradient.

\begin{maintheorem}[Convergence of transport derivatives]\label{thm:derivatives}\label{thm:review-uniform-sensitivity}
Let $D\subset\R^r$ be open and let $Y\subset\R^d$ be bounded and measurable with positive volume and closure $\Y=\bar Y$.
Assume that $\b{\theta}\mapsto p_{\b{\theta}}$ is $C^1$ from $D$ into $C^0(\Y)$ with $\min_{\Y}p_{\b{\theta}}>0$ and $\int_Y p_{\b{\theta}}\d\b{y}=1$, and write $\b{s}_{\b{\theta}}:=\nabla_{\b{\theta}}\log p_{\b{\theta}}$ for the target-density score vector, with components $s_{\b{\theta},a}$.
Let $\nu_{N,\b{\theta}}=\sum_{i=1}^N m^i(\b{\theta})\delta_{\b{z}^i}$ have fixed seeds $\b{z}^1,\dots,\b{z}^N\in\Y$, $C^1$ weights on $D$, and mean-zero discrete Brenier potentials $\varphi_{N,\b{\theta}}$.
Assume \ref{hyp:A1}, \ref{hyp:A2} with limit $\nu_{\b{\theta}}:=p_{\b{\theta}}\1_Y\d\b{y}$, and \ref{hyp:R} with constants $\lambda,\Lambda$ permitted to depend on $\b{\theta}$, for every $\b{\theta}\in D$. Suppose further that on every compact set $K\subset D$,
\begin{align}\label{eq:discrete-score-uniform}
    \sup_{\b{\theta}\in K}\max_{1\leq i\leq N}\abs{\nabla_{\b{\theta}}\log m^i(\b{\theta})-\b{s}_{\b{\theta}}(\b{z}^i)}&\longrightarrow0.
\end{align}
\begin{enumerate}[label=(\roman*), ref=(\roman*)]
    \item\label{thm:derivatives:i} \emph{Potential derivatives.} The map $\b{\theta}\mapsto\varphi_{\b{\theta}}$ belongs to $C^1(D;L^2(\mu))$. For each $\b{\theta}\in D$ and $1\leq a\leq r$, the partial derivative $\partial_{\theta_a}\varphi_{\b{\theta}}\in H^1(\X)$ is the unique mean-zero weak solution of \eqref{eq:LMA}, in the sense of \eqref{eq:weak-operator}, for $H=D^2\varphi_{\b{\theta}}$ with right-hand side $s_{\b{\theta},a}\circ\nabla\varphi_{\b{\theta}}$. Moreover, for every compact set $K\subset D$,
    \begin{align}\label{eq:uniform-potential-derivatives}
        \sup_{\b{\theta}\in K}\norm{\nabla_{\b{\theta}}\varphi_{N,\b{\theta}}-\nabla_{\b{\theta}}\varphi_{\b{\theta}}}_{L^2(\mu;\R^r)}\longrightarrow0.
    \end{align}
    \item\label{thm:derivatives:ii} \emph{Averaged observations.} If in addition $\rho\in C^1(\X)$ and $\b{g}_1,\dots,\b{g}_q\in C^1(\X;\R^d)$ satisfy $\b{g}_\ell\cdot\vu{n}_{\X}=0$ $\H^{d-1}$-almost everywhere on $\partial\X$, which holds whenever each $\b{g}_\ell$ has compact support in $\inter\X$, then the averaged observations $\b{S},\b{S}_N:D\to\R^q$ with components
    \begin{align*}
        S_\ell(\b{\theta})=\int_{\X}\b{g}_\ell\cdot\nabla\varphi_{\b{\theta}}\d\mu,
        \qquad
        S_{N,\ell}(\b{\theta})=\int_{\X}\b{g}_\ell\cdot\nabla\varphi_{N,\b{\theta}}\d\mu
    \end{align*}
    belong to $C^1(D;\R^q)$, with $\b{S}_N\to\b{S}$ and $D_{\b{\theta}}\b{S}_N\to D_{\b{\theta}}\b{S}$ uniformly on every compact set $K\subset D$.
\end{enumerate}
\end{maintheorem}

We prove \Cref{thm:derivatives} in \Cref{sec:review-sensitivity}, where \Cref{rmk:review-quadrature} verifies \ref{hyp:A2} and \eqref{eq:discrete-score-uniform} for two standard discretisations, namely cell integrals over shrinking partitions of $Y$ and renormalised positive quadrature weights. For observations with additive Gaussian noise, \Cref{cor:gaussian-inference} deduces uniform convergence of negative log-likelihoods, gradients, and Fisher information matrices, together with convergence of exact non-linear posteriors and of linearised Gaussian approximations.

If the support of $\nu$ is disconnected, the transport map $\nabla\varphi$ cannot be continuous on $\inter\X$, and \ref{hyp:R} fails.
In the language of functions of bounded variation, $\nabla\varphi$ then has a jump set \cite{Ambrosio:2000}.
We treat the separated-component regime, made precise by Assumption~\ref{hyp:J} in \Cref{sec:laguerre-jumps}.

The support of $\nu$ consists of finitely many sets $Y_1,\dots,Y_k$ at positive mutual distance, and transport onto each component is as regular as in \ref{hyp:R}.
The interiors of the regions sent to these components form open sets $\X_1,\dots,\X_k$, leaving the tear, or jump set, $\Sigma:=\inter\X\smallsetminus\bigcup_{i=1}^k\X_i$ with boundary $\partial\Sigma:=\bar\Sigma\cap\partial\X$.
By \Cref{lem:jump-structure}, $\Sigma$ is a $C^{1,1}$ hypersurface away from a set of finite $\H^{d-2}$-measure.

Near a point of $\Sigma$ that separates $\X_i$ from $\X_j$ with $i<j$, let $\vu{n}$ be the unit normal to $\Sigma$ pointing into $\X_j$.
For $u\in H^1(\inter\X\smallsetminus\Sigma)$, write $u^-$ and $u^+$ for its one-sided traces on $\Sigma$ from $\X_i$ and from $\X_j$, defined in the local graph cylinders of \Cref{lem:jump-structure}, and set $[u]=u^+-u^-$.
The jump $\qty[\nabla\varphi]=\nabla\varphi^+-\nabla\varphi^-$ is normal to $\Sigma$, and its length $\abs{[\nabla\varphi]}$ is bounded below by the smallest distance between distinct sets $Y_i$.
The Hessian of $\varphi$ then has a jump part,
\[
    D^2\varphi=H\d\b{x}+\abs{\qty[\nabla\varphi]}\vu{n}\otimes\vu{n}\,\H^{d-1}\restriction_{\Sigma}.
\]
Compare this with the discrete Hessian \eqref{eq:discrete-hessian}, where every facet carries a jump.
In the limit most of these jumps spread into the absolutely continuous part, but some survive on $\Sigma$.

\begin{maintheorem}[Discontinuous transport maps]\label{thm:jumps}
Let $d\geq2$, and assume \ref{hyp:A1}, \ref{hyp:A2} and \ref{hyp:J}.
Define $\Qq:L^2(\mu)\to[0,+\infty]$ by
\begin{align*} \Qq(u)=\int_{\X\smallsetminus \Sigma}\nabla u\cdot H^{-1}\nabla u\d\mu+\int_\Sigma\frac{\rho\qty[u]^2}{\abs{\qty[\nabla\varphi]}}\d\H^{d-1} \end{align*}
for $u\in H^1(\inter\X\smallsetminus\Sigma)$, and $\Qq(u)=+\infty$ otherwise, with domain $D(\Qq)=\set{u\in L^2(\mu):\Qq(u)<\infty}$.
Then $\Qq$ is closed and densely defined on $L^2(\mu)$, so it defines an unbounded self-adjoint operator $\Ll:D(\Ll)\to L^2(\mu)$ via \eqref{eq:weak-operator}: for $u\in D(\Ll)$ and $b\in L^2(\mu)$,
\begin{align*}
    \Ll u=b \iff \int_{\X\smallsetminus\Sigma}\nabla u\cdot H^{-1}\nabla v\d\mu+\int_\Sigma\frac{\rho\,[u][v]}{\abs{[\nabla\varphi]}}\d\H^{d-1}=\int_{\X} bv\d\mu \qquad \text{for all }v\in D(\Qq).
\end{align*}
\begin{enumerate}[label=(\roman*), ref=(\roman*)]
    \item\label{thm:jumps:i} \emph{Solutions.} Suppose $\bar{\b{b}}_N=0$ and $I_N\b{b}_N\rightharpoonup b$ in $L^2(\mu)$. The mean-zero solutions $\b{u}_N$ of \eqref{eq:graph-equation} and $u\in D(\Ll)$ of $\Ll u=b$ satisfy
    \begin{align*} I_N\b{u}_N\longrightarrow u\ \text{in }L^2(\mu),\qquad Q_N(\b{u}_N)\longrightarrow \Qq(u), \end{align*}
    and $\norm{\b{u}_N-\b{s}_N}_m+Q_N(\b{u}_N-\b{s}_N)^{1/2}\to0$ for every recovery sequence $\b{s}_N$ of $u$.
    \item\label{thm:jumps:ii} \emph{Spectra.} With $\lambda_{N,k},\lambda_k$ and $\Pi_{N,k},\Pi_k$ as in \crefpart{thm:main}{thm:main:ii} for $A_N$ and $\Ll$,
    \begin{align*}
        \lambda_{N,k}&\longrightarrow\lambda_k &&\text{for every }k\geq1,\\
        \norm{\Pi_{N,k}-\Pi_k}_{L^2(\mu)\to L^2(\mu)}&\longrightarrow0 &&\text{whenever }\lambda_k<\lambda_{k+1}.
    \end{align*}
\end{enumerate}
\end{maintheorem}

The sets $\X_i$ stay coupled, although $u$ may jump across $\Sigma$.
Formally, $\Ll u=b$ with zero $\mu$-mean is the coupled Neumann--transmission problem
\begin{align*}
    \Ll u=-\rho^{-1}\nabla\cdot(\rho H^{-1}\nabla u)&=b &&\text{on }\X\smallsetminus\Sigma,\\
    H^{-1}\nabla u\cdot\vu{n}_{\X}&=0 &&\text{on }\partial\X\smallsetminus\partial\Sigma,\\
    H^{-1}\nabla u^+\cdot\vu{n}=H^{-1}\nabla u^-\cdot\vu{n}&=\frac{\qty[u]}{\abs{\qty[\nabla\varphi]}} &&\text{on }\Sigma,\\
    \int_{\X} u\d\mu&=0.
\end{align*}
The flux is continuous across $\Sigma$ and proportional to the jump of $u$, so a larger transport jump lowers the penalty for a given jump of $u$.

In the discrete approximation, cell boundaries need not align with $\Sigma$.
To construct a recovery sequence, we interpolate linearly between the two traces of $u$ along the subgradient segment joining the two one-sided transport values. 
Changing by $[u]$ over length $\abs{\qty[\nabla\varphi]}$ gives slope $[u]/\abs{\qty[\nabla\varphi]}$ and hence the surface term $\rho[u]^2/\abs{\qty[\nabla\varphi]}$.
A discontinuity can lower the spectral gap $\lambda_2$ by more than a factor of three (\Cref{sec:interface-experiment}).

\subsubsection*{Idea of the proofs}\label{sec:idea}
The graph solution $\b{u}_N$ minimises $\tfrac12 Q_N(\b{v})-\langle\b{b}_N,\b{v}\rangle_m$ among mean-zero vectors $\b{v}\in\R^N$. Passing to the limit relies on four estimates, assembled abstractly in \Cref{prop:convergence} (\Cref{app:framework}):
\begin{itemize}[leftmargin=1.5em, itemsep=2pt]
    \item \emph{Poincaré inequality:} tracing straight segments across cells bounds $\norm{\b{v}-\bar{\b{v}}\b{1}}_m^2\leq C_P Q_N(\b{v})$ uniformly in $N$.
    \item \emph{Compactness:} the same segment bound yields strong $L^2(\mu)$-precompactness of bounded-energy cell functions $I_N\b{v}_N$.
    \item \emph{Lower bound:} testing against smooth fluxes $\b{\psi}\in C_c^\infty(\inter\X;\R^d)$ and using $D^2\varphi_N\rightharpoonup^* D^2\varphi$ gives $\liminf_N Q_N(\b{v}_N)\geq\Qq(v)$.
    \item \emph{Recovery:} sampling at the pulled-back seeds \eqref{eq:pulled-back-seeds}, together with linear interpolation along subgradient segments across a tear, constructs recovery sequences attaining $\Qq(v)$.
\end{itemize}
Uniqueness of the continuum minimiser identifies the limit of the whole sequence, and the same four estimates yield convergence of eigenvalues and spectral projections.

%% file: sections/fourestimates.tex
\section{The four estimates}\label{sec:laguerre-variable-density}\label{sec:gap}\label{sec:lower-bound}\label{sec:laguerre-conformity}\label{sec:laguerre-recovery}

The segment estimate below gives both a uniform Poincaré inequality and compactness under \ref{hyp:A1}. Under \ref{hyp:A2}, weak-$*$ convergence of the discrete Hessian measures yields a lower bound for every limiting potential, and under \ref{hyp:R} we identify this bound and construct recovery sequences attaining it. Write $\rho_-=\min_{\X}\rho$ and $\rho_+=\max_{\X}\rho$.

\subsection{The Poincaré inequality}

Mérigot, Delalande and Chazal \cite[Proposition~3.4]{Merigot:2020} prove a discrete Poincaré inequality for the uniform density on a convex domain.
Their segment argument uses only the convexity of $\X$, so it extends to a density between $\rho_-$ and $\rho_+$.
\begin{lemma}[Poincaré inequality]\label{lem:poincare}\label{thm:ot-gap}\label{lem:ot-weighted-gap}\label{lem:ot-uniform-gap}\label{lem:review-known-gap}
    Assume \ref{hyp:A1}.
    For every $\b{u}\in\R^N$,
    \[
         \norm{\b{u}-\bar{\b{u}}\b{1}}_m^2\leq C_P Q_N(\b{u}),
    \]
    where
    \begin{align*} 
        C_P=\frac{\rho_+}{2\rho_-\abs{\X}}\diam\Y\int_{\X-\X}\abs{\b{\delta}}\d\b{\delta},\qquad \X-\X=\set{\b{x}'-\b{x}:\b{x},\b{x}'\in\X}. 
    \end{align*}
\end{lemma}

\begin{proof}
Write $u=I_N\b{u}$, and $\X_{\b{\delta}}=\X\cap(\X-\b{\delta})$ for $\b{\delta}\in\R^d$.

\emph{Translation estimate.}
    We show that for every $\b{\delta}\in\R^d$,
    \begin{align}\label{eq:translation} \int_{\X_{\b{\delta}}}\abs{u(\b{x}+\b{\delta})-u(\b{x})}^2\d\b{x}&\leq\diam\Y\,\abs{\b{\delta}}\sum_{\qty{i,j}\in E}\frac{\H^{d-1}(F^{ij})}{\abs{\b{z}^j-\b{z}^i}}(u^j-u^i)^2\\ &\leq\frac{\diam\Y}{\rho_-}\abs{\b{\delta}}Q_N(\b{u}).\notag \end{align}
    This is the segment argument in the supplementary proof of \cite[Proposition~3.4]{Merigot:2020}, which adapts a finite-volume estimate \cite{Eymard:2000}.
    Fix $\b{\delta}\neq0$.
    Since $\X$ is convex, the segment $[\b{x},\b{x}+\b{\delta}]$ lies in $\X$ for every $\b{x}\in\X_{\b{\delta}}$.
    By \Cref{sec:hessian}, every point belonging to three distinct cells, or to two non-neighbouring cells, lies in one of finitely many affine subspaces of dimension at most $d-2$.
    The starting points $\b{x}$ whose segment $[\b{x},\b{x}+\b{\delta}]$ meets one of these subspaces therefore lie in a finite union of affine subspaces of dimension at most $d-1$.
    So for almost every $\b{x}\in\X_{\b{\delta}}$, the segment avoids them, and its endpoints lie on no hyperplane $f^{ij}$.

    For such $\b{x}$, the segment traverses cells $L^{k_0},L^{k_1},\dots,L^{k_M}$ with $\b{x}\in L^{k_0}$ and $\b{x}+\b{\delta}\in L^{k_M}$, and consecutive cells are neighbours.
    It leaves $L^{k_{\ell-1}}$ through $F^{k_{\ell-1}k_\ell}$, so $\vu{n}^{k_{\ell-1}k_\ell}\cdot\b{\delta}>0$.
    By \eqref{eq:normal}, the seed increments $(\b{z}^{k_\ell}-\b{z}^{k_{\ell-1}})\cdot\b{\delta}=\abs{\b{z}^{k_\ell}-\b{z}^{k_{\ell-1}}}\,\vu{n}^{k_{\ell-1}k_\ell}\cdot\b{\delta}$ are therefore positive.
    They telescope to $(\b{z}^{k_M}-\b{z}^{k_0})\cdot\b{\delta}\leq\diam\Y\abs{\b{\delta}}$.
    Hence, with all sums over $1\leq\ell\leq M$,
    \begin{align*}
        \abs{u(\b{x}+\b{\delta})-u(\b{x})}^2&=\qty(\sum_{\ell}\qty(u^{k_\ell}-u^{k_{\ell-1}}))^2 &&\text{[telescoping]}\\
        &\leq\qty(\sum_{\ell}(\b{z}^{k_\ell}-\b{z}^{k_{\ell-1}})\cdot\b{\delta})\qty(\sum_{\ell}\frac{\qty(u^{k_\ell}-u^{k_{\ell-1}})^2}{(\b{z}^{k_\ell}-\b{z}^{k_{\ell-1}})\cdot\b{\delta}}) &&\text{[Cauchy--Schwarz]}\\
        &\leq\diam\Y\abs{\b{\delta}}\sum_{\ell}\frac{\qty(u^{k_\ell}-u^{k_{\ell-1}})^2}{\abs{\b{z}^{k_\ell}-\b{z}^{k_{\ell-1}}}\,\vu{n}^{k_{\ell-1}k_\ell}\cdot\b{\delta}}. &&\text{[telescoping, \eqref{eq:normal}]}
    \end{align*}
    The segment is not contained in $f^{ij}$, so it crosses $F^{ij}$ at most once.
    It does so only if $\b{x}$ lies in the prism $F^{ij}-[0,1]\b{\delta}$, whose volume is $\H^{d-1}(F^{ij})\abs{\vu{n}^{ij}\cdot\b{\delta}}$.
    When we integrate over $\b{x}$, this volume cancels the factor $\vu{n}^{ij}\cdot\b{\delta}$ in the denominator, which proves the first inequality of \eqref{eq:translation}.
    The second follows from $m^{ij}\geq\rho_-\H^{d-1}(F^{ij})$.
    
    \emph{Variance identity.}
    By \eqref{eq:isometry}, $\bar{\b{u}}=\int_{\X} u\d\mu$, so the mass mean minimises $t\mapsto\int_{\X}\abs{u-t}^2\d\mu$ over $t\in\R$.
    The Lebesgue mean minimises $t\mapsto\int_{\X}\abs{u-t}^2\d\b{x}$, and the variance identity gives the minimum.
    So
    \begin{align*}
        \norm{\b{u}-\bar{\b{u}}\b{1}}_m^2&=\min_{t\in\R}\int_{\X}\abs{u-t}^2\d\mu &&\text{[by \eqref{eq:isometry}, minimality of $\bar{\b{u}}$]}\\
        &\leq\rho_+\min_{t\in\R}\int_{\X}\abs{u-t}^2\d\b{x} &&\text{[$\rho\leq\rho_+$]}\\
        &=\frac{\rho_+}{2\abs{\X}}\int_{\X\times\X}\abs{u(\b{x}')-u(\b{x})}^2\d\b{x}\d\b{x}' &&\text{[variance identity]}\\
        &=\frac{\rho_+}{2\abs{\X}}\int_{\X-\X}\int_{\X_{\b{\delta}}}\abs{u(\b{x}+\b{\delta})-u(\b{x})}^2\d\b{x}\d\b{\delta} &&\text{[$\b{x}'=\b{x}+\b{\delta}$, Fubini]}\\
        &\leq\frac{\rho_+}{2\rho_-\abs{\X}}\diam\Y\int_{\X-\X}\abs{\b{\delta}}\d\b{\delta}\,Q_N(\b{u}). &&\text{[by \eqref{eq:translation}]}
    \end{align*}
    This is the stated inequality.
\end{proof}

A vector with zero energy is therefore constant.
So the kernel of $L_N$ consists of the constant vectors, and the cell graph is connected.
In terms of the eigenvalues of $A_N$, the lemma says that $\lambda_{N,2}\geq C_P^{-1}$ for every $N\geq2$.

\subsection{Compactness}

The translation estimate also gives compactness. Averaging over balls intersected with $\X$ gives compact operators that approximate the cell functions uniformly on sets of bounded energy.

\begin{lemma}[Compactness]\label{lem:compactness}\label{lem:ot-compactness}\label{lem:review-compactness}
    Assume \ref{hyp:A1}.
    For every $N$ let $\b{u}_N\in\R^N$, and suppose that
    \begin{align*} \sup_N\qty(\norm{\b{u}_N}_m^2+Q_N(\b{u}_N))<\infty . \end{align*}
    Then a subsequence of $I_N\b{u}_N$ converges strongly in $L^2(\mu)$.
\end{lemma}

\begin{proof}
    Write $u_N=I_N\b{u}_N$ and, for $0<r\leq\diam\X$, let $\Aa_r$ be the averaging operator
    \begin{align*} \Aa_rf(\b{x})&=\int_{\X}K_r(\b{x},\b{x}')f(\b{x}')\d\b{x}', \qquad K_r(\b{x},\b{x}'):=\frac{\1_{\abs{\b{x}-\b{x}'}<r}}{\abs{\X\cap B_r(\b{x})}}. \end{align*}
    By convexity, $\X\cap B_r(\b{x})$ contains the scaled copy $\b{x}+(r/\diam\X)(\X-\b{x})$ of $\X$.
    So $\abs{\X\cap B_r(\b{x})}\geq\abs{\X}(r/\diam\X)^d$, and $K_r$ is bounded.
    Because $K_r$ is bounded on $\X\times\X$, it is square integrable, so $\Aa_r$ is Hilbert--Schmidt and hence compact on $L^2(\X)$ \cite[Theorems~VI.22 and~VI.23]{Reed:1980}.
    Since $\rho_-\leq\rho\leq\rho_+$, the $L^2(\X)$ and $L^2(\mu)$ norms are equivalent, so $\Aa_r$ is also compact on $L^2(\mu)$.
    By the isometry \eqref{eq:isometry}, the sequence $(u_N)$ is bounded in $L^2(\mu)$, so $(\Aa_r u_N)$ is relatively compact in $L^2(\mu)$.
    
    Next, $\Aa_r$ is close to the identity on sets of bounded energy.
    Since $\int_{\X} K_r(\b{x},\b{x}')\d\b{x}'=1$, we have $u_N(\b{x})-\Aa_ru_N(\b{x})=\int_{\X} K_r(\b{x},\b{x}')\qty(u_N(\b{x})-u_N(\b{x}'))\d\b{x}'$, and
    \begin{align*}
        \MoveEqLeft \norm{u_N-\Aa_r u_N}_{L^2(\mu)}^2\\
        &\leq\rho_+\int_{\X}\int_{\X} K_r(\b{x},\b{x}')\abs{u_N(\b{x}')-u_N(\b{x})}^2\d\b{x}'\d\b{x} &&\text{[Jensen, $\rho\leq\rho_+$]}\\
        &\leq\frac{\rho_+(\diam\X)^d}{\abs{\X}r^d}\int_{B_r(\b{0})}\int_{\X_{\b{\delta}}}\abs{u_N(\b{x}+\b{\delta})-u_N(\b{x})}^2\d\b{x}\d\b{\delta} &&\text{[volume bound, $\b{x}'=\b{x}+\b{\delta}$]}\\
        &\leq\frac{\rho_+(\diam\X)^d\diam\Y}{\rho_-\abs{\X}r^d}\int_{B_r(\b{0})}\abs{\b{\delta}}\d\b{\delta}\,Q_N(\b{u}_N) &&\text{[by \eqref{eq:translation}]}\\
        &\leq\frac{\rho_+(\diam\X)^d\diam\Y\abs{B_1(\b{0})}}{\rho_-\abs{\X}}\,r\,Q_N(\b{u}_N). &&\text{[$\abs{\b{\delta}}<r$ on $B_r(\b{0})$]}
    \end{align*}
    By the energy bound, the right-hand side tends to zero as $r\downarrow0$, uniformly in $N$.
    
    Let $\eps>0$ and choose $r$ so that every $u_N$ lies within $\eps/2$ of $\Aa_ru_N$.
    The relatively compact set $\set{\Aa_ru_N}$ is covered by finitely many balls of radius $\eps/2$.
    The balls with the same centres and radius $\eps$ cover $\set{u_N}$.
    So $(u_N)$ is totally bounded in $L^2(\mu)$, and it has a convergent subsequence.
\end{proof}

\subsection{The lower bound}

The energy measures differences between neighbouring cells, a discrete gradient.
Convergence of the cell functions in $L^2(\mu)$ does not control these gradients.
Completing the square therefore writes the energy as a supremum of functionals that are weakly continuous in $u$.
For the Dirichlet energy, lower semicontinuity follows from
\[
    \int\abs{\nabla u}^2\d\b{x}=\sup_{\b{\psi}}\qty{-2\int u\nabla\cdot\b{\psi}\d\b{x}-\int\abs{\b{\psi}}^2\d\b{x}},
\]
since each bracket depends weakly continuously on $u$.
The lemma below is the anisotropic and discrete version of this identity.

\begin{lemma}[Lower bound]\label{lem:lower-bound}\label{lem:ot-liminf}\label{lem:ot-weighted-liminf}\label{lem:review-geometric-liminf}
    Assume \ref{hyp:A1} and \ref{hyp:A2}.
    For every $N$ let $\b{u}_N\in\R^N$, and suppose that $I_N\b{u}_N$ converges weakly in $L^2(\mu)$ to some $u$.
    \begin{enumerate}[label=(\alph*), ref=(\alph*)]
        \item\label{lem:lower-bound:a} Then
          \begin{align*} \liminf_{N\to\infty}Q_N(\b{u}_N)\geq\sup_{\b{\psi}\in C_c^\infty(\inter\X;\R^d)}\qty{-2\int_{\X} u\nabla\cdot\b{\psi}\d\b{x}-\int_{\inter\X}\frac1\rho\,\b{\psi}\otimes\b{\psi}\contr\d D^2\varphi}=: \tl{\Qq}(u). \end{align*}
        \item\label{lem:lower-bound:b} Moreover, if \ref{hyp:R} holds, then $ \tl{\Qq}(u)=\Qq(u)$ for $u\in H^1(\X)$, and $\tl{\Qq}(u)=+\infty$ otherwise.
    \end{enumerate}
\end{lemma}

\begin{proof}
    Fix $\b{\psi}\in C_c^\infty(\inter\X;\R^d)$.
    We first show that for every $N$,
    \begin{equation}\label{eq:discrete-lower-bound} 
        Q_N(\b{u}_N)\geq-2\int_{\X} I_N\b{u}_N\nabla\cdot\b{\psi}\d\b{x}-\int_{\inter\X}\frac1\rho\,\b{\psi}\otimes\b{\psi}\contr\d D^2\varphi_N . 
    \end{equation}
    Orient each edge from $i$ to $j$ for $i<j$ and let $g^{ij}=\int_{F^{ij}}\b{\psi}\cdot\vu{n}^{ij}\d\H^{d-1}$ be its flux.
    By \Cref{sec:hessian}, up to an $\H^{d-1}$-null set, the boundary of $L^i$ inside $\inter\X$ is the union of the facets $F^{ij}$ with $j\sim i$, with outward normals $\vu{n}^{ij}=-\vu{n}^{ji}$.
    There is no flux through $\partial\X$ because $\b{\psi}$ has compact support in $\inter\X$.
    So the divergence theorem on each cell gives
    \[
        \sum_{\qty{i,j}\in E}(u_N^j-u_N^i)g^{ij}=-\sum_{i=1}^Nu_N^i\int_{L^i}\nabla\cdot\b{\psi}\d\b{x}=-\int_{\X} I_N\b{u}_N\nabla\cdot\b{\psi}\d\b{x}. 
    \]
    By Cauchy--Schwarz on each facet with the weight $\rho$, $(g^{ij})^2\leq m^{ij}\int_{F^{ij}}(\b{\psi}\cdot\vu{n}^{ij})^2\rho^{-1}\d\H^{d-1}$, so
    \[ 
        \frac{(g^{ij})^2}{\tau^{ij}}\leq\abs{\b{z}^j-\b{z}^i}\int_{F^{ij}}\frac{(\b{\psi}\cdot\vu{n}^{ij})^2}{\rho}\d\H^{d-1}. 
    \]
    For each edge, $\tau^{ij}(u_N^j-u_N^i)^2\geq 2(u_N^j-u_N^i)g^{ij}-(g^{ij})^2/\tau^{ij}$, since the difference is a square.
    Summing over the edges and using the facet formula \eqref{eq:discrete-hessian} proves \eqref{eq:discrete-lower-bound}.
    
    We now let $N\to\infty$ in \eqref{eq:discrete-lower-bound}.
    Its linear term converges by weak convergence in $L^2(\mu)$, tested against $(\nabla\cdot\b{\psi})/\rho\in L^2(\mu)$.
    Its quadratic term converges because $\b{\psi}\otimes\b{\psi}/\rho$ is continuous with compact support in $\inter\X$, and $D^2\varphi_N\rightharpoonup^* D^2\varphi$ on $\inter\X$ by \Cref{sec:hessian}.
    Taking the supremum over test fields proves \ref{lem:lower-bound:a}.
    
    Under \ref{hyp:R}, equip $L^2(\X;\R^d)$ with the weighted inner product and norm
    \[
        \langle\b{\phi},\b{\psi}\rangle_*=\int_{\X}\frac1\rho\,\b{\phi}\cdot H\b{\psi}\d\b{x}, \qquad \norm{\b{\psi}}_*^2=\langle\b{\psi},\b{\psi}\rangle_*,
    \]
    and write $\ell_u(\b{\psi})=-\int_{\X} u\nabla\cdot\b{\psi}\d\b{x}$, so that
    \begin{equation}\label{eq:q-sup-norm}
        \tl{\Qq}(u)=\sup_{\b{\psi}\in C_c^\infty(\inter\X;\R^d)}\qty{2\ell_u(\b{\psi})-\norm{\b{\psi}}_*^2}.
    \end{equation}
    For each non-zero $\b{\psi}\in C_c^\infty(\inter\X;\R^d)$, the bracket in \eqref{eq:q-sup-norm} at $t\b{\psi}$ is $2t\ell_u(\b{\psi})-t^2\norm{\b{\psi}}_*^2$.
    It is largest at $t=\ell_u(\b{\psi})/\norm{\b{\psi}}_*^2$, where it equals $\ell_u(\b{\psi})^2/ \norm{\b{\psi}}_*^2$.
    Hence
    \begin{equation}\label{eq:S-quotient} 
        \tl{\Qq}(u)=\sup_{\substack{\b{\psi}\in C_c^\infty(\inter\X;\R^d)
        \\ 
        \b{\psi}\neq 0}}\frac{\ell_u(\b{\psi})^2}{\norm{\b{\psi}}_*^2}. 
    \end{equation}
    Because $H$ and $\rho$ satisfy two-sided positive bounds, $\norm{\cdot}_*$ is equivalent to the standard $L^2(\X;\R^d)$ norm, so $C_c^\infty(\inter\X;\R^d)$ is dense in $(L^2(\X;\R^d),\norm{\cdot}_*)$.
    The supremum \eqref{eq:S-quotient} is therefore the squared $\norm{\cdot}_*$-dual norm of $\ell_u$, which is finite if and only if $\ell_u$ extends to a bounded linear functional on $L^2(\X;\R^d)$.
    By Riesz representation in the standard $L^2(\X;\R^d)$ inner product, this holds if and only if $u$ has a distributional gradient in $L^2(\X;\R^d)$, that is, $u\in H^1(\X)$.
    When $u\in H^1(\X)$, we have
    \[
        \ell_u(\b{\psi})=\int_{\X}\nabla u\cdot\b{\psi}\d\b{x}=\langle\rho H^{-1}\nabla u,\b{\psi}\rangle_*,
    \]
    so the squared $\norm{\cdot}_*$-dual norm of $\ell_u$ is
    \[
        \norm{\rho H^{-1}\nabla u}_*^2=\int_{\X}\frac1\rho\,\rho H^{-1}\nabla u\cdot H\rho H^{-1}\nabla u\d\b{x}=\int_{\X}\nabla u\cdot H^{-1}\nabla u\d\mu=\Qq(u).
    \]
    This proves \ref{lem:lower-bound:b}.
\end{proof}

\crefpart{lem:lower-bound}{lem:lower-bound:a} assumes nothing about $D^2\varphi$, so the proof of \Cref{thm:jumps} reuses it.

\subsection{The recovery sequence}

By \Cref{lem:lower-bound}, to construct a recovery sequence for $u$ it suffices to ensure $I_N\b{s}_N\to u$ in $L^2(\mu)$ and $\limsup_{N\to\infty}Q_N(\b{s}_N)\leq\Qq(u)$. We first do this for functions $u=\psi\circ\nabla\varphi$ with $\psi$ smooth on the target.

We sample $u$ at the pulled-back seeds $\b{x}^i=\nabla\varphi^*(\b{z}^i)$. At an interior pulled-back seed, $u(\b{x}^i)=\psi(\b{z}^i)$, so differences of samples are controlled by the distance between seeds. Cell centroids can be equally good for approximating the function in $L^2(\mu)$ and still give the wrong energy. The following example shows why.

\begin{example}[Centroids give the wrong limit]\label{ex:centroids}
    Let $\X=[0,1]$, with the uniform source and equal masses $m^i=1/N$.
    For any increasing seeds, the cells and their centroids are
    \[
        L^i=\qty[\frac{i-1}{N},\frac{i}{N}],
        \qquad
        C^i=\frac{i-\frac12}{N}.
    \]
    Let $0<\alpha<\frac12$, and choose seeds with alternating gaps,
    \[
        z^1=\frac{1}{2N},
        \qquad
        z^{i+1}-z^i=\frac{1+2\alpha(-1)^i}{N}.
    \]
    The seeds lie within $2\alpha/N$ of the centroids, so \ref{hyp:A2} holds and the limit potential is $x^2/2$.
    The offsets $z^i-C^i$ tend to zero, yet their consecutive differences are of the same order as the seed gaps.
    Each facet is a point where the density equals one, so
    \[
        \tau^{i,i+1}=\frac{1}{z^{i+1}-z^i}.
    \]
    Let $u$ be smooth on $[0,1]$.

    \emph{Centroid samples.}
    Since $C^{i+1}-C^i=1/N$, the samples $u^i=u(C^i)$ satisfy $u^{i+1}-u^i=u'(C^i)/N+O(N^{-2})$.
    So
    \begin{align*} Q_N(\b{u})=\frac1N\sum_{i=1}^{N-1}\frac{u'(C^i)^2}{1+2\alpha(-1)^i}+O(N^{-1}), \end{align*}
    which converges to
    \[
        \frac12\qty(\frac{1}{1+2\alpha}+\frac{1}{1-2\alpha})\int_0^1u'^2\d x=\frac{1}{1-4\alpha^2}\int_0^1u'^2\d x .
    \]

    \emph{Samples at the pulled-back seeds.}
    The limit potential is $x^2/2$, so the pulled-back seeds are the seeds themselves.
    The samples $u^i=u(z^i)$ give
    \begin{align*} Q_N(\b{u})=\int_{z^1}^{z^N}\abs{v_N'}^2\d y\longrightarrow\int_0^1u'^2\d x , \end{align*}
    where $v_N$ is the piecewise-linear interpolant of the points $(z^i,u(z^i))$.
\end{example}

Under \ref{hyp:R}, the transport map $\b{T}:=\nabla\varphi$, extended continuously to $\X$, is bi-Lipschitz, which makes sampling at the pulled-back seeds work.
It is $\Lambda$-Lipschitz on $\X$ by the discussion after \ref{hyp:R}, and $\nabla\varphi^*$ is $\lambda^{-1}$-Lipschitz by \eqref{eq:cocoercive}.
On $\inter\X$, $\nabla\varphi^*\circ\b{T}$ is the identity by \eqref{eq:subgradient-inverse-main}, so $\abs{\b{x}-\b{x}'}=\abs{\nabla\varphi^*(\b{T}(\b{x}))-\nabla\varphi^*(\b{T}(\b{x}'))}\leq\lambda^{-1}\abs{\b{T}(\b{x})-\b{T}(\b{x}')}$.
By continuity up to the boundary,
\begin{equation}\label{eq:bi-lipschitz} 
    \lambda\abs{\b{x}-\b{x}'}\leq\abs{\b{T}(\b{x})-\b{T}(\b{x}')}\leq\Lambda\abs{\b{x}-\b{x}'},\qquad \b{x},\b{x}'\in\X. 
\end{equation}
By invariance of domain \cite[Theorem~2B.3]{Hatcher:2002}, $\b{T}(\inter\X)$ is open in $\R^d$.

We first establish two geometric estimates for the pulled-back seeds that use only the lower Hessian bound. In particular, they still apply when the transport map jumps across an interface.

\begin{lemma}[Cell size and energy near the boundary]\label{lem:sample-geometry}
    Assume \ref{hyp:A1}, \ref{hyp:A2}, and $D^2\varphi\geq\lambda I$ in the sense of distributions on $\inter\X$ for some $\lambda>0$.
    With $\eps_N$ as in \eqref{eq:potentials-converge}, every Laguerre cell satisfies
    \begin{equation}\label{eq:cells-shrink} 
        \sup_{\b{x}\in L^i}\abs{\b{x}-\b{x}^i}\leq r_N,\qquad r_N=2\sqrt{\eps_N/\lambda}\longrightarrow0. 
    \end{equation}
    For $t>0$ put $K_t=\qty{\b{x}\in\X:\dist(\b{x},\partial\X)\leq t}$.
    Fix $\delta>0$, and let $v$ be defined on $K_\delta$ and $L$-Lipschitz along every segment contained in $K_\delta$.
    If $v_N^i=v(\b{x}^i)$ whenever $\b{x}^i\in K_\delta$, then
    \begin{equation}\label{eq:boundary-layer}   
        \lim_{\eta\downarrow0}\limsup_{N\to\infty}\sum_{\dist(F^{ij},\partial\X)<\eta}\tau^{ij}(v_N^j-v_N^i)^2=0. 
    \end{equation}
\end{lemma}

\begin{proof}
    Let $\b{x}\in L^i$.
    By \eqref{eq:discrete-potential}, $\varphi_N$ is at least its $i$th affine function, with equality on $L^i$, so $\b{x}$ minimises $\b{x}'\mapsto\varphi_N(\b{x}')-\b{z}^i\cdot\b{x}'$ over $\X$.
    The function $\b{x}'\mapsto\varphi(\b{x}')-\b{z}^i\cdot\b{x}'$ is minimised over $\X$ at $\b{x}^i$, by \Cref{sec:vertices}, and it is $\lambda$-strongly convex.
    So
    \begin{align*}
        \tfrac\lambda2\abs{\b{x}-\b{x}^i}^2&\leq\qty(\varphi(\b{x})-\b{z}^i\cdot\b{x})-\qty(\varphi(\b{x}^i)-\b{z}^i\cdot\b{x}^i) &&\text{[strong convexity, $\b{x}^i$ minimiser]}\\
        &\leq\qty(\varphi_N(\b{x})-\b{z}^i\cdot\b{x})-\qty(\varphi_N(\b{x}^i)-\b{z}^i\cdot\b{x}^i)+2\eps_N &&\text{[$\abs{\varphi-\varphi_N}\leq\eps_N$]}\\
        &\leq2\eps_N. &&\text{[$\b{x}$ minimiser]}
    \end{align*}
    
    To bound the boundary-layer energy without mesh regularity, we dominate the facet weights using the distributional divergence of $\b{X}_N:=\sum_{i=1}^N\b{x}^i\1_{L^i}$, which approximates the identity on $\X$.
    Its divergence in $\inter\X$ is the facet measure $\sigma_N$, extended by zero to $\partial\X$, whose density with respect to $\H^{d-1}$ on $F^{ij}$ is $(\b{x}^j-\b{x}^i)\cdot\vu{n}^{ij}$.
    By \eqref{eq:cocoercive} with $\b{y}=\b{z}^j$ and $\b{y}'=\b{z}^i$, together with \eqref{eq:normal},
    \begin{equation}\label{eq:bound-pull-back-seeds} 
        \lambda\abs{\b{x}^j-\b{x}^i}^2\leq\abs{\b{z}^j-\b{z}^i}(\b{x}^j-\b{x}^i)\cdot\vu{n}^{ij},
    \end{equation}
    so $\sigma_N$ is non-negative.
    By \eqref{eq:cells-shrink}, $\abs{\b{X}_N(\b{x})-\b{x}}\leq r_N$ on every cell interior and, via cell traces, on $\partial\X$.
    Integrating by parts on each cell and passing to the limit using the uniform convergence $\b{X}_N(\b{x})\to\b{x}$ gives, for every $g$ smooth near $\X$,
    \begin{align*} 
        \int_{\X} g\d\sigma_N
        &= \int_{\partial\X}g \b{X}_N\cdot\vu{n}_{\X}\d\H^{d-1}-\int_{\X} \b{X}_N\cdot\nabla g\d\b{x}\\
        &\longrightarrow \int_{\partial\X}g\b{x}\cdot\vu{n}_{\X}\d\H^{d-1}-\int_{\X} \b{x}\cdot\nabla g\d\b{x}
        =d\int_{\X} g\d\b{x}. 
    \end{align*}
    Taking $g=1$ bounds $\sigma_N(\X)$ uniformly, so smooth approximation yields narrow convergence $\sigma_N\rightharpoonup d\,\d\b{x}$ on $\X$.
    
    Fix $\eta>0$ with $2\eta<\delta$, and let $N$ be large enough that $2r_N\leq\eta$.
    Let $F^{ij}$ be a facet with $\dist(F^{ij},\partial\X)<\eta$, and pick $\b{x}\in F^{ij}\cap K_\eta$.
    Since $\b{x}\in L^i\cap L^j$, both pulled-back seeds lie within $r_N$ of $\b{x}$, and so does the segment between them, by convexity of the ball.
    So this segment lies in $K_{\eta+r_N}\subset K_\delta$.
    The facet lies in $L^i$, which has diameter at most $2r_N$, so $F^{ij}\subset K_{2\eta}$.
    The Lipschitz bound along the segment and \eqref{eq:bound-pull-back-seeds} give
    \[
        \sum_{\dist(F^{ij},\partial\X)<\eta}\tau^{ij}(v_N^j-v_N^i)^2 \leq \sum_{\dist(F^{ij},\partial\X)<\eta} L^2 \rho_+ \H^{d-1}(F^{ij}) \frac{\abs{\b{x}^j- \b{x}^i}^2}{\abs{\b{z}^j-\b{z}^i}}\leq\frac{L^2\rho_+}{\lambda}\sigma_N(K_{2\eta}). 
    \]
    By the portmanteau theorem, since $K_{2\eta}$ is closed and $\sigma_N\rightharpoonup d\,\d\b{x}$ narrowly on $\X$, we obtain $\limsup_N\sigma_N(K_{2\eta})\leq d\abs{K_{2\eta}}$, which vanishes as $\eta\downarrow0$ because $\abs{\partial\X}=0$. This proves \eqref{eq:boundary-layer}.
\end{proof}

\begin{lemma}[Recovery by sampling at the pulled-back seeds]\label{lem:recovery}\label{lem:ot-weighted-recovery}\label{lem:review-geometric-recovery}\label{lem:laguerre-density}\label{rem:why-pullback}
    Assume \ref{hyp:A1}, \ref{hyp:A2} and \ref{hyp:R}.
    \begin{enumerate}[label=(\alph*), ref=(\alph*)]
        \item\label{lem:recovery:a} Let $u=\psi\circ\b{T}$ for $\psi\in C_c^\infty(\R^d)$. The samples $s_N^i=u(\b{x}^i)$ at the pulled-back seeds form a recovery sequence for $u$ in the sense of \eqref{eq:recovery-sequence}.
        \item\label{lem:recovery:b} These functions $\psi\circ\b{T}$ are dense in $H^1(\X)$, and every $u\in H^1(\X)$ admits a recovery sequence.
    \end{enumerate}
\end{lemma}

\begin{proof}[Proof of \ref{lem:recovery:a}]
    Because $u=\psi\circ\b{T}$ is $\Lambda\norm{\nabla\psi}_\infty$-Lipschitz on $\X$ by \eqref{eq:bi-lipschitz}, \eqref{eq:cells-shrink} gives
    \begin{align*} \norm{I_N\b{s}_N-u}_{L^2(\mu)}\leq\Lambda\norm{\nabla\psi}_\infty r_N. \end{align*}
    
    For the energy, fix $\eta>0$ and $N$ large enough so that $r_N<\eta$. Whenever $\dist(F^{ij}, \partial\X)\geq\eta$, we have $\b{x}^i, \b{x}^j \in \inter\X$, so $\b{T}(\b{x}^i)=\b{z}^i$ and $\b{T}(\b{x}^j)=\b{z}^j$ by \eqref{eq:subgradient-inverse-main}, giving $s_N^i=\psi(\b{z}^i)$ and $s_N^j=\psi(\b{z}^j)$. As a result, writing $\b{y}(t):=\b{z}^i+t(\b{z}^j-\b{z}^i)$,
    \begin{align*}
      \frac{s_N^j-s_N^i}{\abs{\b{z}^j-\b{z}^i}}= \int_{0}^1 \nabla\psi(\b{y}(t))\cdot\vu{n}^{ij}\d t.
    \end{align*}
    For any $\b{x}\in F^{ij}$, both seeds $\b{z}^i=\b{T}(\b{x}^i)$ and $\b{z}^j=\b{T}(\b{x}^j)$, and thus every point $\b{y}(t)$ of the segment, lie within $\Lambda r_N$ of $\b{T}(\b{x})$ by \eqref{eq:cells-shrink} and \eqref{eq:bi-lipschitz}. 
    Thus, with $\b{a}=\nabla\psi\circ\b{T}$,
    \begin{align*} \abs{\frac{s_N^j-s_N^i}{\abs{\b{z}^j-\b{z}^i}}-\b{a}(\b{x})\cdot\vu{n}^{ij}}= \abs{\int_{0}^1 \qty(\nabla\psi(\b{y}(t))-\nabla \psi( \b{T}(\b{x})))\cdot\vu{n}^{ij}\d t}\leq\Lambda \norm{D^2\psi}_\infty r_N. \end{align*}
    Both terms inside the absolute value are bounded by $\norm{\nabla\psi}_\infty$.
    So the difference of their squares is at most $2\norm{\nabla\psi}_\infty$ times the bound above, and with $c_\psi=2\Lambda\norm{\nabla\psi}_\infty\norm{D^2\psi}_\infty$,
    \begin{equation}\label{eq:squared-bound}
        \qty(\frac{s_N^j-s_N^i}{\abs{\b{z}^j-\b{z}^i}})^2\leq \qty(\b{a}(\b{x})\cdot\vu{n}^{ij})^2+c_\psi r_N.
    \end{equation}
    
    Choose a cutoff $\zeta\in C_c^0(\inter\X)$ with $0\leq\zeta\leq1$ and equal to one at distance at least $\eta$ from the boundary. Multiply \eqref{eq:squared-bound} by $\rho(\b{x})\abs{\b{z}^j-\b{z}^i}$ and integrate over the facet. The factor of seed distance is precisely the weight in $D^2\varphi_N$ in \eqref{eq:discrete-hessian}. Summing and including the other facets on the right, whose contributions are non-negative, gives
    \begin{align*} \sum_{\dist(F^{ij},\partial\X)\geq\eta}\tau^{ij}(s_N^j-s_N^i)^2\leq\int_{\inter\X}\zeta\rho\,(\b{a}\otimes\b{a}+c_\psi r_N I)\contr\d D^2\varphi_N. \end{align*}
    The integrand $\zeta\rho\,\b{a}\otimes\b{a}$ is continuous with compact support in $\inter\X$, and $D^2\varphi_N\rightharpoonup^* H\d\b{x}$ on $\inter\X$ by \Cref{sec:hessian} and \ref{hyp:R}.
    So $\int\zeta\rho\,\b{a}\otimes\b{a}\contr\d D^2\varphi_N\to\int_{\X}\zeta\,\b{a}\cdot H\b{a}\d\mu$.
    The same convergence bounds $\int\zeta\rho\,I\contr\d D^2\varphi_N$, so the term with $c_\psi r_N$ tends to zero.

    By Rademacher's theorem, the Lipschitz map $\b{T}$ is differentiable almost everywhere, and its pointwise derivative agrees almost everywhere with its distributional derivative $D^2\varphi=H\d\b{x}$ \cite{Evans:2015}.
    At every such point the chain rule gives $\nabla u=H\b{a}$, so the limit is at most $\int_{\X}\nabla u\cdot H^{-1}\nabla u\d\mu=\Qq(u)$.
    By \eqref{eq:boundary-layer}, applied with $v=u$, the upper limit of the energy on the remaining facets tends to zero as $\eta\downarrow0$.
    This proves the upper bound, and \Cref{lem:lower-bound} gives the matching lower bound.
\end{proof}

\begin{proof}[Proof of \ref{lem:recovery:b}]
    Because $\inter\X$ is bounded and convex, hence a Lipschitz domain, extending functions in $H^1(\X)$ to $H^1(\R^d)$ \cite[Section~4.4]{Evans:2015} and mollifying shows that functions smooth on a neighbourhood of $\X$ are dense in $H^1(\X)$.
    Given such a $v$, pick a cutoff $\chi\in C_c^\infty(\R^d)$ equal to $1$ near $\b{T}(\X)$.
    Then $\chi(v\circ\nabla\varphi^*)$ is compactly supported and Lipschitz, hence in $H^1(\R^d)$, so its mollifications $\psi_k\in C_c^\infty(\R^d)$ converge to $v\circ\nabla\varphi^*$ in $H^1(\b{T}(\inter\X))$.
    Since $\b{T}:\inter\X\to\b{T}(\inter\X)$ is a bi-Lipschitz homeomorphism between open sets by \eqref{eq:bi-lipschitz}, composition with $\b{T}$ is bounded between the $H^1$ spaces \cite[Theorem~2.2.2]{Ziemer:1989}, so $\psi_k\circ\b{T}\to (v\circ\nabla\varphi^*)\circ\b{T}=v$ in $H^1(\X)$.
    
    Now choose $\psi_k\in C_c^\infty(\R^d)$ such that $u_k=\psi_k\circ\b{T}$ converges to $u$ in $H^1(\X)$.
    Since $\rho H^{-1}$ is bounded, $\Qq(u_k)\to\Qq(u)$.
    By \crefpart{lem:recovery}{lem:recovery:a}, we can choose a strictly increasing sequence $N_k$ such that for all $N\geq N_k$ the samples of $u_k$ approximate $u_k$ in $L^2(\mu)$ and $\Qq(u_k)$ in energy within $1/k$.
    Taking the samples of $u_k$ for $N_k\leq N<N_{k+1}$ gives a recovery sequence for $u$.
\end{proof}

\subsection{Proof of \Cref{thm:main}}

\begin{proof}[Proof of \Cref{thm:main}]
    We apply \Cref{prop:convergence} to $\Qq$ on $D(\Qq)=H^1(\X)$, extended by $+\infty$ to the rest of $L^2(\mu)$.
    The domain $D(\Qq)$ is a dense linear subspace of $L^2(\mu)$ containing the constants, and $\Qq$ is non-negative, quadratic, and invariant under adding constants.
    Assumptions \ref{hyp:A1} and \ref{hyp:A2} persist along every subsequence $N_j\to\infty$.
    So \Cref{lem:poincare,lem:compactness,lem:lower-bound,lem:recovery} supply \ref{prop:convergence:i}--\ref{prop:convergence:iv} of \Cref{prop:convergence}.
    Since $H^1(\X)$ is infinite-dimensional, \Cref{prop:convergence} gives \ref{thm:main:i} and \ref{thm:main:ii}.
    For \ref{thm:main:i}, the unique mean-zero minimiser solves $\Ll u=b$ in the sense of \eqref{eq:weak-operator}.
    For \ref{thm:main:ii}, all min--max values $\lambda_k$ are finite.
\end{proof}

%% file: sections/applications.tex
\section{Transport derivatives and inference}\label{sec:review-sensitivity}

We work in the setting of \Cref{thm:derivatives}, with fixed source $\mu$, fixed-seed discrete targets $\nu_{N,\b{\theta}}=\sum_{i=1}^N m^i(\b{\theta})\delta_{\b{z}^i}$, and mean-zero potentials $\varphi_{\b{\theta}}$ and $\varphi_{N,\b{\theta}}$.
Write $\b{T}_{\b{\theta}}:=\nabla\varphi_{\b{\theta}}$ and $\b{T}_{N,\b{\theta}}:=\nabla\varphi_{N,\b{\theta}}$, and note that $L_N$, $M_N$, and $I_N$ are evaluated at the $\b{\theta}$-dependent optimal cells $L^i(\b{w}(\b{\theta}))$.
Throughout this section, $\nabla$ denotes the spatial gradient in $\b{x}\in\X$, whereas $\nabla_{\b{\theta}}$ and $D_{\b{\theta}}$ denote parameter gradients and Jacobians with respect to $\b{\theta}\in D\subset\R^r$.

\subsection{Proof of \Cref{thm:derivatives}}

At fixed resolution $N$, write $\b{G}(\b{w}):=(\mu(L^i(\b{w})))_{i=1}^N$ for the cell-mass map and $H_0:=\b{1}^\perp=\qty{\b{v}\in\R^N:\sum_{i=1}^N v^i=0}$ for the zero-sum subspace.

\begin{lemma}[Weight derivatives and the additive constant]\label{lem:review-discrete-derivative}
Assume \ref{hyp:A1} and that $\b{\theta}\mapsto\b{m}(\b{\theta})$ is $C^1$ from $D$ into the open simplex of positive probability vectors.
Then for each $\b{\theta}\in D$ there is a unique optimal weight vector $\b{w}(\b{\theta})\in H_0$, and the map $\b{\theta}\mapsto\b{w}(\b{\theta})$ belongs to $C^1(D;H_0)$.
Define the mass-centred weight Jacobian $U_N\in\R^{N\times r}$ and discrete score matrix $B_N\in\R^{N\times r}$ by
\[
    U_N:=D_{\b{\theta}}\b{w}-\b{1}\,\b{m}^\top D_{\b{\theta}}\b{w},
    \qquad
    (B_N)_{ia}:=\partial_{\theta_a}\log m^i=\frac{\partial_{\theta_a}m^i}{m^i},
\]
with columns $\b{u}_{N,a}$ and $\b{b}_{N,a}$ ($1\leq a\leq r$).
Then each column $\b{u}_{N,a}$ is the unique solution of
\begin{align}\label{eq:review-discrete-derivative}
    L_N\b{u}_{N,a}=M_N\b{b}_{N,a},
    \qquad
    \bar{\b{u}}_{N,a}=0,
\end{align}
or equivalently $L_N U_N=M_N B_N$ with $\b{m}^\top U_N=\b{0}^\top$.
Moreover, $\b{\theta}\mapsto\varphi_{N,\b{\theta}}$ belongs to $C^1(D;L^2(\mu))$, with $\partial_{\theta_a}\varphi_{N,\b{\theta}}=I_N\b{u}_{N,a}$ in $L^2(\mu)$ for each $1\leq a\leq r$.
\end{lemma}
\begin{proof}
At any maximiser $\b{w}$ of $\K$ for positive masses $\b{m}(\b{\theta})$, every cell has positive mass, so by \eqref{eq:graph-laplacian} the functional $\K$ is $C^2$ near $\b{w}$ with $D_{\b{w}}\b{G}(\b{w})=-D^2_{\b{w}\b{w}}\K(\b{w})=L_N(\b{w})$ continuous near $\b{w}$.
By \Cref{lem:poincare}, $\ker(L_N)=\operatorname{span}\{\b{1}\}$, so $D^2_{\b{w}\b{w}}\K(\b{w})$ is strictly negative definite on $H_0$.
Because $\K$ is concave, it has a unique global maximiser $\b{w}(\b{\theta})\in H_0$.

Since $L_N$ is symmetric with $\ker(L_N)=\operatorname{span}\{\b{1}\}$, its image is $\ker(L_N)^\perp=H_0$, so the restriction $L_N|_{H_0}:H_0\to H_0$ is invertible.
The cell-mass map $\b{G}$ maps $H_0$ into the affine hyperplane $\{\b{v}\in\R^N:\sum_{i=1}^N v^i=1\}=\tfrac1N\b{1}+H_0$ with Jacobian $L_N|_{H_0}$.
By the implicit function theorem, $\b{G}(\b{w}(\b{\theta}))=\b{m}(\b{\theta})$ admits a local $C^1$ solution in $H_0$ around every point of $D$, which must coincide with $\b{w}$ by uniqueness.
Differentiating $\b{G}(\b{w}(\b{\theta}))=\b{m}(\b{\theta})$ yields
\[
    L_N D_{\b{\theta}}\b{w}=D_{\b{\theta}}\b{m}=M_N B_N.
\]
Since $L_N\b{1}=\b{0}$, subtracting $\b{1}\,\b{m}^\top D_{\b{\theta}}\b{w}$ leaves $L_N U_N=M_N B_N$ unchanged and enforces $\b{m}^\top U_N=\b{0}^\top$, giving the unique solution of \eqref{eq:review-discrete-derivative}.

Now fix $\b{\theta}\in D$ and $1\leq a\leq r$, and set $\widehat\varphi_{N,\b{\theta}}(\b{x}):=\max_i\qty(\b{x}\cdot\b{z}^i-\tfrac12\abs{\b{z}^i}^2+w^i(\b{\theta}))$.
By continuity of $\b{w}$, every $\b{x}\in\inter L^i(\b{w}(\b{\theta}))$ stays inside $L^i(\b{w}(\b{\theta}+h\b{e}_a))$ for small $h$, so
\[
    \frac{\widehat\varphi_{N,\b{\theta}+h\b{e}_a}(\b{x})-\widehat\varphi_{N,\b{\theta}}(\b{x})}{h}
    \longrightarrow \partial_{\theta_a}w^i(\b{\theta})
    \qquad \text{for }\mu\text{-a.e.\ }\b{x}\in\X.
\]
Everywhere on $\X$, this difference quotient has modulus at most $\norm{(\b{w}(\b{\theta}+h\b{e}_a)-\b{w}(\b{\theta}))/h}_\infty$, which stays bounded as $h\to0$ by differentiability of $\b{w}$. Dominated convergence therefore gives $\partial_{\theta_a}\widehat\varphi_{N,\b{\theta}}=I_N\partial_{\theta_a}\b{w}(\b{\theta})$ in $L^2(\mu)$.
Because $\mu$ does not depend on $\b{\theta}$, differentiating the $\mu$-mean brings $\partial_{\theta_a}$ inside the integral, yielding
\[
    \partial_{\theta_a}\varphi_{N,\b{\theta}}
    = I_N\partial_{\theta_a}\b{w}(\b{\theta})-\int_{\X} I_N\partial_{\theta_a}\b{w}(\b{\theta})\d\mu
    = I_N\partial_{\theta_a}\b{w}(\b{\theta})-\sum_{i=1}^N m^i\partial_{\theta_a}w^i(\b{\theta})
    = I_N\b{u}_{N,a}(\b{\theta})
\]
in $L^2(\mu)$.
Finally, as $\tilde{\b{\theta}}\to\b{\theta}$, we have $\b{u}_{N,a}(\tilde{\b{\theta}})\to\b{u}_{N,a}(\b{\theta})$ in $\R^N$ and $\1_{L^i(\b{w}(\tilde{\b{\theta}}))}\to\1_{L^i(\b{w}(\b{\theta}))}$ on cell interiors, hence $\mu$-almost everywhere. Dominated convergence gives $I_N\b{u}_{N,a}(\tilde{\b{\theta}})\to I_N\b{u}_{N,a}(\b{\theta})$ in $L^2(\mu)$.
Thus $\b{\theta}\mapsto\varphi_{N,\b{\theta}}$ belongs to $C^1(D;L^2(\mu))$.
\end{proof}

Imposing the mass-weighted normalisation $\sum_i m^i(\b{\theta})w^i(\b{\theta})=0$ does not give $\sum_i m^i\partial_{\theta_a}w^i=0$, because differentiation produces the extra term $\sum_i(\partial_{\theta_a}m^i)w^i$.
Normalising $\varphi_{N,\b{\theta}}$ by its $\mu$-mean as in \Cref{lem:review-discrete-derivative} avoids this discrepancy, while the observation derivatives below are insensitive to additive constants.

\begin{lemma}[Smooth averaged observations]\label{lem:review-observations}
Assume $\X$ is compact and convex with non-empty interior, $\rho\in C^1(\X)$ is positive, and $\b{g}\in C^1(\X;\R^d)$ satisfies $\b{g}\cdot\vu{n}_{\X}=0$ for $\H^{d-1}$-almost every point of $\partial\X$, which holds whenever $\b{g}$ has compact support in $\inter\X$.
Set $h_{\b{g}}:=-\rho^{-1}\nabla\cdot(\rho\b{g})\in C^0(\X)$.
For any map $\b{\theta}\mapsto\varphi_{\b{\theta}}$ in $C^1(D;L^2(\mu))$ whose values are Lipschitz on $\X$, the averaged observation
\[
    S(\b{\theta}):=\int_{\X}\b{g}\cdot\nabla\varphi_{\b{\theta}}\d\mu
\]
belongs to $C^1(D)$, with
\[
    \nabla_{\b{\theta}}S(\b{\theta})=\langle h_{\b{g}},\nabla_{\b{\theta}}\varphi_{\b{\theta}}\rangle_{L^2(\mu)}:=\bigl(\langle h_{\b{g}},\partial_{\theta_a}\varphi_{\b{\theta}}\rangle_{L^2(\mu)}\bigr)_{a=1}^r.
\]
In particular, for two such families $\varphi_{N,\b{\theta}}$ and $\varphi_{\b{\theta}}$ with gradients $\b{T}_{N,\b{\theta}}$ and $\b{T}_{\b{\theta}}$, setting $S_N(\b{\theta}):=\int_{\X}\b{g}\cdot\b{T}_{N,\b{\theta}}\d\mu$ alongside $S(\b{\theta})$ gives
\[
    \abs{\nabla_{\b{\theta}}S_N(\b{\theta})-\nabla_{\b{\theta}}S(\b{\theta})}
    \leq \norm{h_{\b{g}}}_{L^2(\mu)}\norm{\nabla_{\b{\theta}}\varphi_{N,\b{\theta}}-\nabla_{\b{\theta}}\varphi_{\b{\theta}}}_{L^2(\mu;\R^r)}.
\]
\end{lemma}
\begin{proof}
Because $\varphi_{\b{\theta}}$ is Lipschitz on the convex body $\X$ and the boundary flux $\rho\b{g}\cdot\vu{n}_{\X}$ vanishes $\H^{d-1}$-almost everywhere on $\partial\X$, integration by parts gives
\[
    S(\b{\theta})=\int_{\X} h_{\b{g}}\varphi_{\b{\theta}}\d\mu=\langle h_{\b{g}},\varphi_{\b{\theta}}\rangle_{L^2(\mu)}.
\]
Since this is a bounded linear functional of $\varphi_{\b{\theta}}\in L^2(\mu)$ and $\b{\theta}\mapsto\varphi_{\b{\theta}}$ belongs to $C^1(D;L^2(\mu))$, differentiating yields $\nabla_{\b{\theta}}S(\b{\theta})=\langle h_{\b{g}},\nabla_{\b{\theta}}\varphi_{\b{\theta}}\rangle_{L^2(\mu)}$.
Applying Cauchy--Schwarz to each coordinate and summing squares gives the error bound.
\end{proof}

Statistically, functionals of the form $S(\b{\theta})=\int_{\X}\b{g}\cdot\b{T}_{\b{\theta}}\d\mu$ capture linear averages of the transport plan $(\mathrm{id},\b{T}_{\b{\theta}})_\#\mu$, such as regional mean displacements, the bulk flows in \Cref{sec:mag-bayesian-2d}, and source--target cross-moments \cite{sadhu2024stability}.
Spatial averaging is essential even at fixed $N$: because $\b{T}_{N,\b{\theta}}$ takes values in the fixed seed set $\Y_N$, its pointwise derivative vanishes almost everywhere, whereas $S_N$ is $C^1$ because the Laguerre cell boundaries move smoothly with $\b{\theta}$.
Integration by parts in \Cref{lem:review-observations} transfers the derivative onto $\varphi_{N,\b{\theta}}$, and the zero-flux condition $\b{g}\cdot\vu{n}_{\X}=0$ removes boundary traces on $\partial\X$ where only $L^2(\mu)$ convergence of $\nabla_{\b{\theta}}\varphi_{N,\b{\theta}}$ is available.

\begin{proof}[Proof of \Cref{thm:derivatives}]
Fix a parameter coordinate $1\leq a\leq r$ and drop the subscript $a$ from the score and limit solution: set $s_{\b{\theta}}:=(\partial_{\theta_a}p_{\b{\theta}})/p_{\b{\theta}}\in C^0(\Y)$.
Since $\int_Y p_{\b{\theta}}\d\b{y}=1$ and $\b{\theta}\mapsto p_{\b{\theta}}$ belongs to $C^1(D;C^0(\Y))$, differentiating under the integral gives
\[
    \int_{\X} s_{\b{\theta}}(\b{T}_{\b{\theta}})\d\mu=\int_Y\partial_{\theta_a}p_{\b{\theta}}\d\b{y}=0.
\]
Under \ref{hyp:R} at $\b{\theta}$, let $u_{\b{\theta}}\in H^1(\X)$ denote the unique mean-zero weak solution of \eqref{eq:LMA}, in the sense of \eqref{eq:weak-operator}, for $H=D^2\varphi_{\b{\theta}}$ with right-hand side $s_{\b{\theta}}\circ\b{T}_{\b{\theta}}$.

\emph{Step 1: Convergence along moving parameters.}
Let $(N_j)$ be any strictly increasing sequence of resolutions and let $\b{\theta}_j\to\b{\theta}$ in $D$.
Choose $\delta>0$ so that the closed ball $\bar B:=\bar B_\delta(\b{\theta})$ lies in $D$, and consider all $j$ large enough that $\b{\theta}_j\in\bar B$.
Abbreviate $\nu_j:=\nu_{N_j,\b{\theta}_j}$, $\b{T}_j:=\b{T}_{N_j,\b{\theta}_j}$, and $b_j^i:=\partial_{\theta_a}\log m^i(\b{\theta}_j)$.
Because $\b{\xi}\mapsto\b{s}_{\b{\xi}}$ is continuous from compact $\bar B$ into $C^0(\Y;\R^r)$, \eqref{eq:discrete-score-uniform} on $\bar B$ yields a constant $M$ such that $\sup_{\b{\xi}\in\bar B}\max_{1\leq i\leq N_j}\abs{\nabla_{\b{\theta}}\log m^i(\b{\xi})}\leq M$ for all large $j$.
Applying the mean value theorem along the segment $[\b{\theta},\b{\theta}_j]\subset\bar B$ gives $\abs{\log(m^i(\b{\theta}_j)/m^i(\b{\theta}))}\leq M\abs{\b{\theta}_j-\b{\theta}}$, and hence $\abs{m^i(\b{\theta}_j)/m^i(\b{\theta})-1}\leq e^{M\abs{\b{\theta}_j-\b{\theta}}}-1$ for every $i$.
For every $\eta\in C^0(\Y)$,
\[
    \abs{\int_{\Y}\eta\d\nu_j-\int_{\Y}\eta\d\nu_{N_j,\b{\theta}}}
    =\abs{\sum_{i=1}^{N_j}\eta(\b{z}^i)\qty(\frac{m^i(\b{\theta}_j)}{m^i(\b{\theta})}-1)m^i(\b{\theta})}
    \leq \norm{\eta}_{C^0(\Y)}\qty(e^{M\abs{\b{\theta}_j-\b{\theta}}}-1)
    \longrightarrow 0.
\]
Combined with \ref{hyp:A2} at $\b{\theta}$, this yields $\nu_j\rightharpoonup\nu_{\b{\theta}}$ narrowly, so \eqref{eq:potentials-converge} and \eqref{eq:maps-converge} give
\[
    \varphi_{N_j,\b{\theta}_j}\longrightarrow\varphi_{\b{\theta}}\quad\text{uniformly on }\X,
    \qquad
    \b{T}_j\longrightarrow\b{T}_{\b{\theta}}\quad\mu\text{-a.e.\ and in }L^2(\mu;\R^d).
\]

Because $p_{\b{\theta}}>0$ on compact $\Y$ and $\b{\theta}\mapsto p_{\b{\theta}}$ belongs to $C^1(D;C^0(\Y))$, we have $s_{\b{\theta}_j}\to s_{\b{\theta}}$ in $C^0(\Y)$.
Together with \eqref{eq:discrete-score-uniform} on $\bar B$,
\[
    \max_{1\leq i\leq N_j}\abs{b_j^i-s_{\b{\theta}}(\b{z}^i)}
    \leq \sup_{\b{\xi}\in\bar B}\max_{1\leq i\leq N_j}\abs{\partial_{\theta_a}\log m^i(\b{\xi})-s_{\b{\xi}}(\b{z}^i)}
    +\norm{s_{\b{\theta}_j}-s_{\b{\theta}}}_{C^0(\Y)}
    \longrightarrow 0.
\]
Since $\b{T}_j$ equals $\b{z}^i$ on $\inter L^i$ and converges $\mu$-almost everywhere to $\b{T}_{\b{\theta}}$, and $s_{\b{\theta}}$ is bounded and continuous on $\Y$, dominated convergence gives $s_{\b{\theta}}(\b{T}_j)\to s_{\b{\theta}}(\b{T}_{\b{\theta}})$ in $L^2(\mu)$, and hence
\[
    \norm{I_{N_j}\b{b}_j-s_{\b{\theta}}(\b{T}_{\b{\theta}})}_{L^2(\mu)}
    \leq \max_{1\leq i\leq N_j}\abs{b_j^i-s_{\b{\theta}}(\b{z}^i)}
    +\norm{s_{\b{\theta}}(\b{T}_j)-s_{\b{\theta}}(\b{T}_{\b{\theta}})}_{L^2(\mu)}
    \longrightarrow 0.
\]
By \Cref{lem:review-discrete-derivative}, $\partial_{\theta_a}\varphi_{N_j,\b{\theta}_j}=I_{N_j}\b{u}_j$, where $\b{u}_j$ solves \eqref{eq:review-discrete-derivative} with mean-zero datum $\b{b}_j$, since $\sum_i\partial_{\theta_a}m^i=0$.
Applying \crefpart{thm:main}{thm:main:i} to the narrowly convergent targets $\nu_j\rightharpoonup\nu_{\b{\theta}}$ via \Cref{rmk:framework-modularity} yields
\begin{align}\label{eq:continuous-conv-deriv}
    \partial_{\theta_a}\varphi_{N_j,\b{\theta}_j}\longrightarrow u_{\b{\theta}}\qquad\text{in }L^2(\mu).
\end{align}

\emph{Step 2: Continuity of $u_{\b{\theta}}$ and uniform convergence.}
To prove that $\b{\theta}\mapsto u_{\b{\theta}}$ is continuous into $L^2(\mu)$, take $\b{\theta}_k\to\b{\theta}$ in $D$.
By Step~1 at each fixed $\b{\theta}_k$, pick strictly increasing indices $N_k$ with $\norm{\partial_{\theta_a}\varphi_{N_k,\b{\theta}_k}-u_{\b{\theta}_k}}_{L^2(\mu)}\leq 1/k$.
Applying \eqref{eq:continuous-conv-deriv} along $(N_k,\b{\theta}_k)$ gives $\partial_{\theta_a}\varphi_{N_k,\b{\theta}_k}\to u_{\b{\theta}}$ in $L^2(\mu)$, and the triangle inequality yields
\[
    \norm{u_{\b{\theta}_k}-u_{\b{\theta}}}_{L^2(\mu)}
    \leq \frac1k+\norm{\partial_{\theta_a}\varphi_{N_k,\b{\theta}_k}-u_{\b{\theta}}}_{L^2(\mu)}
    \longrightarrow 0.
\]

Now let $K\subset D$ be compact.
If $\sup_{\b{\theta}\in K}\norm{\partial_{\theta_a}\varphi_{N,\b{\theta}}-u_{\b{\theta}}}_{L^2(\mu)}$ did not vanish, there would exist $\eps>0$, a subsequence $(N_j)$, and points $\b{\theta}_j\in K$ with $\norm{\partial_{\theta_a}\varphi_{N_j,\b{\theta}_j}-u_{\b{\theta}_j}}_{L^2(\mu)}\geq\eps$.
Passing to a convergent subsequence $\b{\theta}_j\to\b{\theta}\in K$, both $\partial_{\theta_a}\varphi_{N_j,\b{\theta}_j}$, by \eqref{eq:continuous-conv-deriv}, and $u_{\b{\theta}_j}$, by continuity, converge to $u_{\b{\theta}}$ in $L^2(\mu)$, a contradiction.
Hence
\begin{align}\label{eq:uniform-u-conv}
    \sup_{\b{\theta}\in K}\norm{\partial_{\theta_a}\varphi_{N,\b{\theta}}-u_{\b{\theta}}}_{L^2(\mu)}\longrightarrow 0.
\end{align}

\emph{Step 3: Differentiability of $\varphi_{\b{\theta}}$ in $L^2(\mu)$.}
Fix $\b{\theta}\in D$ and take $h\neq 0$ small enough that the closed segment joining $\b{\theta}$ and $\b{\theta}+h\b{e}_a$ lies in $D$.
By \Cref{lem:review-discrete-derivative}, $\varphi_{N,\b{\theta}+h\b{e}_a}-\varphi_{N,\b{\theta}}=\int_0^h\partial_{\theta_a}\varphi_{N,\b{\theta}+t\b{e}_a}\d t$ in $L^2(\mu)$ for every $N$.
Letting $N\to\infty$, the left-hand side converges by \eqref{eq:potentials-converge} and the right-hand side converges by \eqref{eq:uniform-u-conv} on the compact segment, yielding
\[
    \varphi_{\b{\theta}+h\b{e}_a}-\varphi_{\b{\theta}}=\int_0^h u_{\b{\theta}+t\b{e}_a}\d t\qquad\text{in }L^2(\mu).
\]
Since $t\mapsto u_{\b{\theta}+t\b{e}_a}$ is continuous into $L^2(\mu)$, dividing by $h$ and letting $h\to0$ gives $\partial_{\theta_a}\varphi_{\b{\theta}}=u_{\b{\theta}}$ in $L^2(\mu)$.
Because all $r$ partial derivatives exist and are continuous into $L^2(\mu)$, the map $\b{\theta}\mapsto\varphi_{\b{\theta}}$ belongs to $C^1(D;L^2(\mu))$, and combining \eqref{eq:uniform-u-conv} over $1\leq a\leq r$ gives \eqref{eq:uniform-potential-derivatives}, proving \ref{thm:derivatives:i}.

\emph{Step 4: Averaged observations.}
Assume now that $\rho\in C^1(\X)$ and $\b{g}_1,\dots,\b{g}_q\in C^1(\X;\R^d)$ satisfy $\b{g}_\ell\cdot\vu{n}_{\X}=0$ $\H^{d-1}$-almost everywhere on $\partial\X$.
Since $\varphi_{\b{\theta}}$ and $\varphi_{N,\b{\theta}}$ are Lipschitz on $\X$ and $C^1(D;L^2(\mu))$, \Cref{lem:review-observations} implies that $\b{S},\b{S}_N\in C^1(D;\R^q)$ and that \eqref{eq:uniform-potential-derivatives} transfers directly to uniform convergence of $D_{\b{\theta}}\b{S}_N$ to $D_{\b{\theta}}\b{S}$ on compact $K\subset D$.
Likewise, Step~1 gives $\b{T}_j\to\b{T}_{\b{\theta}}$ in $L^2(\mu;\R^d)$, so $\b{S}_{N_j}(\b{\theta}_j)\to\b{S}(\b{\theta})$ along every convergent sequence $\b{\theta}_j\to\b{\theta}$ in $K$. By compactness, this yields uniform convergence of $\b{S}_N$ to $\b{S}$ on $K$ and proves \ref{thm:derivatives:ii}.
\end{proof}

\begin{rmk}[Comparison with classical potential differentiation]\label{rmk:classical-diff}
For smooth domains and densities, \cite[Theorem~1.5]{CajaLopez2026} and \cite[Theorem~3.2]{GonzalezSanzSheng2024} differentiate the continuum Brenier potential in stronger norms directly from $\int_{\X}\eta(\b{T}_{\b{\theta}})\d\mu=\int_Y\eta p_{\b{\theta}}\d\b{y}$, obtaining the same equation \eqref{eq:LMA}.
Passing through the discrete potentials instead yields $C^1(D;L^2(\mu))$ regularity directly from \ref{hyp:R} without requiring smooth $\partial\X$ or $\partial Y$, which covers periodic-reflection maps on cubes (\Cref{sec:mag-bayesian-2d}).
\end{rmk}

\begin{rmk}[Natural target discretisations]\label{rmk:review-quadrature}
Two standard fixed-seed constructions satisfy \ref{hyp:A2} for every $\b{\theta}\in D$ and \eqref{eq:discrete-score-uniform} on every compact $K\subset D$:
\begin{enumerate}[label=(\alph*), ref=(\alph*), beginpenalty=10000]
    \item \emph{Shrinking target partitions.}
    Partition $Y$, up to a Lebesgue-null set, into $\b{\theta}$-independent pairwise disjoint measurable sets $P_N^1,\dots,P_N^N$ of positive volume with $\delta_N:=\max_i\diam P_N^i\to0$, pick $\b{z}^i\in P_N^i$, and set
    \[
        m^i(\b{\theta}):=\int_{P_N^i}p_{\b{\theta}}(\b{y})\d\b{y},
        \qquad
        \nabla_{\b{\theta}}\log m^i(\b{\theta})
        =\frac{\int_{P_N^i}p_{\b{\theta}}(\b{y})\,\b{s}_{\b{\theta}}(\b{y})\d\b{y}}{\int_{P_N^i}p_{\b{\theta}}(\b{y})\d\b{y}}.
    \]
    For any $\b{\theta}\in D$ and $\eta\in C^0(\Y)$ with modulus of continuity $\omega_\eta$, the narrow error in \ref{hyp:A2} is at most $\omega_\eta(\delta_N)\to0$.
    Since $\nabla_{\b{\theta}}\log m^i(\b{\theta})$ is the $p_{\b{\theta}}$-weighted average of $\b{s}_{\b{\theta}}$ over $P_N^i$, the error in \eqref{eq:discrete-score-uniform} is at most $\sup_{\b{\theta}\in K}\omega_{\b{s}_{\b{\theta}}}(\delta_N)\to0$, because $\{\b{s}_{\b{\theta}}:\b{\theta}\in K\}$ is compact in $C^0(\Y;\R^r)$ and hence equicontinuous.
    Shrinking partitions of any bounded measurable set $Y$ always exist, for example by intersecting $Y$ with a refining dyadic grid and keeping cells of positive volume, with arbitrary seed counts as in \Cref{rmk:framework-modularity}.
    Consequently, the continuum regularity $\b{\theta}\mapsto\varphi_{\b{\theta}}\in C^1(D;L^2(\mu))$ in \Cref{thm:derivatives} holds under the continuum hypotheses alone, without assuming a discretisation.
    \item \emph{Positive quadrature weights.}
    Take fixed distinct seeds $\b{z}^i\in\Y$ with positive weights $a_N^i$ satisfying $\sum_{i=1}^N a_N^i\delta_{\b{z}^i}\rightharpoonup\1_Y\d\b{y}$ narrowly on $\Y$, and set
    \[
        m^i(\b{\theta}):=\frac{a_N^i p_{\b{\theta}}(\b{z}^i)}{Z_N(\b{\theta})},
        \qquad
        Z_N(\b{\theta}):=\sum_{j=1}^N a_N^j p_{\b{\theta}}(\b{z}^j).
    \]
    Since narrow convergence on compact $\Y$ bounds $\sum_j a_N^j$ uniformly, the discrete integrals converge uniformly on compact subsets of $C^0(\Y)$.
    Thus $Z_N(\b{\theta})\to1$ uniformly on $K$, and $\int_{\Y}\eta\d\nu_{N,\b{\theta}}\to\int_Y\eta p_{\b{\theta}}\d\b{y}$ for every $\eta\in C^0(\Y)$ and $\b{\theta}\in D$, giving \ref{hyp:A2}.
    Likewise,
    \begin{align*}
        \nabla_{\b{\theta}}\log m^i(\b{\theta})-\b{s}_{\b{\theta}}(\b{z}^i)
        &=-\nabla_{\b{\theta}}\log Z_N(\b{\theta})\\
        &=-\frac{1}{Z_N(\b{\theta})}\sum_{j=1}^N a_N^j p_{\b{\theta}}(\b{z}^j)\,\b{s}_{\b{\theta}}(\b{z}^j)
        \longrightarrow -\int_Y p_{\b{\theta}}\,\b{s}_{\b{\theta}}\d\b{y}=\b{0}
    \end{align*}
    uniformly on $K$, giving \eqref{eq:discrete-score-uniform}.
    Notably, this construction applies unchanged to unnormalised positive densities, such as exponential families, because any normalising factor $Z(\b{\theta})$ cancels from $m^i(\b{\theta})$ and self-normalisation centres the discrete score automatically without evaluating $Z(\b{\theta})$.
    Moreover, the quadrature condition holds deterministically for quasi-Monte Carlo point sets ($a_N^i=\abs{Y}/N$) and almost surely for independent identically distributed draws $\b{z}^i\sim\pi_{\mathrm{prop}}\1_Y\d\b{y}$ with positive $\pi_{\mathrm{prop}}\in C^0(\Y)$ and importance weights $a_N^i=(N\pi_{\mathrm{prop}}(\b{z}^i))^{-1}$.
\end{enumerate}
\end{rmk}

\subsection{Inference from averaged observations}\label{sec:review-inference}

Assume the hypotheses of \Cref{thm:derivatives}, including part~\ref{thm:derivatives:ii}, and consider estimating $\b{\theta}\in D$ from noisy averaged transport observations
\begin{equation}\label{eq:gaussian-obs-model}
    \b{y}_{\mathrm{obs}}=\b{S}(\b{\theta})+\b{\eta},
    \qquad
    \b{\eta}\sim\mathcal{N}(\b{0},\Gamma),
\end{equation}
where $\b{y}_{\mathrm{obs}}\in\R^q$ is the observed vector and $\Gamma\in\R^{q\times q}$ is a symmetric positive definite noise covariance.
Write $J:=D_{\b{\theta}}\b{S}$ and $J_N:=D_{\b{\theta}}\b{S}_N$.
Up to an additive constant, the negative log-likelihood, its parameter gradient, and the Fisher, or Gauss--Newton, information matrix are
\[
    \Phi(\b{\theta}):=\tfrac12\bigl(\b{S}(\b{\theta})-\b{y}_{\mathrm{obs}}\bigr)^\top\Gamma^{-1}\bigl(\b{S}(\b{\theta})-\b{y}_{\mathrm{obs}}\bigr),
    \qquad
    \nabla_{\b{\theta}}\Phi=J^\top\Gamma^{-1}(\b{S}-\b{y}_{\mathrm{obs}}),
    \qquad
    F:=J^\top\Gamma^{-1}J,
\]
with discrete analogues $\Phi_N$, $\nabla_{\b{\theta}}\Phi_N$, and $F_N$ defined identically from $\b{S}_N$ and $J_N$.
Under \eqref{eq:gaussian-obs-model}, $F(\b{\theta})=\operatorname{Cov}_{\b{y}_{\mathrm{obs}}\mid\b{\theta}}(\nabla_{\b{\theta}}\Phi(\b{\theta}))$ is the exact Fisher information matrix and uses only $C^1$ regularity of $\b{S}$.
When $\b{S}$ is $C^2$, $F$ differs from the Hessian $D^2_{\b{\theta}}\Phi$ by a term involving second derivatives of $\b{S}$ that vanishes in expectation at the true parameter and in the small-noise limit.
In general $F$ may be singular unless $\operatorname{rank} J=r$, though whenever $F>0$ on a compact set $K\subset D$, uniform convergence $F_N\to F$ gives $F_N^{-1}\to F^{-1}$ uniformly on $K$.

For any Borel prior probability measure $\pi_0$ on $D$, the exact continuum and discrete non-linear posteriors are
\[
    \d\pi(\b{\theta})\propto e^{-\Phi(\b{\theta})}\d\pi_0(\b{\theta}),
    \qquad
    \d\pi_N(\b{\theta})\propto e^{-\Phi_N(\b{\theta})}\d\pi_0(\b{\theta}).
\]
While convergence $\pi_N\to\pi$ uses only $\b{S}_N\to\b{S}$ \cite{Stuart:2010}, practical inference relies heavily on parameter derivatives. Gradient-based optimisation and Markov chain Monte Carlo methods, such as Gauss--Newton, Langevin, and Hamiltonian Monte Carlo, use $\nabla_{\b{\theta}}\Phi_N$ and $F_N$, while local Gaussian approximations use $J_N$ directly. Uniform convergence controls likelihoods and gradients on compact subsets of $D$, though not global mixing rates.

Computationally, symmetry of $L_N$ yields an adjoint evaluation of $\nabla_{\b{\theta}}\Phi_N(\b{\theta})$ whose cost is independent of the parameter dimension $r$.
Setting
\[
    c_N^i:=-\sum_{\ell=1}^q\bigl[\Gamma^{-1}(\b{S}_N-\b{y}_{\mathrm{obs}})\bigr]_\ell\int_{L^i}\nabla\cdot(\rho\b{g}_\ell)\d\b{x},
\]
which sums to zero by the zero-flux boundary condition, and solving the single linear system $L_N\b{v}_N=\b{c}_N$ gives
\[
    \partial_{\theta_a}\Phi_N(\b{\theta})=\b{v}_N^\top M_N\b{b}_{N,a}=\sum_{i=1}^N v_N^i\partial_{\theta_a}m^i(\b{\theta}).
\]

Linearising \eqref{eq:gaussian-obs-model} around a reference point $\bar{\b{\theta}}\in D$, with $\bar J:=J(\bar{\b{\theta}})$, yields the affine model
\[
    \b{y}_{\mathrm{obs}}=\b{S}(\bar{\b{\theta}})+\bar J(\b{\theta}-\bar{\b{\theta}})+\b{\eta},
    \qquad
    \b{\eta}\sim\mathcal{N}(\b{0},\Gamma).
\]
Under a Gaussian prior $\b{\theta}\sim\mathcal{N}(\b{\theta}_0,C_0)$ with symmetric positive definite $C_0\in\R^{r\times r}$, independent of $\b{\eta}$, completing the square gives the standard conjugate Gaussian posterior $\mathcal{N}(\widehat{\b{\theta}},C)$, where
\begin{equation}\label{eq:affine-posterior}
\begin{aligned}
    C&=\bigl(C_0^{-1}+\bar J^{\top}\Gamma^{-1}\bar J\bigr)^{-1},\\
    \widehat{\b{\theta}}&=C\Bigl[C_0^{-1}\b{\theta}_0+\bar J^{\top}\Gamma^{-1}\bigl(\b{y}_{\mathrm{obs}}-\b{S}(\bar{\b{\theta}})+\bar J\bar{\b{\theta}}\bigr)\Bigr].
\end{aligned}
\end{equation}
For any reference point $\bar{\b{\theta}}_N\in D$, replacing $\bar{\b{\theta}}$, $\b{S}(\bar{\b{\theta}})$, and $\bar J$ in \eqref{eq:affine-posterior} with $\bar{\b{\theta}}_N$, $\b{S}_N(\bar{\b{\theta}}_N)$, and $J_N(\bar{\b{\theta}}_N)$ defines the discrete linearised Gaussian approximation $\mathcal{N}(\widehat{\b{\theta}}_N,C_N)$.

\begin{cor}[Convergence of Bayesian inference]\label{cor:gaussian-inference}\label{prop:review-inference}\label{prop:review-affine-posterior}
For every fixed observation $\b{y}_{\mathrm{obs}}\in\R^q$, under the hypotheses of \Cref{thm:derivatives}, including part~\ref{thm:derivatives:ii}, the following hold as $N\to\infty$:
\begin{enumerate}[label=(\roman*), ref=(\roman*)]
    \item\label{cor:gaussian-inference:i} On every compact set $K\subset D$, $\Phi_N\to\Phi$, $\nabla_{\b{\theta}}\Phi_N\to\nabla_{\b{\theta}}\Phi$, and $F_N\to F$ uniformly.
    \item\label{cor:gaussian-inference:ii} For any Borel prior probability measure $\pi_0$ on $D$, $\pi_N\to\pi$ in total variation and Hellinger distance.
    \item\label{cor:gaussian-inference:iii} For every sequence of reference points $\bar{\b{\theta}}_N\to\bar{\b{\theta}}$ in $D$, in particular a fixed $\bar{\b{\theta}}\in D$ or interior discrete MAP estimators $\b{\theta}_{N,\mathrm{MAP}}\to\b{\theta}_{\mathrm{MAP}}$, we have $\widehat{\b{\theta}}_N\to\widehat{\b{\theta}}$ and $C_N\to C$, and the linearised Gaussian approximations $\mathcal{N}(\widehat{\b{\theta}}_N,C_N)$ converge to $\mathcal{N}(\widehat{\b{\theta}},C)$ in total variation and Hellinger distance.
\end{enumerate}
\end{cor}
\begin{proof}
Part~\ref{cor:gaussian-inference:i} follows directly from \crefpart{thm:derivatives}{thm:derivatives:ii}, since $\Phi_N$, $\nabla_{\b{\theta}}\Phi_N$, and $F_N$ are polynomials in $\b{S}_N$ and $J_N$.

For \ref{cor:gaussian-inference:ii}, applying \crefpart{thm:derivatives}{thm:derivatives:ii} to singletons gives pointwise convergence $\Phi_N(\b{\theta})\to\Phi(\b{\theta})$ for every $\b{\theta}\in D$, with $0<e^{-\Phi_N}\leq 1$ and $e^{-\Phi}>0$ on $D$.
By dominated convergence, the normalising constants satisfy
\[
    \int_D e^{-\Phi_N}\d\pi_0\longrightarrow\int_D e^{-\Phi}\d\pi_0>0.
\]
Hence the posterior densities $e^{-\Phi_N}/\!\int_D e^{-\Phi_N}\d\pi_0$ converge pointwise on $D$ to $e^{-\Phi}/\!\int_D e^{-\Phi}\d\pi_0$.
Scheffé's lemma yields convergence in $L^1(\pi_0)$, that is in total variation, and, since $(\sqrt{a}-\sqrt{b})^2\leq\abs{a-b}$ for $a,b\geq0$, in Hellinger distance.

For \ref{cor:gaussian-inference:iii}, the set $K:=\{\bar{\b{\theta}}_N:N\geq1\}\cup\{\bar{\b{\theta}}\}\subset D$ is compact.
By \crefpart{thm:derivatives}{thm:derivatives:ii} on $K$ and continuity of $\b{S}$ and $J$ on $D$, we have $\b{S}_N(\bar{\b{\theta}}_N)\to\b{S}(\bar{\b{\theta}})$ and $J_N(\bar{\b{\theta}}_N)\to\bar J$.
Because the posterior precision matrices stay bounded below by $C_0^{-1}>0$, where matrix inversion is continuous, it follows that $C_N\to C$ and $\widehat{\b{\theta}}_N\to\widehat{\b{\theta}}$.
Since $C>0$, the Gaussian densities of $\mathcal{N}(\widehat{\b{\theta}}_N,C_N)$ converge pointwise on $\R^r$ to that of $\mathcal{N}(\widehat{\b{\theta}},C)$, so Scheffé's lemma gives convergence in $L^1(\R^r)$, hence in total variation and Hellinger distance.

In particular, if $V(\b{\theta}):=\Phi(\b{\theta})+\tfrac12(\b{\theta}-\b{\theta}_0)^\top C_0^{-1}(\b{\theta}-\b{\theta}_0)$, with discrete analogue $V_N$, has a unique minimiser $\b{\theta}_{\mathrm{MAP}}$ in the interior of a compact set $K'\subset D$, then uniform convergence $V_N\to V$ on $K'$ forces any minimisers $\b{\theta}_{N,\mathrm{MAP}}\in\argmin_{K'} V_N$ to converge to $\b{\theta}_{\mathrm{MAP}}$.
At any interior stationary point $\bar{\b{\theta}}_N=\b{\theta}_{N,\mathrm{MAP}}$, first-order optimality simplifies \eqref{eq:affine-posterior} to $\widehat{\b{\theta}}_N=\b{\theta}_{N,\mathrm{MAP}}$ and $C_N=(C_0^{-1}+F_N(\b{\theta}_{N,\mathrm{MAP}}))^{-1}$, yielding convergence of the discrete linearised Laplace approximation.
\end{proof}

Because the linearised observation model is globally affine, the unconstrained Gaussian prior in \eqref{eq:affine-posterior} is well-defined even though $p_{\b{\theta}}$ is positive only on $D$. For positive log-density parameterisations on all of $\R^r$, in particular exponential families, one has $D=\R^r$, so the same Gaussian prior applies directly to both \ref{cor:gaussian-inference:ii} and \ref{cor:gaussian-inference:iii}.
\crefpart{cor:gaussian-inference}{cor:gaussian-inference:iii} controls the discretisation error of this linearised Gaussian approximation as $N\to\infty$, not its discrepancy from the exact non-linear posterior $\pi$ \cite{Schillings:2020}, which need not be small when the true parameter lies far from $\bar{\b{\theta}}$.

%% file: sections/discontinuoustransport.tex
\section{Discontinuous transport maps}\label{sec:laguerre-jumps}

Throughout this section, $d\geq2$ and $\Qq$ denotes the form of \Cref{thm:jumps}.
Of the four estimates required by \Cref{prop:convergence}, the Poincaré inequality (\Cref{lem:poincare}), compactness (\Cref{lem:compactness}), and the general lower bound $\liminf_N Q_N(\b{u}_N)\geq\tl{\Qq}(u)$ (\crefpart{lem:lower-bound}{lem:lower-bound:a}) already hold under \ref{hyp:A1} and \ref{hyp:A2}.
To prove \Cref{thm:jumps}, it remains to show $\tl{\Qq}(u)\geq\Qq(u)$ (\Cref{lem:jump-lower}) and to build recovery sequences (\Cref{lem:jump-recovery}).

The convex potential $\varphi$ is differentiable at almost every point of $\inter\X$, and $\nabla\varphi$ is continuous on that set \cite[Theorem~25.5]{Rockafellar:1970}.
Since $(\nabla\varphi)_\#\mu=\nu$ and $\rho>0$, $\nabla\varphi(\b{x})\in\supp\nu$ for almost every $\b{x}\in\inter\X$.
Every ball about a differentiability point contains such points, so continuity and closedness of $\supp\nu$ give $\nabla\varphi(\b{x})\in\supp\nu$ at every differentiability point $\b{x}\in\inter\X$.
When $\varphi$ is strictly convex, $\nabla\varphi^*$ therefore sends each point outside $\supp\nu$ either to $\partial\X$ or to an interior point where $\varphi$ is not differentiable.
Both sets have zero volume.

The interior points where $\varphi$ is not differentiable form the tear, which under \ref{hyp:J} coincides with $\Sigma$ below (\crefpart{lem:jump-structure}{lem:jump-structure:b}).
A disconnected target support forces a tear.
Indeed, if $\varphi$ were differentiable on all of $\inter\X$, then $\nabla\varphi$ would be continuous there \cite[Corollary~25.5.1]{Rockafellar:1970}.
Its image would be a connected subset of $\supp\nu$ of full $\nu$-measure, and its closure $\supp\nu$ would be connected.
Tears can also occur for connected non-convex targets \cite{Caffarelli:1992}.

\begin{figure}[!htb]
    \centering
    \begin{tikzpicture}[x=1cm,y=1cm,font=\small,
      tear/.style={black,line width=1.4pt},
      chord/.style={gray,thin,dash pattern=on 1.5pt off 1pt},
      hl/.style={black,semithick},
      map/.style={-{Stealth[length=2mm]},thin}]

      \node[above] at (1.5,3.1) {$(\X,\mu)$};
      \fill[ominus!15] (0,0) rectangle (1.5,3);
      \fill[oplus!15] (1.5,0) rectangle (3,3);
      \draw[thin] (0,0) rectangle (3,3);
      \draw[tear] (1.5,0) -- (1.5,3);
      \fill (1.5,1.5) circle (1.8pt);
      \node[left] at (1.42,1.5) {$\b{x}$};
      \node[right] at (1.56,2.75) {$\Sigma$};
      \node at (0.72,0.45) {$\X_1$};
      \node at (2.28,0.45) {$\X_2$};

      \draw[map] (3.35,1.5) -- node[above] {$\nabla\varphi$} (4.65,1.5);

      \node[above] at (6.5,3.1) {$(\Y,\nu)$};
      \fill[ominus!15] (5,0) rectangle (6,3);
      \fill[oplus!15] (7,0) rectangle (8,3);
      \draw[thin] (5,0) rectangle (6,3);
      \draw[thin] (7,0) rectangle (8,3);
      \node at (5.5,0.45) {$Y_1$};
      \node at (7.5,0.45) {$Y_2$};
      \foreach \yy in {0.25,0.75,1.25,2.25,2.75}
        \draw[chord] (6,\yy) -- (7,\yy);
      \draw[hl] (6,1.5) -- (7,1.5);
      \fill (6,1.5) circle (1.5pt);
      \fill (7,1.5) circle (1.5pt);
      \node[above,font=\scriptsize] at (6.5,1.54) {$\partial\varphi(\b{x})$};
    \end{tikzpicture}
    \caption{A clean tear under \ref{hyp:J} for two disjoint target components $Y_1$ and $Y_2$.
    The transport map $\nabla\varphi$ sends $\X_1$ to $Y_1$ and $\X_2$ to $Y_2$, jumping across the tear $\Sigma$, shown as a thick black line.
    For $\b{x}\in\Sigma$, the solid segment $\partial\varphi(\b{x})=[\nabla\varphi^-(\b{x}),\nabla\varphi^+(\b{x})]$ joins its two one-sided limits and has length $\abs{[\nabla\varphi](\b{x})}$. Dashed segments show the same for other points of $\Sigma$.}
    \label{fig:tearing}
\end{figure}
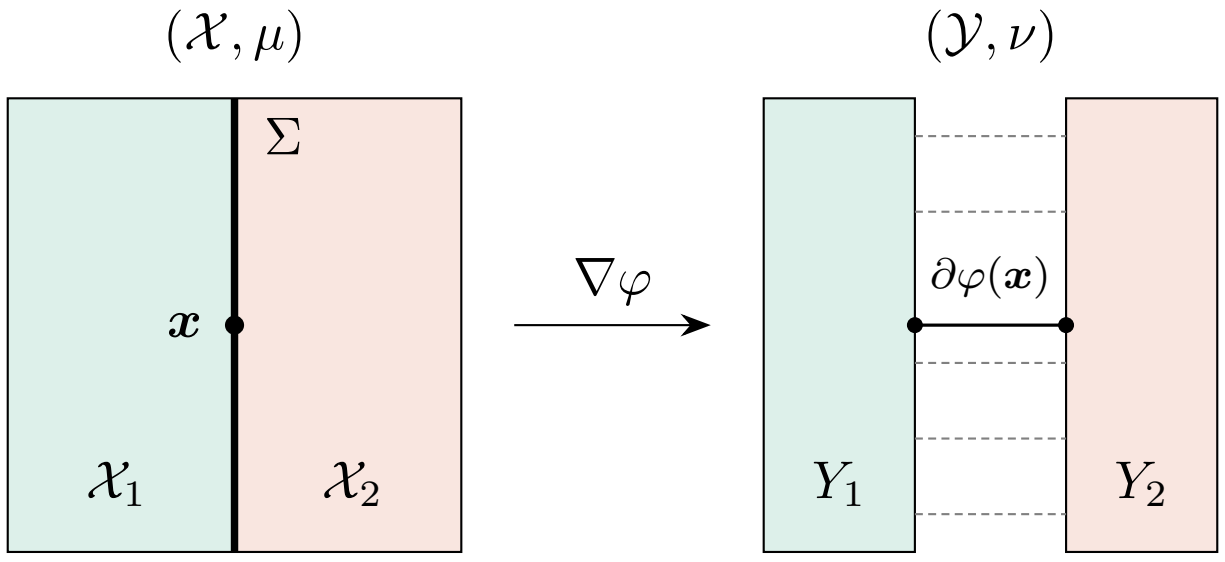

In \ref{hyp:R}, the upper bound $\Lambda$ keeps $\nabla\varphi$ Lipschitz and rules out tears. The lower bound $\lambda$ prevents the transport map from collapsing a positive-volume region of $\X$ onto a null set of the target, since $\nabla\varphi^*$ is $\lambda^{-1}$-Lipschitz and $\nabla\varphi^*(\nabla\varphi(\b{x}))=\b{x}$ at interior differentiability points.
When two target components are linked by a thin positive-density bridge, the tear terminates inside $\inter\X$ at tips where the jump vanishes.
When they are linked by a lower-dimensional filament carrying positive mass, the lower bound $\lambda I\leq D^2\varphi$ fails.
We exclude both phenomena and treat the clean separated regime of \Cref{fig:tearing}, where $\supp\nu$ splits into finitely many components at positive mutual distance and transport onto each component is regular.

\begin{assumption}{J}\label{hyp:J}
    The support of $\nu$ is the union of pairwise disjoint sets $Y_1,\dots,Y_k$, each the closure of a bounded Lipschitz domain.
    There are $0<\lambda\leq\Lambda<\infty$ such that $\lambda I\leq D^2\varphi$ in the sense of distributions on $\inter\X$, and
    \begin{equation}\label{eq:piecewise-monotone}
        \qty(\nabla\varphi^*(\b{y})-\nabla\varphi^*(\b{y}'))\cdot\qty(\b{y}-\b{y}')\geq\Lambda^{-1}\abs{\b{y}-\b{y}'}^2,
        \qquad
        \b{y},\b{y}'\in Y_i,\ 1\leq i\leq k .
    \end{equation}
    If $k\geq3$, no line intersects three of the sets $Y_1,\dots,Y_k$.
\end{assumption}
For positive densities, Hölder in $\inter\X$ on the source and Hölder up to the boundary on the target, when the target support consists of two disjoint uniformly convex $C^2$ sets $Y_1$ and $Y_2$, Chen and Liu \cite[Theorem~1.2]{Chen:2025} prove that $\Sigma$ is a $C^{2,\alpha}$ hypersurface in $\inter\X$ and that $\varphi$ is $C^{2,\alpha}$ up to $\Sigma$ from each side.
This yields the bounds of \ref{hyp:J} locally in $\inter\X$.
Since we know of no corresponding regularity result up to $\partial\X$, we assume \ref{hyp:J}.

\begin{example}[Potentials satisfying \ref{hyp:J}]\label{ex:J-examples}
    If $\X$ contains points with $x_1<0$ and points with $x_1>0$, the potential $\varphi(\b{x})=\tfrac12\abs{\b{x}}^2+\abs{x_1}$ satisfies \ref{hyp:J} with $\lambda=\Lambda=1$.
    Its target consists of the left half of $\mu$ translated by $-\b{e}_1$ and the right half translated by $\b{e}_1$, so $\nabla\varphi^*$ is a translation on each of the two sets $Y_i$.

    On the closed ball $\bar B_b(\b{0})$, the radial potential $\varphi(\b{x})=\tfrac12\abs{\b{x}}^2+a\max\qty{0,\abs{\b{x}}-r}$ with $0<r<b$ and $a>0$ satisfies \ref{hyp:J} with $\lambda=1$ and $\Lambda=1+a/r$.
    The support of its target is the union of the ball $\bar B_r(\b{0})$ and the shell $\set{\b{y}:r+a\leq\abs{\b{y}}\leq b+a}$, so the sets $Y_i$ need not be convex.
    In both examples $\varphi-\frac12\abs{\b{x}}^2$ is convex, so $\lambda=1$.
    In the second, $\nabla\varphi^*$ is the identity on the ball and $\nabla\varphi^*(\b{y})=\b{y}-a\b{y}/\abs{\b{y}}$ on the shell.
    For $\b{y},\b{y}'$ in the shell,
    \begin{align*}
        \MoveEqLeft a\qty(\frac{\b{y}}{\abs{\b{y}}}-\frac{\b{y}'}{\abs{\b{y}'}})\cdot(\b{y}-\b{y}')\\
        &=a\qty(\abs{\b{y}}+\abs{\b{y}'})\qty(1-\frac{\b{y}\cdot\b{y}'}{\abs{\b{y}}\abs{\b{y}'}})
        &&\text{[expand]}\\
        &\leq\frac{2a\abs{\b{y}}\abs{\b{y}'}}{r+a}\qty(1-\frac{\b{y}\cdot\b{y}'}{\abs{\b{y}}\abs{\b{y}'}})
        &&\text{[$\abs{\b{y}},\abs{\b{y}'}\geq r+a$]}\\
        &\leq\frac{a}{r+a}\abs{\b{y}-\b{y}'}^2
        &&\text{[$\abs{\b{y}-\b{y}'}^2=\qty(\abs{\b{y}}-\abs{\b{y}'})^2+2\abs{\b{y}}\abs{\b{y}'}-2\b{y}\cdot\b{y}'$]}.
    \end{align*}
    Subtracting this from $\abs{\b{y}-\b{y}'}^2$ gives \eqref{eq:piecewise-monotone} with $\Lambda^{-1}=r/(r+a)$.
\end{example}

Under \ref{hyp:J}, define $\X_i:=\nabla\varphi^*(\inter Y_i)$ for $1\leq i\leq k$ and the \emph{tear}
\[
    \Sigma:=\inter\X\smallsetminus\bigcup_{i=1}^k\X_i.
\]
We call a point of $\Sigma$ a \emph{junction} if it lies in three or more closures $\bar{\X}_i$, and write $\Jj$ for the set of junctions.

Each part of \ref{hyp:J} plays a distinct role:
\begin{itemize}
    \item The lower bound $\lambda I\leq D^2\varphi$ makes $\varphi$ $\lambda$-strongly convex, so the pulled-back seeds \eqref{eq:pulled-back-seeds} are defined, \eqref{eq:cocoercive} holds, and \Cref{lem:sample-geometry} applies.
    \item The positive distance between the sets $Y_i$ bounds the transport jump below, so the surface term in \Cref{thm:jumps} is finite whenever the trace difference $[u]$ is square integrable on $\Sigma$.
    \item The monotonicity bound \eqref{eq:piecewise-monotone} is the upper bound of \ref{hyp:R} seen from the target.
    When $Y_i$ is convex, it is equivalent to $\Lambda^{-1}I\leq D^2\varphi^*$ on $\inter Y_i$.
    This bound gives $\Lambda$-Lipschitz regularity of $\nabla\varphi$ on each $\X_i$ and rules out tears inside each $\X_i$, since two distinct points of $Y_i$ sent to the same source point by $\nabla\varphi^*$ would make the left-hand side of \eqref{eq:piecewise-monotone} vanish.
    In particular, when $k=1$, \ref{hyp:J} implies \ref{hyp:R}.
    \item The Lipschitz boundaries of $Y_i$ keep the tear transversal to $\partial\X$, ensuring that $\partial\Sigma$ has $\sigma$-finite $\H^{d-2}$-measure, and the three-set condition gives the junctions $\Jj$ finite $\H^{d-2}$-measure \cite{Alberti:1992}.
    Because sets of $\sigma$-finite $\H^{d-2}$-measure have zero $2$-capacity, we can cut off functions near $\Jj\cup\partial\Sigma$ at arbitrarily small energy cost.
    The three-set condition is weaker than the affine independence of Kitagawa and McCann \cite[Definition~4.11]{Kitagawa:2019b}, which uses the convex hulls of the $Y_i$.
\end{itemize}

The next lemma describes the geometry of the tear. Its proof is deferred to \Cref{sec:jump-structure}.

\begin{lemma}[Structure of the tear]\label{lem:jump-structure}
Assume $d\geq2$, \ref{hyp:A1} and \ref{hyp:J}. Then:
\begin{enumerate}[label=(\alph*), ref=(\alph*)]
    \item \label{lem:jump-structure:a} The sets $\X_i$ are pairwise disjoint open subsets of $\inter\X$. 
    On each $Y_i$, $\nabla\varphi^*$ is bi-Lipschitz onto $\bar{\X}_i$. 
    Its inverse $\nabla\varphi_i$ is $\Lambda$-Lipschitz and agrees on $\X_i$ with $\nabla\varphi$, which exists throughout $\X_i$ and satisfies $\lambda I\leq D^2\varphi\leq\Lambda I$ there.
    The notation $\nabla\varphi_i$ records that this map extends $\nabla\varphi$ from $\X_i$ to $\bar{\X}_i$. No function $\varphi_i$ is meant.
    \item \label{lem:jump-structure:b} The tear $\Sigma$ is relatively closed in $\inter\X$ and consists of the interior points where $\varphi$ is not differentiable, so $\Sigma$ has zero Lebesgue measure. 
    The sets $\bar{\X}_i$ cover $\X$, that is $\X=\bigcup_{i=1}^k\bar{\X}_i$, and two distinct closures intersect only in the closure of the tear,
    \begin{equation}\label{eq:two-closures}
        \bar{\X}_i\cap\bar{\X}_j\subset\bar\Sigma,
        \qquad i\neq j.
    \end{equation}
    At every $\b{x}\in\inter\X$, the extreme points of $\partial\varphi(\b{x})$ lie in $\bigcup_i Y_i$, and $\partial\varphi(\b{x})\cap Y_i$ equals $\{\nabla\varphi_i(\b{x})\}$ if $\b{x}\in\bar{\X}_i$ and is empty otherwise. In particular, an interior point belongs to $\Sigma$ if and only if it lies in at least two closures $\bar{\X}_i$, so every non-junction point of $\Sigma$ lies in exactly two.
    \item \label{lem:jump-structure:c} The set of points of $\X$ in three or more closures $\bar{\X}_i$ has finite $\H^{d-2}$-measure. 
    In particular, $\Jj$ has finite $\H^{d-2}$-measure.
    \item \label{lem:jump-structure:d} On $\Sigma\smallsetminus\Jj$, $\Sigma$ is a $C^{1,1}$ hypersurface. 
    Near a point $\b{x}\in\Sigma\smallsetminus\Jj$ separating $\X_i$ from $\X_j$ ($i<j$), let $\vu{n}$ be the unit normal pointing into $\X_j$, and let $\nabla\varphi^-=\nabla\varphi_i$, $\nabla\varphi^+=\nabla\varphi_j$ be the two gradient traces. 
    Then
    \begin{equation}\label{eq:jump-segment}
        \partial\varphi(\b{x})=\qty{\b{\sigma}(\b{x},t):t\in[0,1]},
        \qquad
        \b{\sigma}(\b{x},t)=(1-t)\nabla\varphi^-(\b{x})+t\nabla\varphi^+(\b{x}),
    \end{equation}
    the jump is normal to $\Sigma$ and bounded below by the component separation, with $\Sigma=\emptyset$ when $k=1$,
    \begin{equation}\label{eq:jump-normal}
        [\nabla\varphi]=\abs{[\nabla\varphi]}\,\vu{n},
        \qquad
        \abs{[\nabla\varphi]}\geq\min_{i\neq j}\dist(Y_i,Y_j),
    \end{equation}
    and as matrix-valued Radon measures on $\inter\X$,
    \begin{equation}\label{eq:hessian-jump}
        D^2\varphi=H\d\b{x}+\abs{[\nabla\varphi]}\,\vu{n}\otimes\vu{n}\,\H^{d-1}\restriction_{\Sigma}.
    \end{equation}
    \item\label{lem:jump-structure:e} The boundary $\partial\Sigma=\bar\Sigma\cap\partial\X$ of the tear has $\sigma$-finite $\H^{d-2}$-measure.
\end{enumerate}
\end{lemma}

By \crefpart{lem:jump-structure}{lem:jump-structure:d}, every $u\in H^1(\inter\X\smallsetminus\Sigma)$ has well-defined one-sided traces $u^\pm\in L^2_{\mathrm{loc}}(\Sigma\smallsetminus\Jj,\H^{d-1})$ in the local graph cylinders from the proof of \crefpart{lem:jump-structure}{lem:jump-structure:d}, so the surface integral in $\Qq(u)$ is well-defined in $[0,+\infty]$.
By \crefpart{lem:jump-structure}{lem:jump-structure:a}, $H\geq\lambda I$ almost everywhere on $\inter\X\smallsetminus\Sigma$, so the bulk integral in $\Qq(u)$ is at most $\frac{\rho_+}{\lambda}\norm{\nabla u}_{L^2(\inter\X\smallsetminus\Sigma)}^2<\infty$ for every $u\in H^1(\inter\X\smallsetminus\Sigma)$. Hence the domain of $\Qq$ is
\begin{align}\label{eq:jump-domain}
    D(\Qq):=\set{u\in L^2(\mu):\Qq(u)<\infty}=\set{u\in H^1(\inter\X\smallsetminus\Sigma):\int_\Sigma\frac{\rho[u]^2}{\abs{[\nabla\varphi]}}\d\H^{d-1}<\infty}.
\end{align}

\subsection{The lower bound}\label{sec:jump-lower}

The lower bound of \crefpart{lem:lower-bound}{lem:lower-bound:a} assumes nothing about $D^2\varphi$.
Under \ref{hyp:J}, the surface part of \eqref{eq:hessian-jump} turns its right-hand side into the energy of \Cref{thm:jumps}.

\begin{lemma}[Lower bound]\label{lem:jump-lower}
    Assume \ref{hyp:A1}, \ref{hyp:A2} and \ref{hyp:J}.
    For every $N$ let $\b{u}_N\in\R^N$, and suppose that $I_N\b{u}_N$ converges weakly in $L^2(\mu)$ to some $u$.
    If $u\in H^1(\inter\X\smallsetminus\Sigma)$, then
    \begin{align*} \liminf_{N\to\infty}Q_N(\b{u}_N)\geq \Qq(u). \end{align*}
    Otherwise, $\liminf_{N\to\infty}Q_N(\b{u}_N)=+\infty$.
\end{lemma}

\begin{proof}
By \crefpart{lem:lower-bound}{lem:lower-bound:a}, $\liminf_{N\to\infty}Q_N(\b{u}_N)\geq\tl{\Qq}(u)$.
It therefore suffices to show that $\tl{\Qq}(u)<\infty$ implies $u\in H^1(\inter\X\smallsetminus\Sigma)$, and that $\tl{\Qq}(u)\geq\Qq(u)$ for every $u\in H^1(\inter\X\smallsetminus\Sigma)$.

\emph{Step 1. Regularity on each $\X_\ell$.}
Suppose that $\tl{\Qq}(u)<\infty$, and fix $\ell$.
Since $\Sigma\cap\X_\ell=\emptyset$, \eqref{eq:hessian-jump} gives
\[
    \int_{\inter\X}\frac1\rho\,\b{\psi}\otimes\b{\psi}\contr\d D^2\varphi=\int_{\X_\ell}\frac1\rho\,\b{\psi}\cdot H\b{\psi}\d\b{x},
    \qquad
    \b{\psi}\in C_c^\infty(\X_\ell;\R^d).
\]
Restricting the supremum that defines $\tl{\Qq}(u)$ to these fields gives
\[
    \sup_{\b{\psi}\in C_c^\infty(\X_\ell;\R^d)}\qty{-2\int_{\X_\ell}u\nabla\cdot\b{\psi}\d\b{x}-\int_{\X_\ell}\frac1\rho\,\b{\psi}\cdot H\b{\psi}\d\b{x}}\leq\tl{\Qq}(u)<\infty.
\]
On $\X_\ell$, $\lambda I\leq H\leq\Lambda I$ by \crefpart{lem:jump-structure}{lem:jump-structure:a}, and $\rho_-\leq\rho\leq\rho_+$.
These bounds are all that the proof of \crefpart{lem:lower-bound}{lem:lower-bound:b} uses from \eqref{eq:q-sup-norm} on.
That argument therefore runs with $\X$ replaced by the open set $\X_\ell$ and $C_c^\infty(\inter\X;\R^d)$ by $C_c^\infty(\X_\ell;\R^d)$, which is dense in $L^2(\X_\ell;\R^d)$.
It gives $u\in H^1(\X_\ell)$.
The sets $\X_\ell$ are finitely many disjoint open sets whose union is $\inter\X\smallsetminus\Sigma$, so $u\in H^1(\inter\X\smallsetminus\Sigma)$.

\emph{Step 2. Integration by parts away from the junctions.}
From now on let $u\in H^1(\inter\X\smallsetminus\Sigma)$.
Let $V\subset\inter\X$ be open with compact closure $\bar V\subset\inter\X\smallsetminus\Jj$.
By \crefpart{lem:jump-structure}{lem:jump-structure:b}, every point of $\Sigma\cap\bar V$ lies in exactly two closures $\bar{\X}_\ell$.
About each such point, the proof of \crefpart{lem:jump-structure}{lem:jump-structure:d} gives an open cylinder in $\inter\X$ in which $\Sigma$ is the graph of a $C^{1,1}$ function.
The parts of the cylinder below and above the graph are bounded Lipschitz domains, each contained in one of the sets $\X_\ell$.

Finitely many of these cylinders, $C_1,\dots,C_M$, cover the compact set $\Sigma\cap\bar V$.
Write $C_m^-$ and $C_m^+$ for the parts of $C_m$ below and above the graph, oriented so that $\vu{n}$ points from $C_m^-$ into $C_m^+$.
Since $u\in H^1(C_m^\pm)$, the trace theorem \cite[Section~4.3]{Evans:2015} gives traces $u^\pm\in L^2(\Sigma\cap C_m)$, and the Gauss--Green formula holds on $C_m^\pm$ with these traces.
The traces are limits of averages of $u$ over $B_r(\b{x})\cap C_m^\pm$ as $r\downarrow0$ \cite[Section~4.3]{Evans:2015}.
So they agree where two cylinders overlap, and they define $u^\pm\in L^2(\Sigma\cap V)$.

Let $\b{\psi}\in C_c^\infty(C_m;\R^d)$.
The outward normal of $C_m^-$ on $\Sigma$ is $\vu{n}$, and that of $C_m^+$ is $-\vu{n}$.
So
\[
    -\int_{C_m^\pm}u\nabla\cdot\b{\psi}\d\b{x}=\int_{C_m^\pm}\nabla u\cdot\b{\psi}\d\b{x}\pm\int_{\Sigma\cap C_m}u^\pm\,\b{\psi}\cdot\vu{n}\d\H^{d-1}.
\]
Adding the two identities, since $\Sigma$ has zero volume and $[u]=u^+-u^-$,
\[
    -\int_{C_m}u\nabla\cdot\b{\psi}\d\b{x}=\int_{C_m\smallsetminus\Sigma}\nabla u\cdot\b{\psi}\d\b{x}+\int_{\Sigma\cap C_m}[u]\,\b{\psi}\cdot\vu{n}\d\H^{d-1}.
\]
Now let $\b{\psi}\in C_c^\infty(V;\R^d)$.
A smooth partition of unity for the compact set $\Sigma\cap\supp\b{\psi}$ and its cover by $C_1,\dots,C_M$ \cite[Lemma~9.3]{Brezis:2011} writes $\b{\psi}$ as a finite sum of fields in $C_c^\infty(C_m;\R^d)$ and one field in $C_c^\infty(V\smallsetminus\Sigma;\R^d)$.
Applying the previous display on each $C_m$ and the definition of the weak gradient on $V\smallsetminus\Sigma$, where no surface term appears, then summing gives
\begin{equation}\label{eq:jump-ibp}
    -\int_{\X} u\nabla\cdot\b{\psi}\d\b{x}=\int_{V\smallsetminus\Sigma}\nabla u\cdot\b{\psi}\d\b{x}+\int_{\Sigma\cap V}[u]\,\b{\psi}\cdot\vu{n}\d\H^{d-1},
    \qquad
    \b{\psi}\in C_c^\infty(V;\R^d).
\end{equation}

\emph{Step 3. Completing the square.}
    The measure $\tr D^2\varphi$ is finite on $V$, since $\bar V$ is a compact subset of $\inter\X$.
    By \eqref{eq:hessian-jump}, it equals $\tr H\d\b{x}+\abs{[\nabla\varphi]}\,\H^{d-1}\restriction_{\Sigma}$ on $V$.
    On the Hilbert space $H_V=L^2(V,\tr D^2\varphi;\R^d)$ define
    \[
        q_V(\b{a})=\int_V\frac1\rho\,\b{a}\otimes\b{a}\contr\d D^2\varphi=\int_{V\smallsetminus\Sigma}\frac{\b{a}\cdot H\b{a}}{\rho}\d\b{x}+\int_{\Sigma\cap V}\frac{\abs{[\nabla\varphi]}}{\rho}\qty(\b{a}\cdot\vu{n})^2\d\H^{d-1}.
    \]
    Since $\b{a}\cdot H\b{a}\leq\abs{\b{a}}^2\tr H$, $\qty(\b{a}\cdot\vu{n})^2\leq\abs{\b{a}}^2$ and $\rho\geq\rho_-$,
    \[
        0\leq q_V(\b{a})\leq\frac{1}{\rho_-}\int_V\abs{\b{a}}^2\d\qty(\tr D^2\varphi)=\frac{1}{\rho_-}\norm{\b{a}}_{H_V}^2.
    \]
    Volume on $V\smallsetminus\Sigma$ and $\H^{d-1}\restriction_\Sigma$ are mutually singular, so we may define a field $\b{a}_*$ separately on the two sets,
    \[
        \b{a}_*=\rho H^{-1}\nabla u\quad\text{on }V\smallsetminus\Sigma,
        \qquad
        \b{a}_*=\frac{\rho[u]}{\abs{[\nabla\varphi]}}\,\vu{n}\quad\text{on }\Sigma\cap V.
    \]
    By $\lambda I\leq H\leq\Lambda I$ on each $\X_\ell$, the lower bound \eqref{eq:jump-normal} on $\abs{[\nabla\varphi]}$, and $u^\pm\in L^2(\Sigma\cap V)$ from Step~2, with the surface term absent when $k=1$,
    \[
        \norm{\b{a}_*}_{H_V}^2\leq\frac{d\Lambda\rho_+^2}{\lambda^2}\int_{V\smallsetminus\Sigma}\abs{\nabla u}^2\d\b{x}+\frac{\rho_+^2}{\min_{i\neq j}\dist(Y_i,Y_j)}\int_{\Sigma\cap V}[u]^2\d\H^{d-1}<\infty.
    \]
    So $\b{a}_*\in H_V$.
    For $\b{\psi}\in C_c^\infty(V;\R^d)$,
    \begin{align*}
        -\int_{\X} u\nabla\cdot\b{\psi}\d\b{x}
        &=\int_{V\smallsetminus\Sigma}\nabla u\cdot\b{\psi}\d\b{x}+\int_{\Sigma\cap V}[u]\,\b{\psi}\cdot\vu{n}\d\H^{d-1}
        &&\text{[by \eqref{eq:jump-ibp}]}\\
        &=\int_{V\smallsetminus\Sigma}\frac{\b{\psi}\cdot H\b{a}_*}{\rho}\d\b{x}+\int_{\Sigma\cap V}\frac{\abs{[\nabla\varphi]}}{\rho}\qty(\b{\psi}\cdot\vu{n})\qty(\b{a}_*\cdot\vu{n})\d\H^{d-1}
        &&\text{[definition of $\b{a}_*$]}\\
        &=\int_V\frac1\rho\,\b{\psi}\otimes\b{a}_*\contr\d D^2\varphi.
        &&\text{[by \eqref{eq:hessian-jump}]}
    \end{align*}
    Since $\supp\b{\psi}\subset V$, the quadratic term in the definition of $\tl{\Qq}(u)$ is $q_V(\b{\psi})$.
    Hence
    \begin{align*}
        \tl{\Qq}(u)
        &\geq2\int_V\frac1\rho\,\b{\psi}\otimes\b{a}_*\contr\d D^2\varphi-q_V(\b{\psi})
        &&\text{[definition of $\tl{\Qq}$]}\\
        &=q_V(\b{a}_*)-q_V(\b{\psi}-\b{a}_*)
        &&\text{[expand the square]}\\
        &\geq q_V(\b{a}_*)-\frac{1}{\rho_-}\norm{\b{\psi}-\b{a}_*}_{H_V}^2.
        &&\text{[bound on $q_V$ above]}
    \end{align*}
    
    \emph{Step 4. Approximation.}
    Continuous fields with compact support in $V$ are dense in $H_V$, since $\tr D^2\varphi$ is a finite Radon measure on $V$ \cite[Theorem~3.14]{Rudin:1987}.
    Each of them is a uniform limit of fields in $C_c^\infty(V;\R^d)$ supported in a fixed compact subset of $V$ \cite[Proposition~4.21]{Brezis:2011}.
    Uniform convergence implies convergence in $H_V$ because the measure is finite.
    So $C_c^\infty(V;\R^d)$ is dense in $H_V$, and choosing $\b{\psi}$ close to $\b{a}_*$ in $H_V$ in the last display gives
    \[
        \tl{\Qq}(u)\geq q_V(\b{a}_*)=\int_{V\smallsetminus\Sigma}\nabla u\cdot H^{-1}\nabla u\d\mu+\int_{\Sigma\cap V}\frac{\rho[u]^2}{\abs{[\nabla\varphi]}}\d\H^{d-1}.
    \]
    
    \emph{Step 5. Exhaustion.}
    The set $\Jj$ is relatively closed in $\inter\X$, since $\Sigma$ is and each $\bar{\X}_\ell$ is closed.
    For $\eps>0$, the points of $\inter\X\smallsetminus\Jj$ at distance more than $\eps$ from its complement form an open set satisfying the conditions of Step~2.
    These sets increase to $\inter\X\smallsetminus\Jj$ as $\eps\downarrow0$.
    By \crefpart{lem:jump-structure}{lem:jump-structure:c}, $\Jj$ has finite $\H^{d-2}$-measure, so it has zero $\H^{d-1}$-measure and zero volume.
    Monotone convergence in the last display therefore gives $\tl{\Qq}(u)\geq\Qq(u)$.
\end{proof}

\subsection{The recovery sequence}\label{sec:jump-recovery}

Under \ref{hyp:R} we sampled $u$ at the pulled-back seeds $\b{x}^i=\nabla\varphi^*(\b{z}^i)$. 
Under \ref{hyp:J}, a function $u\in H^1(\inter\X\smallsetminus\Sigma)$ has two one-sided traces at $\H^{d-1}$-almost every $\b{x}\in\Sigma\smallsetminus\Jj$.
When the traces differ, a single value at $\b{x}$ cannot represent both.
Every seed on the segment $\partial\varphi(\b{x})$ pulls back to that same point.
Under \ref{hyp:A1} and \ref{hyp:A2}, small-mass seeds can lie on this segment.

We therefore begin with a smooth target function $\psi$ and take $u=\psi\circ\nabla\varphi_\ell$ on each $\X_\ell$. 
For interior pulled-back seeds we sample $\psi(\b{z}^i)$. 
When $\b{x}^i$ lies in some $\X_\ell$, this equals $u(\b{x}^i)$.
On the tear it is a value of $\psi$ on the segment $\partial\varphi(\b{x}^i)$, whose endpoint values are the two traces.
On $\partial\X$ we still sample $\psi\circ\nabla\varphi_\ell$ at $\b{x}^i\in\bar{\X}_\ell$.
We take $\psi=0$ wherever $\nabla\varphi^*$ maps into a neighbourhood of $\partial\Sigma$, so that these values agree where two closures $\bar{\X}_\ell$ intersect.

Part~\ref{lem:jump-recovery:a} of the next lemma bounds the surface cost of this sampling.
Fix $\b{x}\in\Sigma\smallsetminus\Jj$, and let $f(t)=\psi(\b{\sigma}(\b{x},t))$ for $t\in[0,1]$.
Then $f(0)=u^-(\b{x})$, $f(1)=u^+(\b{x})$, and $f'(t)=\abs{[\nabla\varphi](\b{x})}\,\nabla\psi(\b{\sigma}(\b{x},t))\cdot\vu{n}(\b{x})$ by \eqref{eq:jump-normal}.
So the surface integrand in part~\ref{lem:jump-recovery:a} below satisfies
\begin{align*}
    \rho\abs{[\nabla\varphi]}\int_0^1\qty(\nabla\psi(\b{\sigma}(\b{x},t))\cdot\vu{n})^2\d t
    &=\frac{\rho}{\abs{[\nabla\varphi]}}\int_0^1f'(t)^2\d t
    &&\text{[expression for $f'$]}\\
    &\geq\frac{\rho}{\abs{[\nabla\varphi]}}\qty(\int_0^1f'(t)\d t)^2
    &&\text{[Cauchy--Schwarz]}\\
    &=\frac{\rho[u]^2}{\abs{[\nabla\varphi]}},
    &&\text{[$f(1)-f(0)=[u]$]}
\end{align*}
which is the surface density in \Cref{thm:jumps}.
Equality holds when $f$ is affine, that is when $\psi$ is affine on the segment $\partial\varphi(\b{x})$.
In part~\ref{lem:jump-recovery:b} we sample a smoothing of this affine interpolation.

\begin{lemma}[Recovery under \ref{hyp:J}]\label{lem:jump-recovery}
    Assume \ref{hyp:A1}, \ref{hyp:A2} and \ref{hyp:J}.
    \begin{enumerate}[label=(\alph*), ref=(\alph*)]
        \item\label{lem:jump-recovery:a} Let $O\subset\R^d$ be an open neighbourhood of $\partial\Sigma$, and let $\psi\in C_c^\infty(\R^d)$ vanish at every $\b{y}\in\R^d$ with $\nabla\varphi^*(\b{y})\in O$. Define $u=\psi\circ\nabla\varphi_\ell$ on $\X_\ell\cup(\partial\X\cap\bar{\X}_\ell)$ for each $\ell$, and take the samples
        \begin{align*} v_N^i=\begin{cases} \psi(\b{z}^i), & \b{x}^i\in\inter\X,\\ u(\b{x}^i), & \b{x}^i\in\partial\X. \end{cases} \end{align*}
        Then $I_N\b{v}_N\to u$ in $L^2(\mu)$, and
        \begin{align*} \MoveEqLeft\limsup_{N\to\infty}Q_N(\b{v}_N)\leq\int_{\X\smallsetminus\Sigma}\nabla u\cdot H^{-1}\nabla u\d\mu+\int_\Sigma\int_0^1\rho\abs{[\nabla\varphi]}\qty(\nabla\psi\qty(\b{\sigma}(\b{x},t))\cdot\vu{n})^2\d t\d\H^{d-1}(\b{x}). \end{align*}
        \item\label{lem:jump-recovery:b} For every $u\in D(\Qq)$, there is a recovery sequence $\b{s}_N$.
    \end{enumerate}
\end{lemma}

\begin{proof}[Proof of \ref{lem:jump-recovery:a}]
    First note that $u$ is well-defined on $\partial\X$. 
    Indeed, the sets $\bar{\X}_\ell$ cover $\X$ by \crefpart{lem:jump-structure}{lem:jump-structure:b}, and each $\nabla\varphi_\ell$ is continuous on $\bar{\X}_\ell$ by \crefpart{lem:jump-structure}{lem:jump-structure:a}. 
    On any boundary overlap $\b{x}\in\bar{\X}_i\cap\bar{\X}_j\cap\partial\X$, \eqref{eq:two-closures} gives $\b{x}\in\bar\Sigma\cap\partial\X=\partial\Sigma\subset O$. 
    Since $\nabla\varphi^*\circ\nabla\varphi_\ell=\mathrm{id}$ on $\bar{\X}_\ell$ for every $\ell$, the vanishing assumption yields $\psi(\nabla\varphi_i(\b{x}))=\psi(\nabla\varphi_j(\b{x}))=0$.
    
    Fix $\b{x}\in\X_\ell$. 
    By \eqref{eq:cells-shrink}, the pulled-back seed $\b{x}^i$ of any cell containing $\b{x}$ tends to $\b{x}$, so it eventually lies in $\X_\ell$ and as a result $\b{z}^i=\nabla\varphi_\ell(\b{x}^i)$ by \eqref{eq:subgradient-inverse-main}. 
    Continuity of $\psi\circ\nabla\varphi_\ell$ thus gives $v_N^i\to u(\b{x})$. 
    The sets $\X_\ell$ cover $\X$ up to a null set, and all samples are bounded by $\norm{\psi}_\infty$, so dominated convergence gives $I_N\b{v}_N\to u$ in $L^2(\mu)$.
    
    For any fixed $\eta>0$, we split the graph energy into interior and boundary-layer facets:
    \begin{align}\label{eq:Q-decomp-boundary}
        Q_N(\b{v}_N) = \sum_{\dist(F^{ij},\partial\X)\geq\eta}\tau^{ij}(v_N^j-v_N^i)^2 + \sum_{\dist(F^{ij},\partial\X)<\eta}\tau^{ij}(v_N^j-v_N^i)^2.
    \end{align}
    Take $N$ large enough that $r_N<\eta$. For every facet $F^{ij}$ with $\dist(F^{ij},\partial\X)\geq\eta$, \eqref{eq:cells-shrink} ensures that both pulled-back seeds $\b{x}^i,\b{x}^j$ lie in $\inter\X$, so $v_N^i=\psi(\b{z}^i)$ and $v_N^j=\psi(\b{z}^j)$. 
    The fundamental theorem of calculus along $[\b{z}^i,\b{z}^j]$ and Jensen's inequality give
    \[ 
        \tau^{ij}\qty(v_N^j-v_N^i)^2=m^{ij}\abs{\b{z}^j-\b{z}^i}\qty(\frac{v_N^j-v_N^i}{\abs{\b{z}^j-\b{z}^i}})^2\leq m^{ij}\int_{[\b{z}^i,\b{z}^j]}\qty(\nabla\psi\cdot\vu{n}^{ij})^2\d\H^1. 
    \]
    Across a tear, neighbouring seeds stay a macroscopic distance apart, so $\nabla\psi$ varies along $[\b{z}^i,\b{z}^j]$ and cannot be pulled out at a single point as in \Cref{lem:recovery}.
    To pass to the limit, we lift $D^2\varphi_N$ to the non-negative matrix-valued Radon measure $\Gamma_{\varphi_N}$ on $\inter\X\times\R^d$ constructed in \Cref{sec:lifted-hessian}, which pairs each facet $F^{ij}$ with its seed segment $[\b{z}^i,\b{z}^j]$ under the matrix weight $\vu{n}^{ij}\otimes\vu{n}^{ij}$ (\crefpart{lem:lifted-hessian}{lem:lifted-hessian:a}).
    Choose a continuous cutoff $0\leq\zeta\leq 1$ compactly supported in $\inter\X$ with $\zeta\equiv 1$ wherever $\dist(\cdot,\partial\X)\geq\eta$. Summing the previous bound over interior facets and including the remaining non-negative facet terms yields
    \[ 
        \sum_{\dist(F^{ij},\partial\X)\geq\eta}\tau^{ij}(v_N^j-v_N^i)^2\leq\int_{\inter\X\times\R^d}\zeta(\b{x})\rho(\b{x})\,\nabla\psi(\b{y})\otimes\nabla\psi(\b{y})\contr\d\Gamma_{\varphi_N}(\b{x},\b{y}). 
    \]
    
    The test field in this bound is continuous with compact support. Uniform convergence of $\varphi_N$ and \crefpart{lem:lifted-hessian}{lem:lifted-hessian:b} therefore give the same integral against $\Gamma_\varphi$ in the limit. Since $0\leq\zeta\leq1$ and the integrand is non-negative, replacing $\zeta$ by $1$ gives
    \begin{equation}\label{eq:Q-bound-away}
    \begin{aligned}
        \limsup_{N\to\infty}\sum_{\dist(F^{ij},\partial\X)\geq\eta}\tau^{ij}(v_N^j-v_N^i)^2
        &\leq \int_{\inter\X\times\R^d}\zeta(\b{x})\rho(\b{x})\,\nabla\psi(\b{y})\otimes\nabla\psi(\b{y})\contr\d\Gamma_\varphi(\b{x},\b{y})\\
        &\leq \bar{\Qq}(\nabla\psi),
    \end{aligned}
    \end{equation}
    where for any bounded Borel field $\b{a}$ of compact support in $\R^d$ we define
    \begin{align*} \bar{\Qq}(\b{a})=\int_{\inter\X\times\R^d}\rho(\b{x})\,\b{a}(\b{y})\otimes\b{a}(\b{y})\contr\d\Gamma_\varphi(\b{x},\b{y}). \end{align*}
    Because \crefpart{lem:lifted-hessian-phi}{lem:lifted-hessian-phi:b} holds for every continuous compactly supported test, the non-negative matrix-valued Radon measure $\Gamma_\varphi$ equals the sum of the two measures on its right-hand side. Letting $\zeta\uparrow\1_{\inter\X}$ by monotone convergence therefore extends this splitting to any bounded Borel field $\b{a}$ of compact support in $\R^d$, giving for $\b{a}=\nabla\psi$:
    \begin{equation}\label{eq:Q-bound-equality}
    \begin{aligned}
        \bar{\Qq}(\nabla\psi)
        &= \int_{\inter\X\smallsetminus\Sigma}\rho\,\nabla\psi(\nabla\varphi)\cdot H\nabla\psi(\nabla\varphi)\d\b{x}
        \\&\quad+ \int_\Sigma\int_0^1\rho\abs{[\nabla\varphi]}\qty(\nabla\psi(\b{\sigma}(\b{x},t))\cdot\vu{n})^2\d t\d\H^{d-1}(\b{x}).
    \end{aligned}
    \end{equation}
    On each $\X_\ell$, $u=\psi\circ\nabla\varphi$, so the chain rule gives $\nabla\psi(\nabla\varphi)=H^{-1}\nabla u$. 
    Substituting this into the first integrand shows that $\bar{\Qq}(\nabla\psi)$ equals the right-hand side of \crefpart{lem:jump-recovery}{lem:jump-recovery:a}.
    
    To control the boundary term, we verify the assumptions of \Cref{lem:sample-geometry}. 
    Extend $u$ by zero on $\Sigma\cap O$. 
    For $\b{x}\in\partial\Sigma\subset O$, choose a neighbourhood $U_{\b{x}}\subset O$ where $u\equiv0$. For $\b{x}\in\partial\X\smallsetminus\partial\Sigma$, \eqref{eq:two-closures} implies that $\b{x}$ lies in a single closure $\bar{\X}_\ell$, giving a neighbourhood $U_{\b{x}}$ disjoint from all other closures on which $u=\psi\circ\nabla\varphi_\ell$ is $\Lambda\norm{\nabla\psi}_\infty$-Lipschitz. 
    By compactness of $\partial\X$, finitely many such neighbourhoods $U_{\b{x}}$ cover a boundary strip $K_\delta=\{\b{x}\in\X:\dist(\b{x},\partial\X)\leq\delta\}$ for some $\delta>0$. 
    Subdividing any segment in $K_\delta$ into finitely many pieces lying in these neighbourhoods gives the same Lipschitz bound along the whole segment.
    
    The neighbourhoods $U_{\b{x}}$ for $\b{x}\notin\partial\Sigma$ are disjoint from $\Sigma$, while the rest lie in $O$, giving $\Sigma\cap K_\delta\subset O$.
    Consequently, $v_N^i=u(\b{x}^i)$ for every pulled-back seed $\b{x}^i\in K_\delta$.
    This holds by definition on $\partial\X$, by \eqref{eq:subgradient-inverse-main} in each $\X_\ell$, and on $\Sigma\cap O$ because $\psi(\b{z}^i)=0=u(\b{x}^i)$ there.
    By \eqref{eq:boundary-layer}, the upper limit of the boundary energy tends to zero as $\eta\downarrow0$.
    Together with \eqref{eq:Q-decomp-boundary}--\eqref{eq:Q-bound-equality}, this proves \crefpart{lem:jump-recovery}{lem:jump-recovery:a}.
\end{proof}

\begin{proof}[Proof of \ref{lem:jump-recovery:b}]
    Let $O\subset\R^d$ be an open neighbourhood of $\Jj\cup\partial\Sigma$. We first approximate a function $v:\bigcup_\ell\X_\ell\to\R$ that is Lipschitz on each $\X_\ell$ and vanishes on $O\cap\bigcup_\ell\X_\ell$ by smooth target functions $\psi_\eps\in C_c^\infty(\R^d)$ satisfying the hypotheses of \ref{lem:jump-recovery:a}, and then pass to general $u\in D(\Qq)$ via \Cref{lem:jump-dense}.
    
    \emph{Step 1: Affine lift to target space.} Each restriction $v\restriction_{\X_\ell}$ is Lipschitz and extends uniquely to a Lipschitz function $v_\ell:\bar{\X}_\ell\to\R$ vanishing on $\bar{\X}_\ell\cap O$. 
    Let $\b{x}\in\X\smallsetminus(\Sigma\smallsetminus O)$ lie in two closures.
    By \eqref{eq:two-closures}, $\b{x}\in\bar\Sigma$, so either $\b{x}\in\Sigma\cap O$ or $\b{x}\in\partial\Sigma\subset O$.
    In both cases every $v_\ell$ defined at $\b{x}$ vanishes there.
    So all extensions $v_\ell$ defined at $\b{x}\in\X\smallsetminus(\Sigma\smallsetminus O)$ agree, giving a single value $v(\b{x})$.
    A point $\b{x}\in\Sigma\smallsetminus O$ is not a junction, so it lies in exactly two closures $\bar{\X}_i$ and $\bar{\X}_j$ with $i<j$.
    Its traces are $v^-(\b{x}):=v_i(\b{x})$ and $v^+(\b{x}):=v_j(\b{x})$.
    For any $\b{y}\in\R^d$, put $\b{x}(\b{y})=\nabla\varphi^*(\b{y})\in\X$. If $\b{x}(\b{y})\in\Sigma\smallsetminus O$, then $\b{y}\in\partial\varphi(\b{x}(\b{y}))$, so \eqref{eq:jump-segment} gives a unique $t\in[0,1]$ with $\b{y}=\b{\sigma}(\b{x}(\b{y}),t)$. Define the lift
    \begin{align}\label{eq:lift} \tilde v(\b{y})=\begin{cases} v(\b{x}(\b{y})), & \b{x}(\b{y})\notin\Sigma\smallsetminus O,\\ (1-t)v^-(\b{x}(\b{y}))+t v^+(\b{x}(\b{y})), & \b{x}(\b{y})\in\Sigma\smallsetminus O. \end{cases} \end{align}
    By \Cref{lem:jump-lift-lipschitz}, $\tilde v$ is Lipschitz on $\R^d$. 
    Let $\hat v$ be the product of $\tilde v$ with a function in $C_c^\infty(\R^d)$ that equals one on a neighbourhood of $\operatorname{conv}(\supp\nu)$.
    All segment endpoints lie in $\supp\nu$, so $\hat v$ is a Lipschitz function with compact support that agrees with $\tilde v$ on every $Y_\ell$ and on every segment $\partial\varphi(\b{x})$ (\Cref{fig:lift-1d}).

    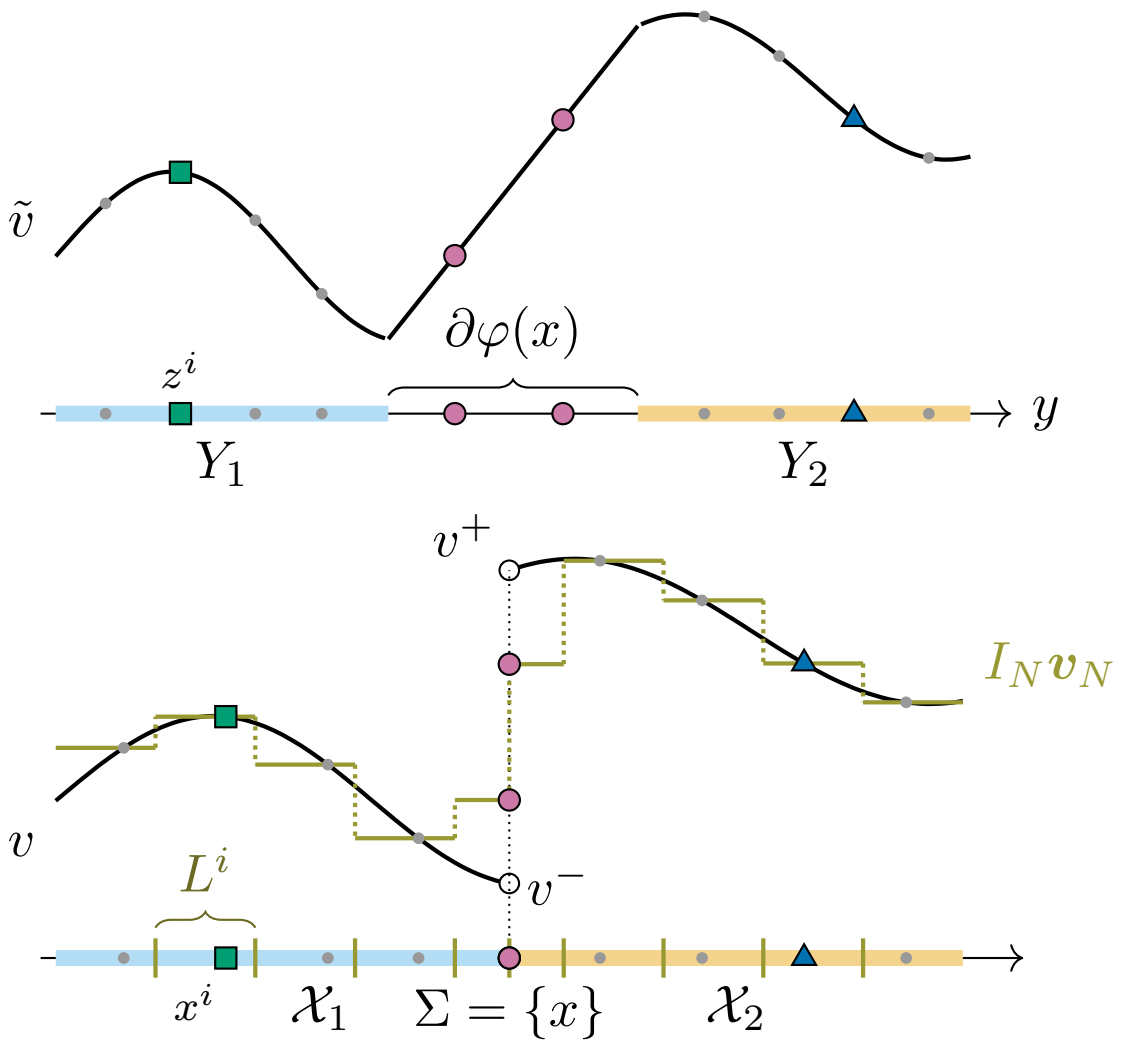
\begin{figure}[ht]
    \centering
    \begin{tikzpicture}[font=\small]
        \draw[->] (-0.1,0)--(6.4,0);
        \draw[line width=3pt,oiSky!45] (0,0)--(3.000,0); \draw[line width=3pt,oiOrange!45] (3.000,0)--(6.000,0);
        \draw[thick] (0.000,1.040) -- (0.030,1.065) -- (0.060,1.090) -- (0.090,1.115) -- (0.120,1.140) -- (0.150,1.165) -- (0.180,1.189) -- (0.210,1.213) -- (0.240,1.237) -- (0.270,1.261) -- (0.300,1.284) -- (0.330,1.306) -- (0.360,1.328) -- (0.390,1.349) -- (0.420,1.370) -- (0.450,1.390) -- (0.480,1.409) -- (0.510,1.428) -- (0.540,1.446) -- (0.570,1.463) -- (0.600,1.479) -- (0.630,1.494) -- (0.660,1.508) -- (0.690,1.522) -- (0.720,1.534) -- (0.750,1.545) -- (0.780,1.556) -- (0.810,1.565) -- (0.840,1.573) -- (0.870,1.580) -- (0.900,1.586) -- (0.930,1.591) -- (0.960,1.595) -- (0.990,1.598) -- (1.020,1.600) -- (1.050,1.600) -- (1.080,1.599) -- (1.110,1.598) -- (1.140,1.595) -- (1.170,1.591) -- (1.200,1.585) -- (1.230,1.579) -- (1.260,1.572) -- (1.290,1.563) -- (1.320,1.554) -- (1.350,1.543) -- (1.380,1.532) -- (1.410,1.519) -- (1.440,1.506) -- (1.470,1.491) -- (1.500,1.476) -- (1.530,1.459) -- (1.560,1.442) -- (1.590,1.424) -- (1.620,1.406) -- (1.650,1.386) -- (1.680,1.366) -- (1.710,1.345) -- (1.740,1.324) -- (1.770,1.302) -- (1.800,1.279) -- (1.830,1.256) -- (1.860,1.233) -- (1.890,1.209) -- (1.920,1.185) -- (1.950,1.160) -- (1.980,1.136) -- (2.010,1.111) -- (2.040,1.086) -- (2.070,1.060) -- (2.100,1.035) -- (2.130,1.010) -- (2.160,0.985) -- (2.190,0.960) -- (2.220,0.935) -- (2.250,0.910) -- (2.280,0.886) -- (2.310,0.862) -- (2.340,0.838) -- (2.370,0.815) -- (2.400,0.792) -- (2.430,0.770) -- (2.460,0.748) -- (2.490,0.727) -- (2.520,0.706) -- (2.550,0.686) -- (2.580,0.667) -- (2.610,0.649) -- (2.640,0.631) -- (2.670,0.614) -- (2.700,0.598) -- (2.730,0.583) -- (2.760,0.569) -- (2.790,0.556) -- (2.820,0.544) -- (2.850,0.533) -- (2.880,0.523) -- (2.910,0.513) -- (2.940,0.505) -- (2.970,0.498) -- (3.000,0.493);
        \draw[thick] (3.000,2.564) -- (3.030,2.574) -- (3.060,2.583) -- (3.090,2.592) -- (3.120,2.600) -- (3.150,2.607) -- (3.180,2.614) -- (3.210,2.620) -- (3.240,2.625) -- (3.270,2.629) -- (3.300,2.633) -- (3.330,2.636) -- (3.360,2.638) -- (3.390,2.639) -- (3.420,2.640) -- (3.450,2.640) -- (3.480,2.639) -- (3.510,2.637) -- (3.540,2.635) -- (3.570,2.631) -- (3.600,2.627) -- (3.630,2.623) -- (3.660,2.617) -- (3.690,2.611) -- (3.720,2.604) -- (3.750,2.596) -- (3.780,2.588) -- (3.810,2.579) -- (3.840,2.569) -- (3.870,2.559) -- (3.900,2.548) -- (3.930,2.536) -- (3.960,2.524) -- (3.990,2.511) -- (4.020,2.498) -- (4.050,2.484) -- (4.080,2.470) -- (4.110,2.455) -- (4.140,2.440) -- (4.170,2.424) -- (4.200,2.407) -- (4.230,2.391) -- (4.260,2.374) -- (4.290,2.356) -- (4.320,2.339) -- (4.350,2.321) -- (4.380,2.303) -- (4.410,2.284) -- (4.440,2.265) -- (4.470,2.247) -- (4.500,2.228) -- (4.530,2.209) -- (4.560,2.190) -- (4.590,2.170) -- (4.620,2.151) -- (4.650,2.132) -- (4.680,2.113) -- (4.710,2.094) -- (4.740,2.075) -- (4.770,2.056) -- (4.800,2.037) -- (4.830,2.019) -- (4.860,2.001) -- (4.890,1.983) -- (4.920,1.965) -- (4.950,1.948) -- (4.980,1.931) -- (5.010,1.914) -- (5.040,1.898) -- (5.070,1.882) -- (5.100,1.866) -- (5.130,1.851) -- (5.160,1.837) -- (5.190,1.823) -- (5.220,1.810) -- (5.250,1.797) -- (5.280,1.784) -- (5.310,1.773) -- (5.340,1.762) -- (5.370,1.751) -- (5.400,1.742) -- (5.430,1.733) -- (5.460,1.724) -- (5.490,1.716) -- (5.520,1.709) -- (5.550,1.703) -- (5.580,1.698) -- (5.610,1.693) -- (5.640,1.689) -- (5.670,1.686) -- (5.700,1.683) -- (5.730,1.681) -- (5.760,1.680) -- (5.790,1.680) -- (5.820,1.681) -- (5.850,1.682) -- (5.880,1.684) -- (5.910,1.687) -- (5.940,1.690) -- (5.970,1.695) -- (6.000,1.700);
        \node[circle,draw,fill=white,inner sep=1.3pt,label={[fill=white,inner sep=1pt]right=2pt:$v^-$}] at (3.0,0.493) {};
        \node[circle,draw,fill=white,inner sep=1.3pt,label={[fill=white,inner sep=1pt]above left=0pt:$v^+$}] at (3.0,2.564) {};
        \draw[densely dotted] (3.0,0)--(3.0,2.564);
        \node[below] at (3.0,-0.05) {$\Sigma=\{x\}$};
        \node[below] at (1.75,-0.05) {$\X_1$}; \node[below] at (4.5,-0.05) {$\X_2$};
        \draw[->] (-0.1,3.6)--(6.32,3.6) node[right] {$y$};
        \draw[line width=3pt,oiSky!45] (0.000,3.6)--(2.200,3.6); \node[below] at (1.100,3.5500000000000003) {$Y_1$};
        \draw[line width=3pt,oiOrange!45] (3.850,3.6)--(6.050,3.6); \node[below] at (4.950,3.5500000000000003) {$Y_2$};
        \draw[decorate,decoration={brace,amplitude=3pt}] (2.200,3.72)--(3.850,3.72) node[midway,above=3pt] {$\partial\varphi(x)$};
        \draw[thick] (0.000,4.640) -- (0.030,4.675) -- (0.061,4.709) -- (0.091,4.743) -- (0.121,4.777) -- (0.151,4.810) -- (0.181,4.843) -- (0.212,4.875) -- (0.242,4.906) -- (0.272,4.936) -- (0.303,4.965) -- (0.333,4.992) -- (0.363,5.019) -- (0.393,5.043) -- (0.424,5.067) -- (0.454,5.088) -- (0.484,5.108) -- (0.514,5.126) -- (0.544,5.143) -- (0.575,5.157) -- (0.605,5.169) -- (0.635,5.179) -- (0.666,5.188) -- (0.696,5.194) -- (0.726,5.198) -- (0.756,5.200) -- (0.787,5.200) -- (0.817,5.197) -- (0.847,5.193) -- (0.877,5.186) -- (0.908,5.177) -- (0.938,5.167) -- (0.968,5.154) -- (0.998,5.139) -- (1.029,5.122) -- (1.059,5.104) -- (1.089,5.084) -- (1.119,5.062) -- (1.150,5.038) -- (1.180,5.013) -- (1.210,4.986) -- (1.240,4.958) -- (1.270,4.929) -- (1.301,4.899) -- (1.331,4.868) -- (1.361,4.836) -- (1.392,4.803) -- (1.422,4.770) -- (1.452,4.736) -- (1.482,4.701) -- (1.513,4.667) -- (1.543,4.632) -- (1.573,4.598) -- (1.603,4.563) -- (1.634,4.529) -- (1.664,4.495) -- (1.694,4.462) -- (1.724,4.430) -- (1.754,4.398) -- (1.785,4.367) -- (1.815,4.337) -- (1.845,4.309) -- (1.876,4.282) -- (1.906,4.256) -- (1.936,4.231) -- (1.966,4.208) -- (1.997,4.187) -- (2.027,4.168) -- (2.057,4.150) -- (2.087,4.134) -- (2.118,4.120) -- (2.148,4.108) -- (2.178,4.098);
        \draw[thick] (3.872,6.174) -- (3.902,6.187) -- (3.933,6.198) -- (3.963,6.208) -- (3.993,6.217) -- (4.023,6.224) -- (4.054,6.230) -- (4.084,6.235) -- (4.114,6.238) -- (4.144,6.240) -- (4.175,6.240) -- (4.205,6.239) -- (4.235,6.236) -- (4.265,6.232) -- (4.296,6.226) -- (4.326,6.219) -- (4.356,6.211) -- (4.386,6.201) -- (4.417,6.190) -- (4.447,6.178) -- (4.477,6.164) -- (4.507,6.149) -- (4.538,6.133) -- (4.568,6.116) -- (4.598,6.098) -- (4.628,6.079) -- (4.659,6.059) -- (4.689,6.038) -- (4.719,6.016) -- (4.749,5.993) -- (4.780,5.969) -- (4.810,5.945) -- (4.840,5.921) -- (4.870,5.896) -- (4.901,5.870) -- (4.931,5.844) -- (4.961,5.818) -- (4.991,5.792) -- (5.022,5.766) -- (5.052,5.739) -- (5.082,5.713) -- (5.112,5.687) -- (5.143,5.661) -- (5.173,5.635) -- (5.203,5.610) -- (5.233,5.585) -- (5.264,5.561) -- (5.294,5.537) -- (5.324,5.514) -- (5.354,5.492) -- (5.385,5.470) -- (5.415,5.450) -- (5.445,5.430) -- (5.475,5.411) -- (5.506,5.394) -- (5.536,5.377) -- (5.566,5.362) -- (5.596,5.348) -- (5.627,5.335) -- (5.657,5.323) -- (5.687,5.313) -- (5.717,5.304) -- (5.747,5.296) -- (5.778,5.290) -- (5.808,5.286) -- (5.838,5.282) -- (5.869,5.280) -- (5.899,5.280) -- (5.929,5.281) -- (5.959,5.284) -- (5.989,5.288) -- (6.020,5.293) -- (6.050,5.300);
        \draw[thick] (2.200,4.093)--(3.850,6.164);
        \node[left] at (0,4.890) {$\tilde v$};
        \draw[tolOlive,line width=0.8pt] (0.000,1.390)--(0.660,1.390);
        \draw[tolOlive,densely dotted,line width=0.8pt] (0.660,1.390)--(0.660,1.596);
        \draw[tolOlive,line width=0.8pt] (0.660,1.596)--(1.320,1.596);
        \draw[tolOlive,densely dotted,line width=0.8pt] (1.320,1.596)--(1.320,1.279);
        \draw[tolOlive,line width=0.8pt] (1.320,1.279)--(1.980,1.279);
        \draw[tolOlive,densely dotted,line width=0.8pt] (1.980,1.279)--(1.980,0.792);
        \draw[tolOlive,line width=0.8pt] (1.980,0.792)--(2.640,0.792);
        \draw[tolOlive,densely dotted,line width=0.8pt] (2.640,0.792)--(2.640,1.045);
        \draw[tolOlive,line width=0.8pt] (2.640,1.045)--(3.000,1.045);
        \draw[tolOlive,densely dotted,line width=0.8pt] (3.000,1.045)--(3.000,1.943);
        \draw[tolOlive,line width=0.8pt] (3.000,1.943)--(3.360,1.943);
        \draw[tolOlive,densely dotted,line width=0.8pt] (3.360,1.943)--(3.360,2.627);
        \draw[tolOlive,line width=0.8pt] (3.360,2.627)--(4.020,2.627);
        \draw[tolOlive,densely dotted,line width=0.8pt] (4.020,2.627)--(4.020,2.365);
        \draw[tolOlive,line width=0.8pt] (4.020,2.365)--(4.680,2.365);
        \draw[tolOlive,densely dotted,line width=0.8pt] (4.680,2.365)--(4.680,1.948);
        \draw[tolOlive,line width=0.8pt] (4.680,1.948)--(5.340,1.948);
        \draw[tolOlive,densely dotted,line width=0.8pt] (5.340,1.948)--(5.340,1.691);
        \draw[tolOlive,line width=0.8pt] (5.340,1.691)--(6.000,1.691);
        \draw[tolOlive,line width=0.8pt] (0.660,-0.13)--(0.660,0.13);
        \draw[tolOlive,line width=0.8pt] (1.320,-0.13)--(1.320,0.13);
        \draw[tolOlive,line width=0.8pt] (1.980,-0.13)--(1.980,0.13);
        \draw[tolOlive,line width=0.8pt] (2.640,-0.13)--(2.640,0.13);
        \draw[tolOlive,line width=0.8pt] (3.000,-0.13)--(3.000,0.13);
        \draw[tolOlive,line width=0.8pt] (3.360,-0.13)--(3.360,0.13);
        \draw[tolOlive,line width=0.8pt] (4.020,-0.13)--(4.020,0.13);
        \draw[tolOlive,line width=0.8pt] (4.680,-0.13)--(4.680,0.13);
        \draw[tolOlive,line width=0.8pt] (5.340,-0.13)--(5.340,0.13);
        \node[tolOlive,right] at (6.00,1.941) {$I_N\b{v}_N$};
         
        \node[left] at (0,0.75) {$v$};
        \fill[black!40] (0.33,3.6) circle (1.1pt);
        \fill[black!40] (0.33,4.99) circle (1.1pt);
        \fill[black!40] (0.45,1.39) circle (1.1pt);
        \fill[black!40] (0.45,0.0) circle (1.1pt);
        \node[rectangle,fill=oiGreen,draw=black,line width=0.4pt,inner sep=0pt,minimum size=4pt] at (0.825,3.6) {};
        \node[rectangle,fill=oiGreen,draw=black,line width=0.4pt,inner sep=0pt,minimum size=4pt] at (0.825,5.196) {};
        \node[rectangle,fill=oiGreen,draw=black,line width=0.4pt,inner sep=0pt,minimum size=4pt] at (1.125,1.596) {};
        \node[rectangle,fill=oiGreen,draw=black,line width=0.4pt,inner sep=0pt,minimum size=4pt] at (1.125,0.0) {};
        \fill[black!40] (1.32,3.6) circle (1.1pt);
        \fill[black!40] (1.32,4.879) circle (1.1pt);
        \fill[black!40] (1.8,1.279) circle (1.1pt);
        \fill[black!40] (1.8,0.0) circle (1.1pt);
        \fill[black!40] (1.76,3.6) circle (1.1pt);
        \fill[black!40] (1.76,4.392) circle (1.1pt);
        \fill[black!40] (2.4,0.792) circle (1.1pt);
        \fill[black!40] (2.4,0.0) circle (1.1pt);
        \node[circle,fill=oiPurple,draw=black,line width=0.4pt,inner sep=0pt,minimum size=4pt] at (2.64,3.6) {};
        \node[circle,fill=oiPurple,draw=black,line width=0.4pt,inner sep=0pt,minimum size=4pt] at (2.64,4.645) {};
        \node[circle,fill=oiPurple,draw=black,line width=0.4pt,inner sep=0pt,minimum size=4pt] at (3.0,1.045) {};
        \node[circle,fill=oiPurple,draw=black,line width=0.4pt,inner sep=0pt,minimum size=4pt] at (3.0,0.0) {};
        \node[circle,fill=oiPurple,draw=black,line width=0.4pt,inner sep=0pt,minimum size=4pt] at (3.355,3.6) {};
        \node[circle,fill=oiPurple,draw=black,line width=0.4pt,inner sep=0pt,minimum size=4pt] at (3.355,5.543) {};
        \node[circle,fill=oiPurple,draw=black,line width=0.4pt,inner sep=0pt,minimum size=4pt] at (3.0,1.943) {};
        \node[circle,fill=oiPurple,draw=black,line width=0.4pt,inner sep=0pt,minimum size=4pt] at (3.0,0.0) {};
        \fill[black!40] (4.29,3.6) circle (1.1pt);
        \fill[black!40] (4.29,6.227) circle (1.1pt);
        \fill[black!40] (3.6,2.627) circle (1.1pt);
        \fill[black!40] (3.6,0.0) circle (1.1pt);
        \fill[black!40] (4.785,3.6) circle (1.1pt);
        \fill[black!40] (4.785,5.965) circle (1.1pt);
        \fill[black!40] (4.275,2.365) circle (1.1pt);
        \fill[black!40] (4.275,0.0) circle (1.1pt);
        \node[regular polygon,regular polygon sides=3,fill=oiBlue,draw=black,line width=0.4pt,inner sep=0pt,minimum size=5.2pt] at (5.28,3.6) {};
        \node[regular polygon,regular polygon sides=3,fill=oiBlue,draw=black,line width=0.4pt,inner sep=0pt,minimum size=5.2pt] at (5.28,5.548) {};
        \node[regular polygon,regular polygon sides=3,fill=oiBlue,draw=black,line width=0.4pt,inner sep=0pt,minimum size=5.2pt] at (4.95,1.948) {};
        \node[regular polygon,regular polygon sides=3,fill=oiBlue,draw=black,line width=0.4pt,inner sep=0pt,minimum size=5.2pt] at (4.95,0.0) {};
        \fill[black!40] (5.775,3.6) circle (1.1pt);
        \fill[black!40] (5.775,5.291) circle (1.1pt);
        \fill[black!40] (5.625,1.691) circle (1.1pt);
        \fill[black!40] (5.625,0.0) circle (1.1pt);
        \node[font=\scriptsize,above=1pt] at (0.825,3.6) {$z^i$};
        \node[font=\scriptsize,below left=1pt and -2pt] at (1.125,0.0) {$x^i$};
        \draw[decorate,decoration={brace,amplitude=3pt},tolOlive!70!black] (0.66,0.2)--(1.32,0.2) node[midway,above=3pt] {$L^i$};
    \end{tikzpicture}
    \caption{One-dimensional illustration of the lift behind the recovery sequence under \ref{hyp:J}.
    Below, $v$ on $\X$ jumps at $\Sigma=\{x\}$ from $v^-$ to $v^+$.
    Above, the lift $\tilde v$ equals $v\circ\nabla\varphi^*$ on $Y_1\cup Y_2$ and interpolates affinely across the gap $\partial\varphi(x)$, which $\nabla\varphi^*$ maps to $x$.
    Sampling $\tilde v$, or in the proof its mollification $\psi_\eps$, at the seeds yields the olive cell function $I_N\b{v}_N$.
    Coloured markers track four seeds, including two gap seeds with exaggerated masses whose adjacent cells climb from $v^-$ to $v^+$ at $x$.}
    \label{fig:lift-1d}
\end{figure}
    
    \emph{Step 2: Energy of the lift.} With $\bar{\Qq}$ as defined in the proof of \ref{lem:jump-recovery:a}, the same monotone convergence argument as in \eqref{eq:Q-bound-equality} applied to \crefpart{lem:lifted-hessian-phi}{lem:lifted-hessian-phi:a} with $\zeta(\b{x})\rho(\b{x})\,\b{a}(\b{y})\otimes\b{a}(\b{y})$ and $\zeta\uparrow\1_{\inter\X}$ gives
    \begin{align}\label{eq:target-energy} \bar{\Qq}(\b{a})=\int_{(\nabla\varphi^*)^{-1}(\inter\X)}\rho(\nabla\varphi^*(\b{y}))\,\b{a}(\b{y})\cdot\adj(D^2\varphi^*(\b{y}))\b{a}(\b{y})\d\b{y}\leq\rho_+\lambda^{1-d}\norm{\b{a}}_{L^2(\R^d)}^2, \end{align}
    since the eigenvalues of $D^2\varphi^*$ lie in $[0,\lambda^{-1}]$ by convexity and \eqref{eq:cocoercive}, so those of its adjugate are at most $\lambda^{1-d}$.
    
    Let $N_0\subset\R^d$ be the Lebesgue-null set where the compactly supported Lipschitz function $\hat v$ is not differentiable, so $N_0$ is bounded.
    Applying \eqref{eq:target-energy} to $\1_{N_0}\b{e}_m$ and summing over $m=1,\dots,d$ gives $\int_{\inter\X\times N_0}\rho(\b{x})\d(\tr\Gamma_\varphi)=0$.
    Taking the surface part in \crefpart{lem:lifted-hessian-phi}{lem:lifted-hessian-phi:b} yields
    \[
        \int_\Sigma\int_0^1\rho(\b{x})\abs{[\nabla\varphi](\b{x})}\1_{N_0}(\b{\sigma}(\b{x},t))\d t\d\H^{d-1}(\b{x})=0.
    \]
    Since $\rho\abs{[\nabla\varphi]}>0$, for $\H^{d-1}$-a.e.\ $\b{x}\in\Sigma$ the function $\hat v$ is differentiable at $\b{\sigma}(\b{x},t)$ for a.e.\ $t\in(0,1)$.
    Fix such an $\b{x}\in\Sigma\smallsetminus O$.
    For $t\in[0,1]$, $\hat v(\b{\sigma}(\b{x},t))=(1-t)v^-(\b{x})+tv^+(\b{x})$, and $\partial_t\b{\sigma}(\b{x},t)=\abs{[\nabla\varphi](\b{x})}\vu{n}(\b{x})$ by \eqref{eq:jump-normal}.
    Differentiating in $t$ at any point where $\hat v$ is differentiable at $\b{\sigma}(\b{x},t)$ gives
    \[ 
        [v](\b{x})=\abs{[\nabla\varphi](\b{x})}\,\nabla\hat v(\b{\sigma}(\b{x},t))\cdot\vu{n}(\b{x}), \qquad\text{so}\qquad \nabla\hat v(\b{\sigma}(\b{x},t))\cdot\vu{n}(\b{x})=\frac{[v](\b{x})}{\abs{[\nabla\varphi](\b{x})}}, 
    \]
    and both sides vanish on $(\Sigma\smallsetminus\Jj)\cap O$.

    On each $\X_\ell$, $v=\hat v\circ\nabla\varphi_\ell$.
    The points $\b{x}\in\X_\ell$ such that $\hat v$ is not differentiable at $\nabla\varphi_\ell(\b{x})$ form the set $\nabla\varphi^*(N_0\cap\inter Y_\ell)$, which is null because $\nabla\varphi^*$ is Lipschitz \cite[2.10.11]{Federer:1969}.
    So the chain rule gives $\nabla v=H\nabla\hat v(\nabla\varphi)$, that is $\nabla\hat v(\nabla\varphi)=H^{-1}\nabla v$, almost everywhere on $\inter\X\smallsetminus\Sigma$.
    Substituting both into \crefpart{lem:lifted-hessian-phi}{lem:lifted-hessian-phi:b} yields
    \begin{align*}
        \bar{\Qq}(\nabla\hat v)
        &= \int_{\inter\X\smallsetminus\Sigma}\rho\,(H^{-1}\nabla v)\cdot H(H^{-1}\nabla v)\d\b{x}
        + \int_\Sigma\int_0^1\rho\abs{[\nabla\varphi]}\qty(\frac{[v]}{\abs{[\nabla\varphi]}})^2\d t\d\H^{d-1} = \Qq(v).
    \end{align*}
    
    \emph{Step 3: Mollification.} Let $\psi_\eps$ be the convolution of $\hat v$ with a standard mollifier supported in $B_\eps(\b{0})$.
    Since $\hat v$ is Lipschitz with compact support, $\psi_\eps\to\hat v$ uniformly and $\nabla\psi_\eps\to\nabla\hat v$ in $L^2(\R^d)$. Because $v=\hat v\circ\nabla\varphi$ on $\inter\X\smallsetminus\Sigma$, uniform convergence gives $\norm{\psi_\eps\circ\nabla\varphi-v}_{L^\infty(\inter\X\smallsetminus\Sigma)}\leq\norm{\psi_\eps-\hat v}_\infty\to0$, hence $\psi_\eps\circ\nabla\varphi\to v$ in $L^2(\mu)$. 
    By the triangle inequality for $\bar{\Qq}^{1/2}$ and \eqref{eq:target-energy},
    \begin{align*}
        \abs{\bar{\Qq}(\nabla\psi_\eps)^{1/2}-\bar{\Qq}(\nabla\hat v)^{1/2}}
        \leq \bar{\Qq}(\nabla\psi_\eps-\nabla\hat v)^{1/2}
        \leq (\rho_+\lambda^{1-d})^{1/2}\norm{\nabla\psi_\eps-\nabla\hat v}_{L^2(\R^d)} \longrightarrow 0,
    \end{align*}
    so $\bar{\Qq}(\nabla\psi_\eps)\to\bar{\Qq}(\nabla\hat v)=\Qq(v)$. 
    Moreover, let $\b{y}\in\R^d$ be such that $\nabla\varphi^*(\b{y})$ lies at distance more than $\eps/\lambda$ from $\R^d\smallsetminus O$.
    Then $\nabla\varphi^*(B_\eps(\b{y}))\subset O$ by \eqref{eq:cocoercive}, so $\hat v\equiv0$ on $B_\eps(\b{y})$ and $\psi_\eps(\b{y})=0$.
    The points at distance more than $\eps/\lambda$ from $\R^d\smallsetminus O$ form an open set, which contains the compact set $\partial\Sigma$ for $\eps$ small.
    So $\psi_\eps$ satisfies the hypotheses of \ref{lem:jump-recovery:a}, with this open set in place of $O$.
    
    \emph{Step 4: Diagonal recovery sequence.} Now take any $u\in D(\Qq)$. 
    By \Cref{lem:jump-dense}, there exist $v_k$, Lipschitz on each $\X_\ell$ and vanishing near $\Jj\cup\partial\Sigma$, with $\norm{v_k-u}_{L^2(\mu)}^2+\Qq(v_k-u)\to0$.
    By the triangle inequality for $\Qq^{1/2}$, $\Qq(v_k)\to\Qq(u)$.
    Applying Steps~1--3 to each $v_k$ yields $\psi_k\in C_c^\infty(\R^d)$ satisfying the hypotheses of \ref{lem:jump-recovery:a} such that $\norm{\psi_k\circ\nabla\varphi-v_k}_{L^2(\mu)}\leq1/k$ and $\abs{\bar{\Qq}(\nabla\psi_k)-\Qq(v_k)}\leq1/k$, hence $\psi_k\circ\nabla\varphi\to u$ in $L^2(\mu)$ and $\bar{\Qq}(\nabla\psi_k)\to\Qq(u)$. For each $k$ and $N$, let $\b{v}_N^{(k)}\in\R^N$ be the sample vector defined in \ref{lem:jump-recovery:a} for $\psi_k$. By \ref{lem:jump-recovery:a}, we may choose strictly increasing $N_1<N_2<\cdots$ such that for all $N\geq N_k$,
    \[ 
        \norm{I_N\b{v}_N^{(k)}-\psi_k\circ\nabla\varphi}_{L^2(\mu)}\leq\frac{1}{k} \qquad\text{and}\qquad Q_N(\b{v}_N^{(k)})\leq\bar{\Qq}(\nabla\psi_k)+\frac{1}{k}. 
    \]
    Setting $\b{s}_N:=\b{v}_N^{(k)}$ for $N_k\leq N<N_{k+1}$ gives $I_N\b{s}_N\to u$ in $L^2(\mu)$ and $\limsup_N Q_N(\b{s}_N)\leq\Qq(u)$. 
    The matching lower bound $\liminf_N Q_N(\b{s}_N)\geq\Qq(u)$ follows from \Cref{lem:jump-lower}.
\end{proof}

\subsection{Proof of the theorem for discontinuous maps}\label{sec:jump-proof}

\begin{proof}[Proof of \Cref{thm:jumps}]
We apply \Cref{prop:convergence} to the form $\Qq$ of \Cref{thm:jumps}, whose domain $D(\Qq)$ is given by \eqref{eq:jump-domain}.
It is a linear subspace containing the constants, and $\Qq$ is non-negative, quadratic, and invariant under adding constants. Moreover, $D(\Qq)$ contains the infinite-dimensional space $C_c^\infty(\inter\X)$, since smooth functions belong to $H^1(\X)$ and have zero jump across $\Sigma$. Because $\partial\X$ has zero volume and $\rho_-\leq\rho\leq\rho_+$, $C_c^\infty(\inter\X)$ is dense in $L^2(\mu)$ \cite[Corollary~4.23]{Brezis:2011}, and hence so is $D(\Qq)$. Because \ref{hyp:A1} and \ref{hyp:A2} persist along every subsequence $N_j\to\infty$, \Cref{lem:poincare,lem:compactness,lem:jump-lower,lem:jump-recovery} supply \ref{prop:convergence:i}--\ref{prop:convergence:iv} of \Cref{prop:convergence}. \Cref{prop:convergence} therefore gives closedness of $\Qq$, \ref{thm:jumps:i}, and \ref{thm:jumps:ii}, since all min--max values $\lambda_k$ are finite.
\end{proof}

%% file: appendices/framework.tex
\section{The convergence framework}\label{app:framework}

\subsection{From graph energies to solutions and spectra}\label{app:story}\label{app:literature}\label{app:lemma}

Both the discrete and continuum equations determine a solution up to a constant. Selecting the zero-mean solution defines a pseudo-inverse, yet the discrete and continuum inverses act on different spaces. Embedding the discrete vectors as piecewise-constant functions puts both variational problems in $L^2(\mu)$, where the lower bound and recovery identify the minimiser and compactness upgrades convergence of the shifted resolvents to operator-norm convergence, following the compact form-convergence principle of \cite{Mosco:1994,kuwae2003convergence}. \Cref{app:torus} illustrates this mechanism on the one-dimensional periodic Laplacian.

\begin{prop}[Convergence of graph solutions]\label{prop:convergence}\label{lem:ot-direct-minimizers}\label{lem:convergence}
  Let $(\X,\mu)$ be a probability space, consider a functional $\Qq: L^2(\mu) \to [0,+\infty]$, and write $D(\Qq)=\set{u \in L^2(\mu): \Qq(u)< \infty}$. Suppose $D(\Qq)$ is a dense linear subspace of $L^2(\mu)$ containing the constants, and that $\Qq$ is a quadratic form on $D(\Qq)$ with $\Qq(v+c)=\Qq(v)$ for every constant $c$.

  For each $N$, let $\R^N$ carry an inner product $\langle\cdot,\cdot\rangle_N$ with norm $\norm{\cdot}_N$, let $I_N:(\R^N,\langle\cdot,\cdot\rangle_N)\to L^2(\mu)$ be a linear isometry with $I_N\b{1}=1$ for $\b{1}=(1,\dots,1)^\top$, so $\norm{\b{1}}_N=1$, and write $\bar{\b{v}}=\langle\b{v},\b{1}\rangle_N$. Let $Q_N(\b{v})=\langle A_N\b{v},\b{v}\rangle_N$ be a non-negative quadratic form with $A_N$ self-adjoint in $\langle\cdot,\cdot\rangle_N$ and $Q_N(\b{v}+c\b{1})=Q_N(\b{v})$ for every $c\in\R$. Assume the following four estimates.
\begin{enumerate}[label=(\roman*), ref=(\roman*)]
\item\label{prop:convergence:i} \emph{Poincaré inequality.} There is a constant $C$ independent of $N$ such that $\norm{\b{v}-\bar{\b{v}}\b{1}}_N^2\leq C Q_N(\b{v})$ for every $\b{v}\in\R^N$.
\item\label{prop:convergence:ii} \emph{Compactness.} For every sequence $N_j\to\infty$, if $\norm{\b{v}_{N_j}}_{N_j}+Q_{N_j}(\b{v}_{N_j})$ is bounded, then $(I_{N_j}\b{v}_{N_j})$ has a subsequence converging strongly in $L^2(\mu)$.
\item\label{prop:convergence:iii} \emph{Lower bound.} If $N_j\to\infty$ and $I_{N_j}\b{v}_{N_j}\to v$ in $L^2(\mu)$, then $\Qq(v)\leq\liminf_j Q_{N_j}(\b{v}_{N_j})$.
\item\label{prop:convergence:iv} \emph{Recovery.} Every $v\in D(\Qq)$ admits a recovery sequence, that is, vectors $\b{s}_N$ such that $I_N\b{s}_N\to v$ in $L^2(\mu)$ and $Q_N(\b{s}_N)\to \Qq(v)$.
\end{enumerate}
Then $\Qq$ is closed. Suppose $\bar{\b{b}}_N=0$ and $I_N\b{b}_N\rightharpoonup b$ in $L^2(\mu)$, and let $\b{u}_N$ be the mean-zero solution of $A_N\b{u}_N=\b{b}_N$. Then $\int_{\X} b\d\mu=0$, and $\E(v)=\tfrac12\Qq(v)-\int_{\X} bv\d\mu$ on $D(\Qq)$ has a unique mean-zero minimiser $u$. Moreover,
\begin{align*} I_N\b{u}_N\longrightarrow u\quad\text{in }L^2(\mu),\qquad Q_N(\b{u}_N)\longrightarrow \Qq(u)=\int_{\X} bu\d\mu. \end{align*}
Every recovery sequence $\b{s}_N$ for $u$ satisfies $\norm{\b{u}_N-\b{s}_N}_N+Q_N(\b{u}_N-\b{s}_N)^{1/2}\to0$.

Let $\lambda_{N,1}\leq\lambda_{N,2}\leq\cdots\leq\lambda_{N,N}$ denote the eigenvalues of $A_N$ with multiplicity, and define
\begin{align*} \lambda_k=\inf_{\substack{V\subset D(\Qq)\\ \dim V=k}}\ \max_{v\in V\smallsetminus\{0\}}\frac{\Qq(v)}{\norm{v}_{L^2(\mu)}^2}, \end{align*}
where the infimum over an empty family of subspaces is $+\infty$. The self-adjoint operator $\Ll:D(\Ll)\to L^2(\mu)$ associated with $\Qq$ has compact resolvent, and its eigenvalues are the finite $\lambda_k$. The minimiser $u$ above satisfies $u\in D(\Ll)$ and $\Ll u=b$. Whenever $\lambda_k<\lambda_{k+1}$, we have $\lambda_{N,k}<\lambda_{N,k+1}$ for all large $N$. Let $\Pi_k$ and $\Pi_{N,k}$ be the $L^2(\mu)$-orthogonal projections onto the spans of the first $k$ eigenfunctions of $\Ll$ and the first $k$ reconstructed eigenvectors of $A_N$, respectively. Then
\begin{align*}
    \lambda_{N,k}&\longrightarrow\lambda_k &&\text{for every }k\geq1,\\
    \norm{\Pi_{N,k}-\Pi_k}_{L^2(\mu)\to L^2(\mu)}&\longrightarrow0 &&\text{whenever }\lambda_k<\lambda_{k+1}.
\end{align*}
\end{prop}

\begin{proof}[Proof of \Cref{prop:convergence}]
\emph{Step 1: Closedness and compact embedding.} We first show that $\Qq$ is lower semicontinuous on $L^2(\mu)$. Let $v_j\to v$ in $L^2(\mu)$. We may assume $\liminf_j \Qq(v_j)<\infty$ and pass to a subsequence, still denoted $v_j$, along which $v_j\in D(\Qq)$ for all $j$ and $\Qq(v_j)$ converges to this finite limit. For each $j$, \ref{prop:convergence:iv} gives a recovery sequence $\qty(\b{s}_N^{(j)})_N$ for $v_j$. Choose strictly increasing indices $N_1<N_2<\cdots$ and set $\b{v}_{N_j}:=\b{s}_{N_j}^{(j)}\in\R^{N_j}$ so that
\begin{align*}
    \norm{I_{N_j}\b{v}_{N_j}-v_j}_{L^2(\mu)}\leq\frac{1}{j}
    \qquad\text{and}\qquad
    \abs{Q_{N_j}(\b{v}_{N_j})-\Qq(v_j)}\leq\frac{1}{j}.
\end{align*}
Then $I_{N_j}\b{v}_{N_j}\to v$ in $L^2(\mu)$, so \ref{prop:convergence:iii} gives $\Qq(v)\leq\liminf_j Q_{N_j}(\b{v}_{N_j})=\lim_j \Qq(v_j)$. This implies that $\Qq$ is closed: if $(v_j)\subset D(\Qq)$ is Cauchy in the norm $\norm{v}_{D(\Qq)}:=(\norm{v}_{L^2(\mu)}^2+\Qq(v))^{1/2}$ and $v_j\to v$ in $L^2(\mu)$, then for each fixed $j$, lower semicontinuity applied to $v_\ell-v_j\to v-v_j$ as $\ell\to\infty$ gives $\Qq(v-v_j)\leq\liminf_\ell \Qq(v_\ell-v_j)\to0$ as $j\to\infty$.

Applying the same diagonal choice $\b{v}_{N_j}=\b{s}_{N_j}^{(j)}$ to any sequence $(v_j)\subset D(\Qq)$ bounded in $\norm{\cdot}_{D(\Qq)}$, \ref{prop:convergence:ii} extracts a subsequence of $(I_{N_j}\b{v}_{N_j})$ converging strongly in $L^2(\mu)$, and hence the same subsequence of $(v_j)$ converges strongly in $L^2(\mu)$. Thus $D(\Qq)$ embeds compactly in $L^2(\mu)$.

\emph{Step 2: Limit Poincaré inequality and well-posedness.} Passing \ref{prop:convergence:i} to the limit along a recovery sequence gives
\begin{align}\label{eq:limit-poincare} \norm{v-\textstyle\int_{\X} v\d\mu}_{L^2(\mu)}^2\leq C \Qq(v),\qquad v\in D(\Qq). \end{align}
Since $\int_{\X} I_N\b{b}_N\d\mu=\bar{\b{b}}_N=0$ and $I_N\b{b}_N\rightharpoonup b$ in $L^2(\mu)$, we have $\int_{\X} b\d\mu=0$. Define the polarisation $\Qq(u,v):=\tfrac14(\Qq(u+v)-\Qq(u-v))$ on $D(\Qq)$ and the mean-zero subspace $D_0(\Qq):=\set{v\in D(\Qq):\int_{\X} v\d\mu=0}$. By \eqref{eq:limit-poincare},
\begin{align*} \Qq(v)\leq\norm{v}_{D(\Qq)}^2\leq(1+C)\Qq(v),\qquad v\in D_0(\Qq), \end{align*}
so $\Qq(\cdot,\cdot)$ is an inner product on $D_0(\Qq)$ whose norm is equivalent to $\norm{\cdot}_{D(\Qq)}$. Since $D_0(\Qq)$ is closed in $(D(\Qq),\norm{\cdot}_{D(\Qq)})$, Riesz representation gives a unique $u\in D_0(\Qq)$ satisfying $\Qq(u,v)=\int_{\X} bv\d\mu$ for all $v\in D_0(\Qq)$. Since both sides vanish on constants, the identity holds for every $v\in D(\Qq)$, and expanding $\E(v)=\tfrac12\Qq(v)-\int_{\X} bv\d\mu$ around $u$ gives
\begin{align*} \E(v)=\E(u)+\tfrac12\Qq(v-u),\qquad v\in D(\Qq), \end{align*}
so $u$ is the unique mean-zero minimiser of $\E$ on $D(\Qq)$, by \eqref{eq:limit-poincare}, and $\Qq(u)=\int_{\X} bu\d\mu$.

Likewise, \ref{prop:convergence:i} gives existence and uniqueness of the mean-zero solution $\b{u}_N$ of $A_N\b{u}_N=\b{b}_N$, which uniquely minimises $E_N(\b{v}):=\tfrac12Q_N(\b{v})-\langle\b{b}_N,\b{v}\rangle_N$ over mean-zero vectors. Because weakly convergent sequences in $L^2(\mu)$ are bounded and $I_N$ is an isometry, $\sup_N\norm{\b{b}_N}_N<\infty$. Testing $A_N\b{u}_N=\b{b}_N$ against $\b{u}_N$ gives $Q_N(\b{u}_N)=\langle\b{b}_N,\b{u}_N\rangle_N\leq\sqrt C\norm{\b{b}_N}_N Q_N(\b{u}_N)^{1/2}$, so both $Q_N(\b{u}_N)$ and $\norm{\b{u}_N}_N$ are bounded.

\emph{Step 3: Convergence of solutions and energies.} By \ref{prop:convergence:ii}, every subsequence of $(I_N\b{u}_N)$ has a further subsequence converging strongly in $L^2(\mu)$ to some $u_\infty$ with $\int_{\X} u_\infty\d\mu=0$. Along this subsequence, $I_N\b{b}_N\rightharpoonup b$ implies $\langle\b{b}_N,\b{v}_N\rangle_N=\langle I_N\b{b}_N,I_N\b{v}_N\rangle_{L^2(\mu)}\to\int_{\X} bw\d\mu$ whenever $I_N\b{v}_N\to w$ strongly in $L^2(\mu)$. For any $v\in D_0(\Qq)$ with recovery sequence $(\b{s}_N)$, the shifted vectors $\tilde{\b{s}}_N:=\b{s}_N-\bar{\b{s}}_N\b{1}$ have zero mean. Since $\bar{\b{s}}_N=\int_{\X} I_N\b{s}_N\d\mu\to0$, they satisfy $I_N\tilde{\b{s}}_N\to v$ and $Q_N(\tilde{\b{s}}_N)=Q_N(\b{s}_N)\to \Qq(v)$. Applying \ref{prop:convergence:iii}, discrete minimality of $\b{u}_N$, and \ref{prop:convergence:iv} in order gives
\begin{align*} \E(u_\infty)\leq\liminf_N E_N(\b{u}_N)\leq\limsup_N E_N(\b{u}_N)\leq\lim_N E_N(\tilde{\b{s}}_N)=\E(v). \end{align*}
Hence $u_\infty=u$ and the whole sequence $I_N\b{u}_N\to u$ in $L^2(\mu)$. Testing $A_N\b{u}_N=\b{b}_N$ against $\b{u}_N$ again gives $Q_N(\b{u}_N)=\langle\b{b}_N,\b{u}_N\rangle_N\to\int_{\X} bu\d\mu=\Qq(u)$. For any recovery sequence $(\b{s}_N)$ for $u$, the equation $A_N\b{u}_N=\b{b}_N$ cancels the cross term in the quadratic expansion, giving
\begin{align*} \tfrac12 Q_N(\b{s}_N-\b{u}_N)=E_N(\b{s}_N)-E_N(\b{u}_N)\longrightarrow0, \end{align*}
and $\norm{\b{s}_N-\b{u}_N}_N=\norm{I_N\b{s}_N-I_N\b{u}_N}_{L^2(\mu)}\to0$ by the isometry of $I_N$.

\emph{Step 4: Operator $\Ll$ and resolvent convergence.} Let $\Ll:D(\Ll)\to L^2(\mu)$ be the self-adjoint operator associated with the closed densely defined form $\Qq$ \cite[Theorem~VIII.15]{Reed:1980}. Since the minimiser $u$ from Step~2 satisfies $\Qq(u,v)=\int_{\X} bv\d\mu$ for all $v\in D(\Qq)$, we have $u\in D(\Ll)$ and $\Ll u=b$. Compactness of $D(\Qq)\hookrightarrow L^2(\mu)$ gives compact resolvent, and the min--max principle identifies the eigenvalues of $\Ll$ with the finite values $\lambda_k$ \cite[Section~XIII.1 and Theorem~XIII.64]{Reed:1978}.

Let $I_N^*:L^2(\mu)\to(\R^N,\langle\cdot,\cdot\rangle_N)$ be the adjoint of $I_N$, and define the compact positive operators on $L^2(\mu)$
\begin{align*} \Rr_N:=I_N(1+A_N)^{-1}I_N^*,\qquad \Rr:=(1+\Ll)^{-1}. \end{align*}
We claim that $f_N\rightharpoonup f$ in $L^2(\mu)$ implies $\Rr_N f_N\to\Rr f$ strongly.
Indeed, $\b{v}_N:=(1+A_N)^{-1}I_N^*f_N$ satisfies $\Rr_N f_N=I_N\b{v}_N$ and minimises
\[
    \b{v}\longmapsto\tfrac12 Q_N(\b{v})+\tfrac12\norm{I_N\b{v}}_{L^2(\mu)}^2-\langle f_N,I_N\b{v}\rangle_{L^2(\mu)}
\]
over $\R^N$.
Comparison with $\b{v}=\b{0}$ bounds both $\norm{\b{v}_N}_N$ and $Q_N(\b{v}_N)$.
Because the added squared norm is continuous under strong $L^2(\mu)$-convergence, the compactness and minimisation argument of Step~3 applies to this functional, whose continuum limit
\[
    v\longmapsto\tfrac12\Qq(v)+\tfrac12\norm{v}_{L^2(\mu)}^2-\langle f,v\rangle_{L^2(\mu)}
\]
on $D(\Qq)$ is uniquely minimised by $\Rr f$.

It follows that $\norm{\Rr_N-\Rr}_{L^2(\mu)\to L^2(\mu)}\to0$.
Otherwise there would exist unit vectors $f_N\in L^2(\mu)$ along a subsequence with $\norm{(\Rr_N-\Rr)f_N}_{L^2(\mu)}$ bounded away from zero.
Passing to a further subsequence with $f_N\rightharpoonup f$, both $\Rr_N f_N$, by the claim above, and $\Rr f_N$, by compactness of $\Rr$, converge strongly to $\Rr f$, a contradiction.

\emph{Step 5: Eigenvalues and spectral projections.} The eigenvalues of the compact positive operator $\Rr_N$ in non-increasing order are $\eta_{N,k}:=(1+\lambda_{N,k})^{-1}$ for $1\leq k\leq N$, together with $\eta_{N,k}:=0$ for $k>N$ coming from the kernel $(I_N\R^N)^\perp$. Those of $\Rr$ are $\eta_k:=(1+\lambda_k)^{-1}$, with $\eta_k:=0$ if $\lambda_k=+\infty$. By min--max, $\abs{\eta_{N,k}-\eta_k}\leq\norm{\Rr_N-\Rr}_{L^2(\mu)\to L^2(\mu)}\to0$, so $\lambda_{N,k}\to\lambda_k$ for every $k\geq1$.

At a spectral gap $\lambda_k<\lambda_{k+1}$, we have $\eta_{k+1}<\eta_k$. Set $\gamma:=(\eta_k-\eta_{k+1})/3>0$ and choose $\chi\in C^0([0,1])$ with $\chi\equiv 1$ on $[\eta_k-\gamma,1]$ and $\chi\equiv 0$ on $[0,\eta_{k+1}+\gamma]$. For all large $N$, $\abs{\eta_{N,j}-\eta_j}<\gamma$ for $j\in\{k,k+1\}$, so the top $k$ eigenvalues of $\Rr_N$ lie in $[\eta_k-\gamma,1]$ and all remaining eigenvalues lie in $[0,\eta_{k+1}+\gamma]$. Hence $\chi(\Rr_N)=\Pi_{N,k}$ and $\chi(\Rr)=\Pi_k$. Approximating $\chi$ uniformly by polynomials on $[0,1]$ and using $\norm{\Rr_N-\Rr}_{L^2(\mu)\to L^2(\mu)}\to0$ gives $\norm{\Pi_{N,k}-\Pi_k}_{L^2(\mu)\to L^2(\mu)}=\norm{\chi(\Rr_N)-\chi(\Rr)}_{L^2(\mu)\to L^2(\mu)}\to0$.
\end{proof}

\begin{rmk}[Modularity and indexing]\label{rmk:framework-modularity}
The proof shows that the spectral conclusions of \Cref{prop:convergence}, namely closedness of $\Qq$, self-adjointness and compact resolvent of $\Ll$, operator-norm resolvent convergence, and convergence of eigenvalues and spectral projections, rely only on \ref{prop:convergence:ii}--\ref{prop:convergence:iv}.
Neither invariance under constants nor the Poincaré inequality \ref{prop:convergence:i} enters the shifted-resolvent minimisation of Step~4, which uses only the added $L^2(\mu)$ norm to bound $\norm{\b{v}_N}_N$.
Those two hypotheses enter only in Steps~2--3 for the mean-zero forced problem.

Moreover, the entire argument applies verbatim along any sequence of discrete spaces $\R^{n_k}$ indexed by $k\to\infty$, without requiring $n_k=k$.
We can therefore invoke \Cref{prop:convergence} directly along subsequences of resolutions, as in Step~1 of the proof of \Cref{thm:derivatives}, or along meshes with arbitrary cell counts, as in \Cref{rmk:review-quadrature}.
\end{rmk}

\subsection{The periodic Laplacian}\label{app:torus}

We illustrate the four estimates on the periodic Laplacian. Let $\T=[0,1)$ with periodic boundary conditions and Lebesgue measure, and divide it into the intervals $L^i=[(i-1)h,ih)$, where $h=1/N$ and indices are taken modulo $N$. All cell masses equal $h$. The discrete form and its limit are
\begin{align*} Q_N(\b{u})&=h\sum_{i=1}^N\qty(\frac{u^{i+1}-u^i}{h})^2, & \Qq(u)&=\int_\T\abs{u'}^2\d x\quad\text{for } u\in H^1(\T), \end{align*}
with $\Qq(u)=+\infty$ outside $H^1(\T)$. Both forms are invariant under addition of constants.

\emph{(i) Poincaré inequality.} The discrete operator $A_N$ acts by $(A_N\b{u})^i=(2u^i-u^{i-1}-u^{i+1})/h^2$ for $N\geq3$. The discrete Fourier modes give eigenvalues $4h^{-2}\sin^2(\pi k/N)$ for $0\leq k<N$. The smallest positive one is $4N^2\sin^2(\pi/N)\geq16$, which gives the uniform Poincaré inequality on the zero-mean subspace.

\emph{(ii) Compactness.} Write $I_N^{\mathrm{lin}}\b{u}$ for the periodic piecewise-linear interpolant with value $u^i$ at the left endpoint of $L^i$. Integration on the cells gives
\begin{align}\label{eq:torus-interpolant} \norm{(I_N^{\mathrm{lin}}\b{u})'}_{L^2(\T)}^2&=Q_N(\b{u}), & \norm{I_N^{\mathrm{lin}}\b{u}-I_N\b{u}}_{L^2(\T)}^2&=\frac{h^2}{3}Q_N(\b{u}). \end{align}
If a sequence $(\b{u}_N)$ has cell functions $u_N=I_N\b{u}_N$ bounded in $L^2(\T)$ and energies $Q_N(\b{u}_N)$ bounded, then the interpolants $I_N^{\mathrm{lin}}\b{u}_N$ are bounded in $H^1(\T)$ and differ from $u_N$ by a term tending to zero in $L^2(\T)$.
Rellich compactness on $(0,1)$ \cite[Theorem~9.16]{Brezis:2011} therefore gives compactness of $(u_N)$.

\emph{(iii) Lower bound.} If $u_N\to u$ in $L^2(\T)$ and $\liminf_N Q_N(\b{u}_N)<\infty$, pass to a subsequence attaining this lower limit.
The interpolants converge weakly in $H^1(\T)$ along a further subsequence to $u$, and weak lower semicontinuity in \eqref{eq:torus-interpolant} gives $\Qq(u)\leq\liminf_N Q_N(\b{u}_N)$.

\emph{(iv) Recovery.} For $u\in H^1(\T)$, take $s_N^i=u((i-1)h)$ using its continuous periodic representative. The cell functions converge uniformly to $u$. The derivative of the interpolant is the average of $u'$ on each cell, so it converges to $u'$ in $L^2(\T)$ because cell averaging is an $L^2(\T)$-contraction and continuous functions are dense in $L^2(\T)$. Thus \eqref{eq:torus-interpolant} gives energy convergence.

\Cref{prop:convergence} now applies. If the data vectors have zero mass mean and their cell functions converge weakly to $b$ in $L^2(\T)$, the reconstructed zero-mean solutions converge strongly in $L^2(\T)$ to the zero-mean periodic solution of $-u''=b$. The graph proof faces two additional tasks: establishing compactness directly on the cell functions and finding the sampling points that give the coefficient $H^{-1}$, as illustrated by \Cref{ex:centroids}.

%% file: appendices/liftedHessians.tex
\section{Tools for discontinuous transport maps}\label{app:interface}

A point of $\Sigma\smallsetminus\Jj$ has a segment of subgradients.
\Cref{sec:jump-structure} identifies its endpoints and direction. 
In \Cref{sec:lifted-hessian} this segment accounts for the surface part of the lifted Hessian, and \Cref{sec:approximation-tear} justifies the interpolation used in the recovery sequence. 
As in \Cref{sec:laguerre-jumps}, the results about tears assume $d\geq2$.
Throughout this appendix, whenever $\varphi$ is strongly convex we write $G:=\nabla\varphi^*$.

\subsection{Proof of \Cref{lem:jump-structure}}\label{sec:jump-structure}

\begin{proof}[Proof of \crefpart{lem:jump-structure}{lem:jump-structure:a}]
    By \ref{hyp:J} and \Cref{sec:vertices}, $\varphi$ is $\lambda$-strongly convex and $G(\b{y})$ is the unique maximiser of $\b{x}\mapsto\b{x}\cdot\b{y}-\varphi(\b{x})$ on $\X$.
    For $\b{x}\in\inter\X$, both $\b{y}\in\partial\varphi(\b{x})$ and $G(\b{y})=\b{x}$ say that $\b{x}$ is such a maximiser, so
    \begin{equation}\label{eq:subgradient-inverse}
        \b{y}\in\partial\varphi(\b{x})
        \quad\Longleftrightarrow\quad
        G(\b{y})=\b{x},
        \qquad
        \b{x}\in\inter\X,\ \b{y}\in\R^d.
    \end{equation}
    The bound \eqref{eq:cocoercive} makes $G$ $\lambda^{-1}$-Lipschitz on $\R^d$.
    For $\b{y},\b{y}'\in Y_i$,
    \begin{align*}
        \Lambda^{-1}\abs{\b{y}-\b{y}'}^2
        &\leq\qty(G(\b{y})-G(\b{y}'))\cdot(\b{y}-\b{y}')
        &&\text{[by \eqref{eq:piecewise-monotone}]}\\
        &\leq\abs{G(\b{y})-G(\b{y}')}\abs{\b{y}-\b{y}'}.
        &&\text{[Cauchy--Schwarz]}
    \end{align*}
    Dividing by $\abs{\b{y}-\b{y}'}$ when $\b{y}\neq\b{y}'$ gives
    \begin{equation}\label{eq:bilipschitz-Y}
        \Lambda^{-1}\abs{\b{y}-\b{y}'}\leq\abs{G(\b{y})-G(\b{y}')}\leq\lambda^{-1}\abs{\b{y}-\b{y}'},
        \qquad
        \b{y},\b{y}'\in Y_i.
    \end{equation}
    So $G$ is a homeomorphism from $Y_i$ onto its image.
    By invariance of domain \cite[Theorem~2B.3]{Hatcher:2002}, $\X_i=G(\inter Y_i)$ is open in $\R^d$ and therefore lies in $\inter\X$.
    The set $Y_i$ is compact and is the closure of $\inter Y_i$.
    So $G(Y_i)$ is compact, contains $\X_i$ and lies in its closure, and $G(Y_i)=\bar{\X}_i$.
    By \eqref{eq:bilipschitz-Y}, $G$ is bi-Lipschitz from $Y_i$ onto $\bar{\X}_i$, and its inverse $\nabla\varphi_i:\bar{\X}_i\to Y_i$ is $\Lambda$-Lipschitz.
    
    Let $\b{y}\in\inter Y_i$ and $\b{x}=G(\b{y})\in\X_i$.
    Then $\b{y}\in\partial\varphi(\b{x})$ by \eqref{eq:subgradient-inverse}.
    Suppose that $\partial\varphi(\b{x})$ contains a point $\b{y}'\neq\b{y}$.
    The set $\partial\varphi(\b{x})$ is convex, and the points $\b{y}+s(\b{y}'-\b{y})$ with $s>0$ small lie in $Y_i$.
    By \eqref{eq:subgradient-inverse}, $G$ sends them to $\b{x}=G(\b{y})$, which contradicts injectivity on $Y_i$.
    Since $\partial\varphi(\b{x})=\{\b{y}\}$ is a singleton, $\varphi$ is differentiable at $\b{x}$ with $\nabla\varphi(\b{x})=\b{y}=\nabla\varphi_i(\b{x})$ \cite[Theorem~25.1]{Rockafellar:1970}.
    A point of $\X_i\cap\X_j$ with $i\neq j$ would have its only subgradient in $Y_i\cap Y_j=\emptyset$, so the sets $\X_i$ are pairwise disjoint.
    Finally, $\nabla\varphi=\nabla\varphi_i$ is $\Lambda$-Lipschitz on $\X_i$.
    So its distributional derivative is its pointwise derivative $H$ \cite[Theorem~4.5]{Evans:2015}, and $H\leq\Lambda I$ almost everywhere on $\X_i$.
    The lower bound $\lambda I\leq D^2\varphi$ is part of \ref{hyp:J}.
\end{proof}

\begin{proof}[Proof of \crefpart{lem:jump-structure}{lem:jump-structure:b} and \ref{lem:jump-structure:c}]
    To see which closures $\bar{\X}_\ell$ contain a point, extend the potential by the supporting planes whose slopes lie in the target,
    \begin{equation}\label{eq:convex-extension}
        \Phi(\b{x})=\max_{\b{y}\in\supp\nu}\qty(\b{x}\cdot\b{y}-\varphi^*(\b{y})),
        \qquad
        \b{x}\in\R^d.
    \end{equation}
    The maximum is attained because $\varphi^*$ is continuous and $\supp\nu$ is compact.
    So $\Phi:\R^d\to\R$ is convex, and it is Lipschitz since its slopes lie in the bounded set $\supp\nu$.
    For $\b{x}\in\X$, the definition of $\varphi^*$ gives $\b{x}\cdot\b{y}-\varphi^*(\b{y})\leq\varphi(\b{x})$, so $\Phi\leq\varphi$ on $\X$.
    At a differentiability point $\b{x}\in\inter\X$, the slope $\b{y}=\nabla\varphi(\b{x})$ lies in $\supp\nu$ by the start of \Cref{sec:laguerre-jumps}, and $G(\b{y})=\b{x}$, so $\b{x}\cdot\b{y}-\varphi^*(\b{y})=\varphi(\b{x})$.
    These points are dense in $\X$, and both functions are continuous on $\X$, so $\Phi=\varphi$ on $\X$.
    
    Let $\b{x}\in\X$ and $\b{y}\in\supp\nu$.
    The slope $\b{y}$ attains the maximum in \eqref{eq:convex-extension} exactly when $\varphi^*(\b{y})=\b{x}\cdot\b{y}-\varphi(\b{x})$.
    This says that $\b{x}$ maximises $\b{x}'\mapsto\b{x}'\cdot\b{y}-\varphi(\b{x}')$ on $\X$, that is $G(\b{y})=\b{x}$.
    By \ref{lem:jump-structure:a}, the slopes $\b{y}\in Y_\ell$ with $G(\b{y})=\b{x}$ form the set $\{\nabla\varphi_\ell(\b{x})\}$ if $\b{x}\in\bar{\X}_\ell$, and the empty set otherwise.
    The maximum is attained, so every $\b{x}\in\X$ lies in some $\bar{\X}_\ell$, and $\X=\bigcup_\ell\bar{\X}_\ell$.

    Since $\Phi$ is convex and finite on $\R^d$, $\partial\Phi(\b{x})$ is the closed convex hull of limits of $\nabla\Phi(\b{x}_n)$ along differentiability points $\b{x}_n\to\b{x}$ \cite[Theorem~25.6]{Rockafellar:1970}.
    Every slope $\b{y}\in\supp\nu$ attaining the maximum in \eqref{eq:convex-extension} at $\b{x}$ lies in $\partial\Phi(\b{x})$, because $\Phi(\b{x}')\geq\b{x}'\cdot\b{y}-\varphi^*(\b{y})=\Phi(\b{x})+(\b{x}'-\b{x})\cdot\b{y}$ for all $\b{x}'\in\R^d$.
    At a differentiability point $\b{x}_n$, any attaining slope therefore equals $\nabla\Phi(\b{x}_n)$ \cite[Theorem~25.1]{Rockafellar:1970}, and by continuity of $\Phi$ and $\varphi^*$ on the closed set $\supp\nu$, every limit of $\nabla\Phi(\b{x}_n)$ attains the maximum at $\b{x}$.
    Since the attaining slopes at $\b{x}$ form a finite set, whose convex hull is closed, $\partial\Phi(\b{x})$ equals their convex hull:
    \begin{equation}\label{eq:extension-subgradient}
        \partial\Phi(\b{x})=\operatorname{conv}\set{\nabla\varphi_\ell(\b{x}):\b{x}\in\bar{\X}_\ell},
        \qquad
        \b{x}\in\X.
    \end{equation}
    At $\b{x}\in\inter\X$, $\Phi=\varphi$ near $\b{x}$, so this set is $\partial\varphi(\b{x})$.
    Its extreme points lie among the finitely many displayed slopes, hence in $\bigcup_\ell Y_\ell$.
    By \eqref{eq:subgradient-inverse}, its intersection with $Y_\ell$ is $\{\nabla\varphi_\ell(\b{x})\}$ if $\b{x}\in\bar{\X}_\ell$, and empty otherwise.
    
    Because the displayed slopes lie in pairwise disjoint sets $Y_\ell$, they are distinct.
    Hence $\varphi$ is differentiable at $\b{x}\in\inter\X$ exactly when a single closure $\bar{\X}_\ell$ contains $\b{x}$ \cite[Theorem~25.1]{Rockafellar:1970}.
    Every point of $\X_\ell$ is such a point, by \ref{lem:jump-structure:a}.
    Conversely, let $\b{x}\in\inter\X$ lie in $\bar{\X}_\ell$ and in no other closure.
    The other closures are closed, so some ball $B\subset\inter\X$ about $\b{x}$ is disjoint from them, and $B\subset\bar{\X}_\ell$ since the closures cover $\X$.
    The map $\nabla\varphi_\ell$ is bi-Lipschitz on $B$ by \ref{lem:jump-structure:a}, so $\nabla\varphi_\ell(B)$ is an open subset of $\R^d$ contained in $Y_\ell$ by invariance of domain.
    Hence $\nabla\varphi_\ell(\b{x})\in\inter Y_\ell$, and $\b{x}=G(\nabla\varphi_\ell(\b{x}))\in\X_\ell$.
    So $\Sigma$ is the set of points of $\inter\X$ where $\varphi$ is not differentiable, which has zero volume \cite[Theorem~25.5]{Rockafellar:1970}.
    A point of $\inter\X$ lies in $\Sigma$ exactly when it lies in two or more closures.
    The set $\Sigma$ is relatively closed in $\inter\X$ because the sets $\X_\ell$ are open.
    
    For \eqref{eq:two-closures}, let $i\neq j$ and $\b{x}\in\bar{\X}_i\cap\bar{\X}_j$.
    Take $\b{x}_n\in\X_i$ and $\b{x}'_n\in\X_j$ converging to $\b{x}$.
    The segment $[\b{x}_n,\b{x}'_n]$ is a connected subset of $\inter\X$, and $\inter\X\smallsetminus\Sigma$ is the union of the pairwise disjoint open sets $\X_\ell$.
    So the segment contains a point of $\Sigma$, and this point tends to $\b{x}$ as $n\to\infty$.
    Hence $\b{x}\in\bar\Sigma$, which proves \ref{lem:jump-structure:b}.
    
    For \ref{lem:jump-structure:c} we may assume $k\geq3$, since otherwise no point lies in three closures.
    By \ref{hyp:J}, three points taken from three distinct sets $Y_i$, $Y_j$ and $Y_\ell$ are never collinear, so the triangle they span has positive area.
    This area is continuous on the compact set $Y_i\times Y_j\times Y_\ell$, and there are finitely many triples of indices.
    So there is $a>0$ such that every such triangle has area at least $a$.
    Let $\b{x}\in\X$ lie in three closures $\bar{\X}_i$, $\bar{\X}_j$ and $\bar{\X}_\ell$.
    By \eqref{eq:extension-subgradient}, the convex set $\partial\Phi(\b{x})$ contains the triangle with vertices $\nabla\varphi_i(\b{x})$, $\nabla\varphi_j(\b{x})$ and $\nabla\varphi_\ell(\b{x})$.
    So $\dim\partial\Phi(\b{x})\geq2$ and $\H^2(\partial\Phi(\b{x}))\geq a$.

    Alberti, Ambrosio and Cannarsa \cite[Theorem~4.1, (4.1)--(4.2)]{Alberti:1992} show the following.
    Let $u$ be convex and Lipschitz on a bounded convex open set $U\subset\R^d$, and let $1\leq m\leq d$.
    Then the points of $U$ where $\dim\partial u\geq m$ form a set of $\sigma$-finite $\H^{d-m}$-measure, and
    \[
        \int_{\set{\b{x}\in U:\,\dim\partial u(\b{x})\geq m}}\H^m\qty(\partial u(\b{x}))\d\H^{d-m}(\b{x})<\infty.
    \]
    We apply this to $u=\Phi$, which is convex and Lipschitz on $\R^d$, with $m=2$ and $U$ an open ball containing $\X$.
    The points of $\X$ in three or more closures form a closed subset of the domain of integration, on which the integrand is at least $a$.
    So this set has finite $\H^{d-2}$-measure, which proves \ref{lem:jump-structure:c}.
\end{proof}

\begin{proof}[Proof of \crefpart{lem:jump-structure}{lem:jump-structure:d}]
    Let $\b{x}_0\in\X$ lie in exactly two closures $\bar{\X}_i$ and $\bar{\X}_j$, with $i<j$, and put $\delta=\dist(Y_i,Y_j)>0$.
    Some open ball $B$ about $\b{x}_0$ is disjoint from the other closures.
    On $\bar{\X}_i\cap\bar{\X}_j$ let
    \[
        \vu{n}=\frac{\nabla\varphi_j-\nabla\varphi_i}{\abs{\nabla\varphi_j-\nabla\varphi_i}}.
    \]
    The numerator is $2\Lambda$-Lipschitz by \ref{lem:jump-structure:a}, and its norm is at least $\delta$, so $\vu{n}$ is $4\Lambda/\delta$-Lipschitz.
    If $\b{x}_0\in\Sigma$ and $B\subset\inter\X$, then \eqref{eq:extension-subgradient} gives
    \begin{equation}\label{eq:segment-local}
        \partial\varphi(\b{x})=[\nabla\varphi_i(\b{x}),\nabla\varphi_j(\b{x})],
        \qquad
        \b{x}\in\Sigma\cap B.
    \end{equation}
    
    The next estimate holds at every $\b{x}\in\bar{\X}_i\cap\bar{\X}_j$, including on $\partial\X$ or at junctions, where we use it in \ref{lem:jump-structure:e}.
    Let $\b{x}\in\bar{\X}_i\cap\bar{\X}_j$ and $\b{x}'\in\bar{\X}_i$.
    By \eqref{eq:extension-subgradient}, $\nabla\varphi_j(\b{x})\in\partial\Phi(\b{x})$ and $\nabla\varphi_i(\b{x}')\in\partial\Phi(\b{x}')$.
    So
    \begin{align*}
        \abs{\nabla\varphi_j(\b{x})-\nabla\varphi_i(\b{x})}\,\vu{n}(\b{x})\cdot(\b{x}'-\b{x})
        &=\qty(\nabla\varphi_j(\b{x})-\nabla\varphi_i(\b{x}))\cdot(\b{x}'-\b{x})
        &&\text{[definition of $\vu{n}$]}\\
        &\leq\qty(\nabla\varphi_i(\b{x}')-\nabla\varphi_i(\b{x}))\cdot(\b{x}'-\b{x})
        &&\text{[monotonicity of $\partial\Phi$]}\\
        &\leq\Lambda\abs{\b{x}'-\b{x}}^2.
        &&\text{[$\nabla\varphi_i$ is $\Lambda$-Lipschitz]}
    \end{align*}
    Dividing by the jump length, which is at least $\delta$, and exchanging $i$ and $j$ gives
    \begin{equation}\label{eq:quadratic-sides}
    \begin{aligned}
        \vu{n}(\b{x})\cdot(\b{x}'-\b{x})&\leq\frac\Lambda\delta\abs{\b{x}'-\b{x}}^2, &&\b{x}'\in\bar{\X}_i,\\
        \vu{n}(\b{x})\cdot(\b{x}'-\b{x})&\geq-\frac\Lambda\delta\abs{\b{x}'-\b{x}}^2, &&\b{x}'\in\bar{\X}_j.
    \end{aligned}
    \end{equation}
    A point $\b{x}'\in\bar{\X}_i\cap\bar{\X}_j$ satisfies both lines, so
    \begin{equation}\label{eq:quadratic-tangency}
        \abs{\vu{n}(\b{x})\cdot(\b{x}'-\b{x})}\leq\frac\Lambda\delta\abs{\b{x}'-\b{x}}^2,
        \qquad
        \b{x},\b{x}'\in\bar{\X}_i\cap\bar{\X}_j.
    \end{equation}
    
    Now let $\b{x}_0\in\Sigma\smallsetminus\Jj$, which lies in exactly two closures by \ref{lem:jump-structure:b}.
    Shrink $B$ so that $B\subset\inter\X$ and its radius is at most $\delta/(16\Lambda)$, and put $\vu{n}_0=\vu{n}(\b{x}_0)$.
    By \ref{lem:jump-structure:b}, $B\subset\X_i\cup\X_j\cup\Sigma$ and $\Sigma\cap B\subset\bar{\X}_i\cap\bar{\X}_j$.
    For $\b{x},\b{x}'\in\Sigma\cap B$,
    \begin{align*}
        \abs{\vu{n}_0\cdot(\b{x}'-\b{x})}
        &\leq\abs{\vu{n}(\b{x})\cdot(\b{x}'-\b{x})}+\abs{\vu{n}(\b{x})-\vu{n}_0}\abs{\b{x}'-\b{x}}
        &&\text{[triangle inequality, Cauchy--Schwarz]}\\
        &\leq\frac\Lambda\delta\abs{\b{x}'-\b{x}}^2+\frac{4\Lambda}{\delta}\abs{\b{x}-\b{x}_0}\abs{\b{x}'-\b{x}}
        &&\text{[by \eqref{eq:quadratic-tangency}, $\vu{n}$ is $4\Lambda/\delta$-Lipschitz]}\\
        &\leq\tfrac12\abs{\b{x}'-\b{x}}.
        &&\text{[radius of $B$ at most $\delta/(16\Lambda)$]}
    \end{align*}
    Let $P$ be the orthogonal projection onto $\vu{n}_0^\perp$.
    Since $\abs{\b{x}'-\b{x}}^2=\abs{P(\b{x}'-\b{x})}^2+\qty(\vu{n}_0\cdot(\b{x}'-\b{x}))^2$, this gives $\abs{\b{x}'-\b{x}}\leq\frac{2}{\sqrt3}\abs{P(\b{x}'-\b{x})}$.
    So $P$ is injective on $\Sigma\cap B$.
    
    Let $0<s<\delta/\Lambda$ with $\b{x}_0+s\vu{n}_0\in B$.
    By the first line of \eqref{eq:quadratic-sides} with $\b{x}=\b{x}_0$, the point $\b{x}_0+s\vu{n}_0$ is not in $\bar{\X}_i$, so it is not in $\Sigma\cap B$ either, and it lies in $\X_j$.
    Likewise $\b{x}_0-s\vu{n}_0\in\X_i$.
    Fix such an $s_0$ with $\sqrt2\,s_0$ less than the radius of $B$.
    The sets $\X_\ell$ are open, so there is an open disc $D$ about $\b{x}_0$ in $\b{x}_0+\vu{n}_0^\perp$, of radius at most $s_0$, with $\b{\xi}-s_0\vu{n}_0\in\X_i$ and $\b{\xi}+s_0\vu{n}_0\in\X_j$ for every $\b{\xi}\in D$.
    Consider the cylinder
    \[
        C=\set{\b{\xi}+s\vu{n}_0:\b{\xi}\in D,\ \abs{s}<s_0}\subset B.
    \]
    For each $\b{\xi}\in D$, the segment $\set{\b{\xi}+s\vu{n}_0:\abs{s}\leq s_0}$ is connected, lies in $\X_i\cup\X_j\cup\Sigma$, and has one endpoint in each of the disjoint open sets $\X_i$ and $\X_j$.
    So it contains a point of $\Sigma$, and only one since $P$ is injective on $\Sigma\cap B$.
    Write this point as $\b{\xi}+h(\b{\xi})\vu{n}_0$, so that $\Sigma\cap C$ is the graph of $h:D\to(-s_0,s_0)$.

    By the bound on $P$, $h$ is $\frac{1}{\sqrt3}$-Lipschitz, and $h(\b{x}_0)=0$, so $\abs{h}\leq s_0/\sqrt3$ on $D$.
    For $\b{\xi}\in D$, the points $\b{\xi}+s\vu{n}_0$ with $-s_0\leq s<h(\b{\xi})$ form a connected subset of $\X_i\cup\X_j$ that contains $\b{\xi}-s_0\vu{n}_0\in\X_i$, so they lie in $\X_i$.
    Likewise the points with $h(\b{\xi})<s\leq s_0$ lie in $\X_j$.
    So the part $C^-$ of $C$ below the graph lies in $\X_i$, and the part $C^+$ above it lies in $\X_j$.
    Since $h$ is Lipschitz and $\abs{h}<s_0$, both parts are bounded Lipschitz domains.
    
    For graph points $\b{x}=\b{\xi}+h(\b{\xi})\vu{n}_0$ and $\b{x}'=\b{\xi}'+h(\b{\xi}')\vu{n}_0$, we have $\b{x}'-\b{x}=(\b{\xi}'-\b{\xi})+\qty(h(\b{\xi}')-h(\b{\xi}))\vu{n}_0$, so
    \begin{align*}
        \abs{P\vu{n}(\b{x})\cdot(\b{\xi}'-\b{\xi})+\qty(\vu{n}(\b{x})\cdot\vu{n}_0)\qty(h(\b{\xi}')-h(\b{\xi}))}
        &=\abs{\vu{n}(\b{x})\cdot(\b{x}'-\b{x})}\\
        &\leq\frac\Lambda\delta\abs{\b{x}'-\b{x}}^2
        &&\text{[by \eqref{eq:quadratic-tangency}]}\\
        &\leq\frac{4\Lambda}{3\delta}\abs{\b{\xi}'-\b{\xi}}^2.
        &&\text{[bound on $P$]}
    \end{align*}
    On $B$, $\abs{\vu{n}(\b{x})-\vu{n}_0}\leq\frac14$, so $\vu{n}(\b{x})\cdot\vu{n}_0\geq\frac34$.
    Dividing the previous inequality by $\vu{n}(\b{x})\cdot\vu{n}_0$ shows that $h$ is differentiable, with
    \[
        \nabla h(\b{\xi})=-\frac{P\vu{n}(\b{x})}{\vu{n}(\b{x})\cdot\vu{n}_0},
        \qquad
        \b{x}=\b{\xi}+h(\b{\xi})\vu{n}_0.
    \]
    The right-hand side is Lipschitz in $\b{\xi}$, so $h\in C^{1,1}(D)$.
    The upward normal of the graph is parallel to $\vu{n}_0-\nabla h(\b{\xi})=\vu{n}(\b{x})/\qty(\vu{n}(\b{x})\cdot\vu{n}_0)$.
    So the unit normal of $\Sigma$ pointing into $C^+\subset\X_j$ is $\vu{n}$.
    
    The one-sided traces of $\nabla\varphi$ on $\Sigma\cap C$ are $\nabla\varphi^-=\nabla\varphi_i$ and $\nabla\varphi^+=\nabla\varphi_j$, which are continuous on $\bar{\X}_i$ and $\bar{\X}_j$ by \ref{lem:jump-structure:a}.
    So $[\nabla\varphi]=\abs{[\nabla\varphi]}\vu{n}$ with $\abs{[\nabla\varphi]}\geq\delta\geq\min_{\ell\neq m}\dist(Y_\ell,Y_m)$, which is \eqref{eq:jump-normal}.
    With \eqref{eq:segment-local}, this gives \eqref{eq:jump-segment}.
    
    For $\b{\psi}\in C_c^\infty(C;\R^{d\times d})$, the divergence theorem on $C^-$ and on $C^+$, whose outward normals on $\Sigma$ are $\vu{n}$ and $-\vu{n}$, gives
    \[
        \int\b{\psi}\contr\d D^2\varphi=\int_C\b{\psi}\contr H\d\b{x}+\int_{\Sigma\cap C}\b{\psi}\contr[\nabla\varphi]\otimes\vu{n}\d\H^{d-1}.
    \]
    Since $[\nabla\varphi]\otimes\vu{n}=\abs{[\nabla\varphi]}\vu{n}\otimes\vu{n}$, \eqref{eq:hessian-jump} holds on $C$.
    On each $\X_\ell$, $D^2\varphi=H\d\b{x}$ by \ref{lem:jump-structure:a}.
    The sets $\X_\ell$ and these cylinders cover $\inter\X\smallsetminus\Jj$, so \eqref{eq:hessian-jump} holds there.
    By \ref{lem:jump-structure:c}, $\Jj$ has zero $\H^{d-1}$-measure.
    The derivative of the locally BV field $\nabla\varphi$ gives zero mass to $\H^{d-1}$-null sets \cite[Lemma~3.76]{Ambrosio:2000}, and so does the right-hand side of \eqref{eq:hessian-jump}.
    So \eqref{eq:hessian-jump} holds on $\inter\X$.
\end{proof}

\begin{proof}[Proof of \crefpart{lem:jump-structure}{lem:jump-structure:e}]
    Each point $\b{x}\in\partial\Sigma$ is a limit of points of $\Sigma$. Each approximating point lies in at least two of the closed sets $\bar{\X}_\ell$, and there are only finitely many pairs, so by closedness $\b{x}\in\bar{\X}_i\cap\bar{\X}_j$ for some $i<j$.
    Put $\b{y}_-=\nabla\varphi_i(\b{x})$ and $\b{y}_+=\nabla\varphi_j(\b{x})$, and let $\vu{n}=(\b{y}_+-\b{y}_-)/\abs{\b{y}_+-\b{y}_-}$.
    
    We first show that $\vu{n}$ cannot be parallel to any unit outward normal of a supporting hyperplane to $\X$ at $\b{x}$. If $\vu{n}$ were such a normal, $\X$ would lie in the half-space $\vu{n}\cdot(\b{x}'-\b{x})\leq0$. By \eqref{eq:quadratic-sides}, every $\b{x}'\in\X_j\cap B_r(\b{x})$ also satisfies $\vu{n}\cdot(\b{x}'-\b{x})\geq-\Lambda r^2/\dist(Y_i,Y_j)$. For small $r>0$, this confines $\X_j\cap B_r(\b{x})$ to a slab of thickness $O(r^2)$ inside $B_r(\b{x})$, of volume $O(r^{d+1})$.
    
    Yet $\b{y}_+\in\partial Y_j$, since $G$ sends $\inter Y_j$ into $\inter\X$. The interior cone of the Lipschitz domain $\inter Y_j$ at $\b{y}_+$ gives $\abs{\inter Y_j\cap B_s(\b{y}_+)}\geq c s^d$ for some $c>0$ and all small $s$. By \ref{lem:jump-structure:a} and \eqref{eq:bilipschitz-Y}, $G$ maps this set into $\X_j\cap B_{s/\lambda}(\b{x})$ and its inverse is $\Lambda$-Lipschitz. The image therefore has volume at least $c s^d/\Lambda^d$, contradicting the slab bound with $r=s/\lambda$. Exchanging $i$ and $j$ rules out $-\vu{n}$ as an outward normal.
    
    With the convex Lipschitz extension $\Phi$ from \eqref{eq:convex-extension}, the function $\Phi+\dist(\cdot,\X)$ is convex and Lipschitz on $\R^d$ because $\X$ is convex. By the supporting hyperplane theorem, $\X$ has a unit outward normal $\b{\eta}$ at $\b{x}$, so $\dist(\b{x}',\X)\geq\max\{0,\b{\eta}\cdot(\b{x}'-\b{x})\}$ for all $\b{x}'\in\R^d$ and hence $[\b{0},\b{\eta}]\subset\partial\dist(\cdot,\X)(\b{x})$. Adding this subgradient inequality to $[\b{y}_-,\b{y}_+]\subset\partial\Phi(\b{x})$ from \eqref{eq:extension-subgradient} yields
    \[
        [\b{y}_-,\b{y}_+]+[\b{0},\b{\eta}]\subset\partial\qty(\Phi+\dist(\cdot,\X))(\b{x}).
    \]
    Since $\b{\eta}$ is not parallel to $\vu{n}$, this Minkowski sum is a parallelogram of positive area, so $\dim\partial\qty(\Phi+\dist(\cdot,\X))(\b{x})\geq2$ for every $\b{x}\in\partial\Sigma$. Applying Alberti, Ambrosio and Cannarsa \cite[Theorem~4.1]{Alberti:1992}, as in the proof of \ref{lem:jump-structure:c}, on an open ball containing $\X$ shows that $\partial\Sigma$ has $\sigma$-finite $\H^{d-2}$-measure.
\end{proof}

\subsection{Lifted Hessian measures}\label{sec:lifted-hessian}

Across a tear, the segment between neighbouring seeds need not shrink, even though their cells do.
The proof of \Cref{lem:jump-recovery} integrates along these segments.
The lifted Hessian below records both a source point and a subgradient of the potential at that point.

Let $f:\X\to\R$ be convex and continuous, extended by $+\infty$ outside $\X$.
Its \emph{proximal operator} $\prox_f:\R^d\to\X$ is defined by
\[
    \prox_f(\b{w}):=\argmin_{\b{x}\in\X}\qty{f(\b{x})+\tfrac12\abs{\b{x}-\b{w}}^2},
    \qquad
    \b{w}\in\R^d.
\]
By \cite[Sections~3.b, 5.b and~6.a]{Moreau:1965}, $\prox_f$ is the $1$-Lipschitz gradient of a convex function and satisfies
\begin{equation}\label{eq:resolvent-optimality}
    \b{x}=\prox_f(\b{w})
    \quad\iff\quad
    \b{w}-\b{x}\in\partial f(\b{x}),
    \qquad \b{w}\in\R^d,\ \b{x}\in\X.
\end{equation}
By Rademacher's theorem \cite[Section~3.1.2]{Evans:2015}, $D\prox_f$ exists almost everywhere and is symmetric with eigenvalues $\kappa_1,\dots,\kappa_d\in[0,1]$.

When $f$ is smooth on $\inter\X$, \eqref{eq:resolvent-optimality} shows that $\b{x}\mapsto\b{w}:=\b{x}+\nabla f(\b{x})$ is the inverse of $\prox_f$ on $\inter\X$, so $\b{x}=\prox_f(\b{w})$ and $\nabla f(\b{x})=\b{w}-\prox_f(\b{w})$.
Differentiating $\prox_f(\b{x}+\nabla f(\b{x}))=\b{x}$ yields
\[
    D\prox_f(\b{w})=\bigl(I+D^2f(\b{x})\bigr)^{-1},
    \qquad
    D^2f(\b{x})=\bigl(D\prox_f(\b{w})\bigr)^{-1}-I,
\]
with Jacobian $\d\b{x}=\det(D\prox_f(\b{w}))\d\b{w}$.
For any test matrix field $\b{\psi}\in C_c^0(\inter\X\times\R^d;\R^{d\times d})$, substituting $\b{x}=\prox_f(\b{w})$ gives
\begin{align*}
    \MoveEqLeft \int_{\inter\X}\b{\psi}\bigl(\b{x},\nabla f(\b{x})\bigr)\contr D^2f(\b{x})\d\b{x}\\
    &=\int_{\R^d}\b{\psi}\bigl(\prox_f(\b{w}),\b{w}-\prox_f(\b{w})\bigr)\contr\det\bigl(D\prox_f(\b{w})\bigr)\,D^2f\bigl(\prox_f(\b{w})\bigr)\d\b{w}\\
    &=\int_{\R^d}\b{\psi}\bigl(\prox_f(\b{w}),\b{w}-\prox_f(\b{w})\bigr)\contr\bigl(\adj(D\prox_f(\b{w}))-\det(D\prox_f(\b{w}))\,I\bigr)\d\b{w},
\end{align*}
using the identity $\det(B)(B^{-1}-I)=\adj(B)-\det(B)I$ applied to $D\prox_f(\b{w})$. Points $\b{w}$ with $\prox_f(\b{w})\in\partial\X$ contribute nothing because $\b{\psi}$ is compactly supported in $\inter\X\times\R^d$.
Unlike $D^2f$ itself, the matrix field
\[
    A_f:=\adj(D\prox_f)-\det(D\prox_f)\,I
\]
remains bounded, symmetric, and positive semidefinite almost everywhere for every convex continuous $f$, with eigenvalues $(1-\kappa_k)\prod_{\ell\neq k}\kappa_\ell\geq0$ ($1\leq k\leq d$).
We define the \emph{lifted Hessian} of $f$ as the non-negative matrix-valued Radon measure $\Gamma_f$ on $\inter\X\times\R^d$ given by
\begin{equation}\label{eq:lifted-hessian}
    \int\b{\psi}\contr\d\Gamma_f=\int_{\R^d}\b{\psi}\qty(\prox_f(\b{w}),\b{w}-\prox_f(\b{w}))\contr A_f(\b{w})\d\b{w},
    \qquad
    \b{\psi}\in C_c^0(\inter\X\times\R^d;\R^{d\times d}).
\end{equation}

\begin{lemma}[Lifted Hessians]\label{lem:lifted-hessian}
    Assume \ref{hyp:A1}.
    \begin{enumerate}[label=(\alph*), ref=(\alph*), beginpenalty=10000]
        \item\label{lem:lifted-hessian:a} On $\inter\X\times\R^d$,
        \[
            \Gamma_{\varphi_N}=\sum_{\qty{i,j}\in E}\vu{n}^{ij}\otimes\vu{n}^{ij}\,\H^{d-1}\restriction_{F^{ij}}\otimes\H^1\restriction_{[\b{z}^i,\b{z}^j]}.
        \]
        In particular its first marginal is $D^2\varphi_N$, given by \eqref{eq:discrete-hessian}.
        \item\label{lem:lifted-hessian:b} If convex continuous functions $f_N:\X\to\R$ converge uniformly on $\X$ to $f$, then $\Gamma_{f_N}\rightharpoonup^*\Gamma_f$ in the dual of $C_c^0(\inter\X\times\R^d;\R^{d\times d})$.
    \end{enumerate}
\end{lemma}

\begin{proof}
    For \ref{lem:lifted-hessian:a}, consider the relative interior $F$ inside $\inter\X$ of a face of the Laguerre tessellation. By the same maximum rule as in \eqref{eq:extension-subgradient}, the subdifferential on $F$ is the convex hull $P_F$ of the active slopes, and since the active affine functions agree on $F$, all differences of active slopes are orthogonal to $F$.

    By \eqref{eq:resolvent-optimality}, $\prox_{\varphi_N}^{-1}(F)=F+P_F$ with $\prox_{\varphi_N}(\b{x}+\b{y})=\b{x}$. Fixing any active slope $\b{y}_0\in P_F$, we have $\b{y}-\b{y}_0\perp F$, so on $F+P_F$ the proximal operator equals orthogonal projection onto the affine hull of $F$ applied to $\b{w}-\b{y}_0$. Pieces $F+P_F$ with $\dim F+\dim P_F<d$ lie in proper affine subspaces and have zero volume, while on full-dimensional pieces $D\prox_{\varphi_N}$ is almost everywhere the orthogonal projection onto the linear subspace parallel to $F$. On a cell interior this gives $D\prox_{\varphi_N}=I$ and $A_{\varphi_N}=0$, and on a face of codimension at least two, $D\prox_{\varphi_N}$ has rank at most $d-2$, so its determinant and all $(d-1)$-minors vanish. Only facets contribute.

    For a facet $F^{ij}$, the two active slopes give $P_F=[\b{z}^i,\b{z}^j]$ by \Cref{sec:hessian}. The segment $[\b{z}^i,\b{z}^j]$ is parallel to the facet normal $\vu{n}^{ij}$, so $D\prox_{\varphi_N}=I-\vu{n}^{ij}\otimes\vu{n}^{ij}$ and $A_{\varphi_N}=\vu{n}^{ij}\otimes\vu{n}^{ij}$. In the orthogonal coordinates $(\b{x},\b{y})\in F^{ij}\times[\b{z}^i,\b{z}^j]$, volume on $F^{ij}+[\b{z}^i,\b{z}^j]$ is $\H^{d-1}\restriction_{F^{ij}}\otimes\H^1\restriction_{[\b{z}^i,\b{z}^j]}$. Inserting this into \eqref{eq:lifted-hessian} gives \ref{lem:lifted-hessian:a}, and integrating in $\b{y}$ multiplies each facet term by $\abs{\b{z}^j-\b{z}^i}$, recovering \eqref{eq:discrete-hessian}.
    
    For \ref{lem:lifted-hessian:b}, write $\b{P}_N=\prox_{f_N}$ and $\b{P}=\prox_f$. At fixed $\b{w}$ the two minimised functions are $1$-strongly convex. Summing the quadratic-growth inequalities at their respective minimisers cancels the quadratic terms and gives
    \begin{align*} \abs{\b{P}_N-\b{P}}^2\leq(f_N-f)(\b{P})-(f_N-f)(\b{P}_N)\leq2\norm{f_N-f}_\infty. \end{align*}
    Since these proximal operators are $1$-Lipschitz, uniform convergence implies weak convergence $\b{P}_N\rightharpoonup\b{P}$ in $W^{1,2d}$ on every ball. By weak continuity of minors \cite[Theorem~8.20]{Dacorogna:2008}, weak $W^{1,p}$ convergence implies weak $L^{p/s}$ convergence of $s$-minors whenever $s<p$. Taking $p=2d$ and $s\in\{d-1,d\}$ for $d\geq2$ yields $A_{f_N}\rightharpoonup A_f$ weakly in $L^2$ on every ball. For $d=1$, $A_{f_N}=1-P_N'\rightharpoonup 1-P'=A_f$ follows directly from $P_N\rightharpoonup P$ in $W^{1,2}$.

    For any $\b{\psi}\in C_c^0(\inter\X\times\R^d;\R^{d\times d})$, extend the compositions $\b{w}\mapsto\b{\psi}(\b{P}_N(\b{w}),\b{w}-\b{P}_N(\b{w}))$ by zero where $\b{P}_N(\b{w})\in\partial\X$. Because $\b{w}=\b{x}+\b{y}$ for $(\b{x},\b{y})\in\supp\b{\psi}$, they vanish outside a common ball and converge uniformly to $\b{\psi}(\b{P}(\b{w}),\b{w}-\b{P}(\b{w}))$. Pairing with $A_{f_N}\rightharpoonup A_f$ proves \ref{lem:lifted-hessian:b}.
\end{proof}

\begin{lemma}[Lifted Hessian of $\varphi$]\label{lem:lifted-hessian-phi}
Assume \ref{hyp:A1} and let $\b{\psi}\in C_c^0(\inter\X\times\R^d;\R^{d\times d})$.
\begin{enumerate}[label=(\alph*), ref=(\alph*)]
\item\label{lem:lifted-hessian-phi:a} If $\varphi$ is strongly convex, then
\begin{align*} \int\b{\psi}\contr\d\Gamma_\varphi=\int_{\R^d}\b{\psi}\qty(\nabla\varphi^*(\b{y}),\b{y})\contr\adj\qty(D^2\varphi^*(\b{y}))\d\b{y}. \end{align*}
\item\label{lem:lifted-hessian-phi:b} If \ref{hyp:J} holds, then
\begin{align*} \int\b{\psi}\contr\d\Gamma_\varphi&=\int_{\inter\X\smallsetminus\Sigma}\b{\psi}\qty(\b{x},\nabla\varphi(\b{x}))\contr H(\b{x})\d\b{x}\\ &\quad+\int_\Sigma\int_0^1\abs{[\nabla\varphi](\b{x})}\,\b{\psi}\qty(\b{x},\b{\sigma}(\b{x},t))\contr\vu{n}(\b{x})\otimes\vu{n}(\b{x})\d t\d\H^{d-1}(\b{x}), \end{align*}
where $\b{\sigma}$ parametrises the segment between the two traces as in \eqref{eq:jump-segment}.
\end{enumerate}
\end{lemma}

\begin{proof}[Proof of \ref{lem:lifted-hessian-phi:a}]
    The definition \eqref{eq:lifted-hessian} uses the variable $\b{w}=\b{x}+\b{y}$. 
    Strong convexity lets us use the subgradient $\b{y}$ itself, since it determines $\b{x}=G(\b{y})$. 
    Indeed, let $\b{\Psi}:\R^d\to\R^d$, $\b{\Psi}(\b{y})=\b{y}+G(\b{y})$.
    The optimality relation \eqref{eq:resolvent-optimality} gives $\prox_\varphi\circ\b{\Psi}=G$ and $\b{\Psi}^{-1}(\b{w})=\b{w}-\prox_\varphi(\b{w})$.
    Both maps are Lipschitz by \eqref{eq:cocoercive} and the Lipschitz bound on $\prox_\varphi$.
    The set of $\b{y}$ such that $\prox_\varphi$ is not differentiable at $\b{\Psi}(\b{y})$ is the image of a null set under the Lipschitz map $\b{\Psi}^{-1}$, so it is null \cite[2.10.11]{Federer:1969}.
    
    Since $G$ is the Lipschitz gradient of a convex function, its derivative $M=DG(\b{y})=D^2\varphi^*(\b{y})$ exists almost everywhere and is symmetric and positive semidefinite. 
    Differentiating $\prox_\varphi\circ\b{\Psi}=G$ at almost every $\b{y}$ gives $D\prox_\varphi(\b{\Psi}(\b{y}))=M(I+M)^{-1}$.
    The Jacobian of $\b{\Psi}$ is $\det(I+M)$, so by the area formula \cite[Section~3.3]{Evans:2015} the matrix weight after changing variables is
    \[ 
        \det(I+M)\,A_\varphi(\b{\Psi}(\b{y}))=(I+M)\adj(M)-\det(M)I=\adj(M). 
    \]
    The last identity uses $M\adj(M)=\det(M)I$, valid also for singular $M$. 
    Substitution in \eqref{eq:lifted-hessian} proves \ref{lem:lifted-hessian-phi:a}.
\end{proof}

\begin{proof}[Proof of \ref{lem:lifted-hessian-phi:b}]
    Under \ref{hyp:J}, \crefpart{lem:lifted-hessian-phi}{lem:lifted-hessian-phi:a} applies, and we again write $M=DG(\b{y})=D^2\varphi^*(\b{y})$ where $G$ is differentiable.
    We extend $\b{\psi}$ by zero at the boundary, so only $\b{x}=G(\b{y})$ in $\inter\X$ contributes. 
    The fibre $G^{-1}(\b{x})$ is then $\partial\varphi(\b{x})$ by \eqref{eq:subgradient-inverse}. 
    We compute its contribution according to whether $\b{x}$ lies in some $\X_i$, in $\Sigma\smallsetminus\Jj$, or in $\Jj$.
    
    In $\X_i$ the fibre is the single point $\b{y}=\nabla\varphi(\b{x})$.
    This change of variables is bi-Lipschitz by \crefpart{lem:jump-structure}{lem:jump-structure:a}, with derivative $H$.
    The points $\b{x}\in\X_i$ such that $G$ is not differentiable at $\nabla\varphi(\b{x})$ form the image under $G$ of a null set, which is null \cite[2.10.11]{Federer:1969}.
    So the chain rule applied to $G(\nabla\varphi_i(\b{x}))=\b{x}$ gives $M=H^{-1}$ almost everywhere.
    Its Jacobian $\det H$ cancels the denominator in $\adj(H^{-1})=H/\det H$. 
    Summing over $i$ gives the volume integral in \ref{lem:lifted-hessian-phi:b}.
    
    On the tear the fibre has positive dimension. If $\b{y},\b{y}'\in\partial\varphi(\b{x})$, then $G$ is constant along the segment joining them. At every differentiability point $\b{y}$ of $G$ this gives
    \[
        M(\b{y}'-\b{y})=0,\qquad \b{y}'\in\partial\varphi(\b{x}). 
    \]
    At a junction $\b{x}\in\Jj$ the fibre contains three non-collinear slopes by \ref{hyp:J} and \crefpart{lem:jump-structure}{lem:jump-structure:b}. Their differences span at least two directions in the kernel of $M$. All minors of order $d-1$ then vanish, so $G^{-1}(\Jj)$ contributes nothing to \ref{lem:lifted-hessian-phi:a}.
    
    Write $\Sigma_0:=\Sigma\smallsetminus\Jj$. Here the fibre is a segment in the unit normal direction $\vu{n}=\vu{n}(\b{x})$. Since $M\vu{n}=0$ and $M$ is symmetric and positive semidefinite, its adjugate has the form
    \[
        \adj(M)=J_{d-1}G(\b{y})\,\vu{n}\otimes\vu{n}.
    \]
    Indeed, in an eigenbasis starting with $\vu{n}$ the only possibly non-zero cofactor is the product of the other $d-1$ eigenvalues. This product is the $(d-1)$-dimensional Jacobian $J_{d-1}G$, the factor by which $M$ scales area on $\vu{n}^\perp$.
    
    We integrate first along each segment and then over $\Sigma_0$, using the coarea formula for Lipschitz maps between rectifiable sets \cite[Theorem~3.2.22]{Federer:1969}.
    Let $W=G^{-1}(\Sigma_0)$.
    For the restriction $G\restriction_W$ of $G$ to $W$, viewed as a map into $\Sigma_0$, the formula says the following.
    If $W$ has finite Lebesgue measure, $\Sigma_0$ is $\H^{d-1}$-measurable and $(\H^{d-1},d-1)$-rectifiable, and $G\restriction_W$ is Lipschitz, then for every integrable $g:W\to\R$
    \[
        \int_Wg\,J_{d-1}G\d\b{y}=\int_{\Sigma_0}\int_{G^{-1}(\b{x})}g\d\H^1\d\H^{d-1}(\b{x}).
    \]
    Here $\Sigma_0$ is $(\H^{d-1},d-1)$-rectifiable when $\H^{d-1}(\Sigma_0)<\infty$ and $\H^{d-1}$-almost all of $\Sigma_0$ lies in a countable union of Lipschitz images of bounded subsets of $\R^{d-1}$ \cite[3.2.14]{Federer:1969}.
    Federer states it with the Jacobian of the approximate derivative of $G\restriction_W$ in place of $J_{d-1}G$, and we show below that the two agree almost everywhere on $W$.
    
    These assumptions hold.
    The set $\Sigma_0$ is Borel, so $W$ is Borel since $G$ is continuous.
    By \eqref{eq:subgradient-inverse}, $W$ is the union of the segments $\partial\varphi(\b{x})$ with $\b{x}\in\Sigma_0$, whose endpoints lie in $\supp\nu$, so $W$ is bounded.

    By \crefpart{lem:jump-structure}{lem:jump-structure:a} and \ref{lem:jump-structure:b}, a point of $\Sigma$ lies in some $\bar{\X}_i$ but in no $\X_\ell$.
    So it lies in $\bar{\X}_i\smallsetminus\X_i$, which is $G(\partial Y_i)$ because $G$ maps $Y_i$ bijectively onto $\bar{\X}_i$ and $\inter Y_i$ onto $\X_i$.
    Since $Y_i$ is the closure of a bounded Lipschitz domain, $\partial Y_i$ is covered by finitely many graphs, in suitable coordinates, of Lipschitz functions on bounded subsets of $\R^{d-1}$.
    Composing with the Lipschitz map $G$ shows that $\Sigma_0$ lies in finitely many Lipschitz images of bounded subsets of $\R^{d-1}$.
    So $\H^{d-1}(\Sigma_0)<\infty$, and $\Sigma_0$ is $(\H^{d-1},d-1)$-rectifiable.
    The map $G$ is Lipschitz on $\R^d$, hence on $W$.
    
    It remains to identify the weight and the fibres.
    At every $\b{y}\in W$ where $W$ has density one and $G$ is differentiable, the approximate derivative of $G\restriction_W$ is $M=DG(\b{y})$.
    By the Lebesgue density theorem and Rademacher's theorem this holds at almost every $\b{y}\in W$, so the Jacobian of the approximate derivative of $G\restriction_W$ equals $J_{d-1}G$ almost everywhere on $W$.
    For $\b{x}\in\Sigma_0$, $G^{-1}(\b{x})=\partial\varphi(\b{x})$ by \eqref{eq:subgradient-inverse}.
    With the bounded Borel function $g(\b{y})=\b{\psi}(G(\b{y}),\b{y})\contr\vu{n}(G(\b{y}))\otimes\vu{n}(G(\b{y}))$ and the form of $\adj(M)$ above, the formula gives
    \[ 
        \int_{G^{-1}(\Sigma_0)}\b{\psi}(G(\b{y}),\b{y})\contr\adj(M)\d\b{y}=\int_{\Sigma_0}\int_{\partial\varphi(\b{x})}\b{\psi}(\b{x},\b{y})\contr\vu{n}(\b{x})\otimes\vu{n}(\b{x})\d\H^1(\b{y})\d\H^{d-1}(\b{x}).
    \]
    The arclength element on $\b{y}=\b{\sigma}(\b{x},t)$ is $\abs{[\nabla\varphi](\b{x})}\d t$. This gives the surface integral in \ref{lem:lifted-hessian-phi:b}, since $\Jj$ has zero $\H^{d-1}$-measure by \crefpart{lem:jump-structure}{lem:jump-structure:c}.
\end{proof}

\subsection{Approximation near the tear}\label{sec:approximation-tear}

The recovery in \crefpart{lem:jump-recovery}{lem:jump-recovery:b} uses two facts. Finite-energy functions can be approximated by functions that are Lipschitz on each $\X_\ell$ and vanish near $Z=\Jj\cup\partial\Sigma$. For such data the affine interpolation in \eqref{eq:lift} defines a Lipschitz function on $\R^d$.

\begin{lemma}[Density away from the junctions and the boundary of the tear]\label{lem:jump-dense}
    Assume \ref{hyp:A1} and \ref{hyp:J}, and let $Z= \Jj\cup \partial\Sigma$. For every $u\in H^1(\inter\X\smallsetminus\Sigma)$ with $\Qq(u)<\infty$ there are functions $v_n$, Lipschitz on each $\X_\ell$ and vanishing in a neighbourhood of $Z$, such that
    \[
        \norm{v_n-u}_{L^2(\mu)}^2+\Qq(v_n-u)\longrightarrow0.
    \]  
\end{lemma}

\begin{proof}
    The set $Z$ is compact.
    Indeed, any point lying in three distinct closures $\bar{\X}_\ell$ belongs to $\Jj$ if it lies in $\inter\X$, or to $\partial\Sigma$ if it lies on $\partial\X$ by \eqref{eq:two-closures}. Thus $Z$ is the union of the closed set $\partial\Sigma=\bar\Sigma\cap\partial\X$ and finitely many triple intersections $\bar{\X}_i\cap\bar{\X}_j\cap\bar{\X}_\ell$.
    By \crefpart{lem:jump-structure}{lem:jump-structure:c} and \ref{lem:jump-structure:e}, it has $\sigma$-finite $\H^{d-2}$-measure.
    
    We claim that for every integer $j\geq1$ there is $\zeta_j\in C_c^\infty(\R^d;[0,1])$ that equals one on a neighbourhood of $Z$, vanishes at distance at least $1/j$ from $Z$, and satisfies $\norm{\nabla\zeta_j}_{L^2(\R^d)}\leq1/j$.
    Since $d\geq2$ and $Z$ has $\sigma$-finite $\H^{d-2}$-measure, countable subadditivity and \cite[Section~2.6 and Theorem~2.6.16]{Ziemer:1989} show that $Z$ has zero Bessel $(1,2)$-capacity, hence zero Sobolev $H^1(\R^d)$-capacity. When $d=2$, $Z$ is countable and singletons have zero $(1,2)$-capacity.

    Fix $j\geq1$, choose $\psi\in C^\infty(\R;[0,1])$ equal to zero on $(-\infty,1/4]$ and one on $[1/2,\infty)$, and pick $\theta\in C_c^\infty(\R^d;[0,1])$ equal to one within $1/(2j)$ of $Z$ and vanishing at distance at least $1/j$ from $Z$.
    Since $Z$ is compact and has zero $H^1(\R^d)$-capacity, for every $\eps>0$ there exists $f\in C_c^\infty(\R^d)$ with $f\geq1$ on $Z$ and $\norm{f}_{H^1(\R^d)}\leq\eps$.
    Set $\zeta_j:=\theta\,(\psi\circ f)\in C_c^\infty(\R^d;[0,1])$.
    Then $\zeta_j$ equals one on the open neighbourhood of $Z$ where $\dist(\cdot,Z)<1/(2j)$ and $f>1/2$, and vanishes at distance at least $1/j$ from $Z$.
    Since $0\leq\psi(t)\leq4\abs{t}$ for all $t\in\R$, the product and chain rules give
    \[
        \norm{\nabla\zeta_j}_{L^2(\R^d)}
        \leq\norm{\psi'}_\infty\norm{\nabla f}_{L^2(\R^d)}+4\norm{\nabla\theta}_\infty\norm{f}_{L^2(\R^d)}
        \leq\qty(\norm{\psi'}_\infty+4\norm{\nabla\theta}_\infty)\eps
        \leq\frac{1}{j}
    \]
    for $\eps$ sufficiently small.

    First truncate $u$ at levels $\pm M$ to obtain $u_M$. 
    Truncation commutes with the one-sided traces, and the discarded part is a $1$-Lipschitz function of $u$. 
    Hence $\abs{[u-u_M]}\leq\abs{[u]}$. 
    Both this jump and $\nabla(u-u_M)=\1_{\{\abs{u}>M\}}\nabla u$ tend to zero almost everywhere for their respective measures. 
    Dominated convergence gives $u_M\to u$ in $L^2(\mu)$ and in the energy seminorm $\Qq^{1/2}$.
    
    For fixed $M$ the cost of removing $u_M$ near $Z$ tends to zero. 
    Indeed,
    \[
        \nabla(\zeta_j u_M)=u_M\nabla\zeta_j+\zeta_j\nabla u_M,\qquad [\zeta_j u_M]=\zeta_j[u_M]. 
    \]
    The first gradient term has $L^2$ norm at most $M/j$. 
    Since $\zeta_j\to0$ pointwise outside $Z$ and $Z$ has zero volume and zero $\H^{d-1}$-measure, the other two terms tend to zero in their respective energy integrals by dominated convergence. 
    Because $\rho H^{-1}$ is bounded, the $L^2$ bound on $u_M\nabla\zeta_j$ controls its bulk energy as well, giving $(1-\zeta_j)u_M\to u_M$ in $L^2(\mu)$ and in $\Qq^{1/2}$.
    
    It remains to approximate on each $\X_\ell$ while keeping this cutoff fixed.
    By \crefpart{lem:jump-structure}{lem:jump-structure:a}, composition with $\nabla\varphi_\ell$ and its inverse preserves $H^1$ convergence between $\inter Y_\ell$ and $\X_\ell$ \cite[Theorem~2.2.2]{Ziemer:1989}. 
    On the bounded Lipschitz domain $\inter Y_\ell$ we can extend $u_M\circ G$ to $H^1(\R^d)$ and mollify \cite[Section~4.4]{Evans:2015}. 
    Pulling these smooth functions back by $\nabla\varphi_\ell$ gives, on each $\bar{\X}_\ell$, Lipschitz functions that converge to $u_M$ in $H^1(\X_\ell)$ as the mollification scale tends to zero.
    
    Multiplying these Lipschitz approximations by $1-\zeta_j$ preserves convergence in $H^1(\X_\ell)$ for every $\ell$, now to $(1-\zeta_j)u_M$, and both the products and their limit vanish on a common open neighbourhood of $Z$.
    Outside this neighbourhood, $\Sigma$ is compact and disjoint from $Z$, so it is covered by finitely many graph cylinders from the proof of \crefpart{lem:jump-structure}{lem:jump-structure:d}. 
    On both sides of each cylinder, the trace theorem gives $L^2$ convergence of the traces \cite[Section~4.3]{Evans:2015}. 
    The weight $\rho/\abs{[\nabla\varphi]}$ is bounded by \eqref{eq:jump-normal}, so the jumps converge in the surface energy as well. 
    Choosing $M$ large, then $j$ large, and finally the mollification scale small completes the proof.
\end{proof}

\begin{lemma}[Lipschitz continuity of the affine lift]\label{lem:jump-lift-lipschitz}
    Assume \ref{hyp:A1} and \ref{hyp:J}. 
    Suppose $v$ is Lipschitz on each $\X_\ell$ and vanishes on $O\cap\X_\ell$ for every $\ell$, where $O\subset\R^d$ is an open neighbourhood of $\Jj\cup\partial\Sigma$.
    Then the lift $\tilde v$ of \eqref{eq:lift} is Lipschitz on $\R^d$.
\end{lemma}

\begin{proof}
    Write $v_\ell$ for the Lipschitz extension of $v$ to $\bar{\X}_\ell$, and recall that $G=\nabla\varphi^*$ is $\lambda^{-1}$-Lipschitz.
    We bound the lift on the parts of the target where its formula is fixed. 
    Since $\Jj\cup\partial\Sigma$ is compact, as in \Cref{lem:jump-dense}, we may choose an open set $O_0$ with $\Jj\cup\partial\Sigma\subset O_0$ and $\bar O_0\subset O$.
    On $G^{-1}(\bar O_0)$ the lift is zero. On $Y_\ell$ it is $v_\ell\circ G$, including at an endpoint of a jump segment, where \eqref{eq:lift} gives the trace from $\X_\ell$.
    The same formula holds on $G^{-1}(\partial\X\cap\bar{\X}_\ell)$.
    Indeed, a point of $\partial\X$ in two closures lies in $\partial\Sigma\subset O$ by \eqref{eq:two-closures}, and there every $v_m$ vanishes.
    
    It remains to consider the preimage $G^{-1}\qty((\bar{\X}_i\cap\bar{\X}_j)\smallsetminus O_0)$ for $i<j$, which consists of segments over $\Sigma\smallsetminus\Jj$. For a point $\b{y}$ on such a segment put $\b{x}=G(\b{y})$ and denote its endpoints by $\b{y}_i=\nabla\varphi_i(\b{x})$ and $\b{y}_j=\nabla\varphi_j(\b{x})$. The interpolation parameter is the fraction of the segment traversed,
    \begin{align*} t=\frac{\abs{\b{y}-\b{y}_i}}{\abs{\b{y}_j-\b{y}_i}},\qquad \tilde v(\b{y})=(1-t)v_i(\b{x})+t v_j(\b{x}). \end{align*}
    This formula is \eqref{eq:lift} when $\b{x}\notin O$, and both sides vanish when $\b{x}\in O$.
    Both endpoints are bounded Lipschitz functions of $\b{y}$, and their distance is bounded below by $\dist(Y_i,Y_j)>0$.
    Thus $t$ is Lipschitz on this family of segments, as is the interpolation between the bounded Lipschitz values $v_i(\b{x})$ and $v_j(\b{x})$.
    
    These pieces cover $\R^d$. 
    Each $\b{y}\in\R^d$ pulls back to $\partial\X$, to $\Sigma$, or to some $\X_\ell$, where $\b{y}$ is the unique subgradient and lies in $Y_\ell$.
    Each piece is closed by continuity of $G$ and closedness of $Y_\ell$ and of the closures $\bar{\X}_\ell$.
    
    Denote these closed pieces by $F_1,\dots,F_m$, and let $L$ be a common Lipschitz constant of $\tilde v$ on each $F_r$.
    Given $\b{y},\b{y}'\in\R^d$, parametrise the segment between them by $\b{\gamma}(s)=(1-s)\b{y}+s\b{y}'$ for $s\in[0,1]$.
    Set $s_0=0$. Given $s_j<1$, pick an index $r_j$ with $\b{\gamma}(s_j)\in F_{r_j}$ and set $s_{j+1}:=\max\set{s\in[s_j,1]:\b{\gamma}(s)\in F_{r_j}}$.
    If $s_{j+1}<1$, finiteness of the cover gives a piece $F_{r_{j+1}}$, necessarily distinct from $F_{r_0},\dots,F_{r_j}$, containing points $\b{\gamma}(s)$ with $s\downarrow s_{j+1}$, and hence containing $\b{\gamma}(s_{j+1})$ by closedness.
    Because no piece is reused, the process stops at $s_n=1$ in $n\leq m$ steps, giving
    \[
        \abs{\tilde v(\b{y}')-\tilde v(\b{y})}
        \leq\sum_{j=0}^{n-1}\abs{\tilde v(\b{\gamma}(s_{j+1}))-\tilde v(\b{\gamma}(s_j))}
        \leq L\sum_{j=0}^{n-1}\abs{\b{\gamma}(s_{j+1})-\b{\gamma}(s_j)}
        =L\abs{\b{y}'-\b{y}}. \qedhere
    \]
\end{proof}

%% file: appendices/numerical_checks.tex
\section{Numerical experiments}\label{app:numerical-checks}

This appendix collects numerical experiments illustrating \Cref{thm:main,thm:derivatives,thm:jumps}. We solve all semi-discrete optimal transport problems without entropic regularisation.

\subsection{Regular transport with a non-constant source}\label{sec:regular-experiment}

On $\X=[0,1]^2$, take $\d\mu=\rho\d\b{x}$ and
\begin{align*}
    \rho(\b{x})=1+\tfrac12\cos(2\pi x_1)\cos(2\pi x_2),
    \qquad
    \psi(\b{x})=\sin^2(\pi x_1)\sin^2(\pi x_2),
    \qquad
    \varphi_\theta(\b{x})=\tfrac12\abs{\b{x}}^2+\theta\psi(\b{x}).
\end{align*}
For $\abs{\theta}\leq 0.01$, $\varphi_\theta$ is uniformly convex and $\b{T}_\theta=\nabla\varphi_\theta$ fixes $\partial\X$. By change of variables, the target density and centred potential derivative are
\begin{align*}
    p_\theta(\b{y})=\frac{\rho(\b{x})}{\det\qty(I+\theta D^2\psi(\b{x}))},
    \quad
    \b{x}=\b{T}_\theta^{-1}(\b{y}),
    \qquad
    u=\partial_\theta\varphi_\theta-\int_{\X}\partial_\theta\varphi_\theta\d\mu=\psi-\frac{9}{32}.
\end{align*}
For the averaged observation $S(\theta)=\int_{\X}\nabla\psi\cdot\b{T}_\theta\d\mu$ and its discrete counterpart $S_N(\theta)=\int_{\X}\nabla\psi\cdot\b{T}_{N,\theta}\d\mu$, we have
\begin{align*}
    S'(\theta)=\int_{\X}\abs{\nabla\psi}^2\d\mu=\frac{3\pi^2}{8},
    \qquad
    S_N'(\theta)=-\sum_{i=1}^N u_N^i\int_{L^i}\nabla\cdot(\rho\nabla\psi)\d\b{x},
\end{align*}
where $L_N\b{u}_N=\partial_\theta\b{m}_N$ and $\bar{\b{u}}_N=0$.

At $\theta=0.007$, we integrate target masses on $n\times n$ squares for $n\in\{4,6,8,12,16,24,32,48\}$ and test three seed families: centred seeds, eight realisations of randomly perturbed seeds, and paired seeds. In the third family, we split each square's mass in proportions $1-h^2$ and $h^2$ at separation $h^2/4$ with $h=1/n$, through $n=24$, to test close seeds and tiny masses without a lower mass cutoff. Since $u\circ\b{T}_\theta^{-1}$ is smooth near $[0,1]^2$, we compare $\b{u}_N$ with the mean-zero recovery samples of \crefpart{lem:recovery}{lem:recovery:a},
\[
    \b{x}^i=\b{T}_\theta^{-1}(\b{z}^i),
    \qquad
    s_N^i=u(\b{x}^i)-\sum_{j=1}^N m^j u(\b{x}^j).
\]

\begin{figure}[!htbp]
\centering
\includegraphics[width=\textwidth]{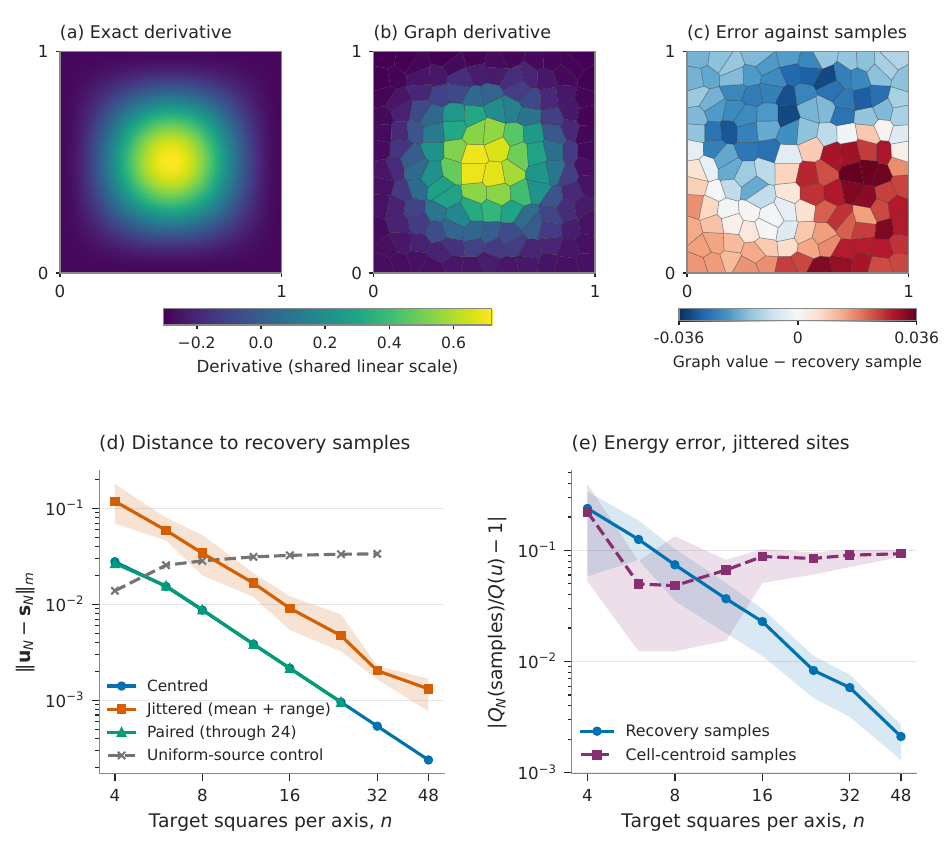}
\caption{Non-constant source density at $\theta=0.007$. (a,b) Exact and graph derivatives on a shared scale, with a perturbed $12\times 12$ Laguerre mesh in (b,c). (c) Nodal error $u_N^i-s_N^i$. (d) Nodal distance $\norm{\b{u}_N-\b{s}_N}_m$ across seed families and the $\rho\equiv 1$ control. (e) Relative energy error, with $\Qq(u)=3.667023\ldots$, on perturbed grids for recovery samples versus centroids. Perturbed curves, labelled ``jittered'', show means and full ranges over eight realisations.}
\label{fig:review-manufactured}
\end{figure}

\Cref{fig:review-manufactured} summarises the convergence across seed families. The nodal error $\norm{\b{u}_N-\b{s}_N}_m$ decays to zero for all three families, including paired seeds with tiny masses and close pairs. By contrast, a uniform-source control using $\rho\equiv 1$ in cell masses and facet weights for the same target masses, tested through $n=32$, retains a persistent bias. For centred seeds, both $\norm{I_N\b{u}_N-u}_{L^2(\mu)}$ and $\abs{S_N'-S'}$ decay cleanly, reaching $0.0117$ and $1.58\times 10^{-3}$ at $n=48$, where the piecewise-constant approximation error dominates $\norm{\b{u}_N-\b{s}_N}_m$.

On fine perturbed grids in \Cref{fig:review-manufactured}(e), evaluating $Q_N$ at unweighted source-cell centroids leaves a persistent relative energy error, while recovery samples at $\b{x}^i$ converge to $\Qq(u)$, illustrating \Cref{lem:recovery}. On regular centred grids, where cell centroids stay close to $\b{x}^i$, centroid sampling remains slightly closer to $\Qq(u)$ than sampling at $\b{x}^i$.

\FloatBarrier

\subsection{Discontinuous transport and 2D Monge--Ampère gravity}\label{sec:interface-experiment}\label{sec:mag-cosmic-web}
We first test \Cref{thm:jumps} against an exact split-rectangle solution and then provide the setup and non-linear checks for the cosmic-web illustration in \Cref{fig:intro-mag}.

\subsubsection*{Exact split-rectangle benchmark}
Let $\X=[-1,1]\times[0,1]$, $\rho=\tfrac12$, and $\varphi(\b{x})=\tfrac12\abs{\b{x}}^2+\abs{x_1}$. The map translates the left and right halves by $-\b{e}_1$ and $\b{e}_1$ onto $[-2,-1]\times[0,1]$ and $[1,2]\times[0,1]$, jumping by $2\b{e}_1$ across $\Sigma=\qty{\b{x}\in\inter\X:x_1=0}$ (cf.\ \Cref{ex:J-examples}). By \Cref{thm:jumps}, the limiting form is
\begin{align*}
    \Qq(u)=\frac12\int_{\X\smallsetminus\Sigma}\abs{\nabla u}^2\d\b{x}+\frac14\int_\Sigma[u]^2\d\H^1.
\end{align*}
For $b(\b{x})=\operatorname{sign}(x_1)$, the exact mean-zero solution and energy pairing $\Qq(u)=\langle b,u\rangle_{L^2(\mu)}$ are
\begin{equation}\label{eq:interface-exact-solution}
    u(\b{x})=\operatorname{sign}(x_1)\qty(1+\abs{x_1}-\tfrac12 x_1^2),
    \qquad
    \langle b,u\rangle_{L^2(\mu)}=\frac43,
\end{equation}
since $-\partial_1^2 u=b$ on each half with zero exterior flux and $\partial_1 u(0-)=\partial_1 u(0+)=1=[u]/2$. The odd mode $\cos(\kappa(1-x_1))$ on the right half gives the first positive eigenvalue $\kappa^2\approx 0.7402$, where $\kappa\tan\kappa=1$ and $0<\kappa<\pi/2$. By contrast, imposing global $H^1(\X)$ continuity across $\Sigma$ yields $u-\operatorname{sign}(x_1)$, energy pairing $1/3$, and first positive eigenvalue $\pi^2/4\approx 2.467$, which is more than three times larger, as noted in \Cref{sec:setting}.

We divide each target rectangle into $n\times n$ subrectangles with $n\in\{4,6,8,12,16,24,32,48,64\}$, giving $2n^2$ seeds in total. We test deterministic centred seeds in squares, together with eleven random realisations each of perturbed seeds in squares and perturbed seeds in unequal rectangles, solving $L_N\b{u}_N=M_N\b{b}_N$ with $b_N^i=\operatorname{sign}(z_1^i)$. To test an $O(h)$ interface displacement with $h=1/n$ without altering the limit, we also shift the total component masses to $(1+h)/2$ on the left and $(1-h)/2$ on the right, with mean-zero data $b_N^i=\operatorname{sign}(z_1^i)+h$.

\begin{figure}[!htbp]
\centering
\includegraphics[width=\textwidth]{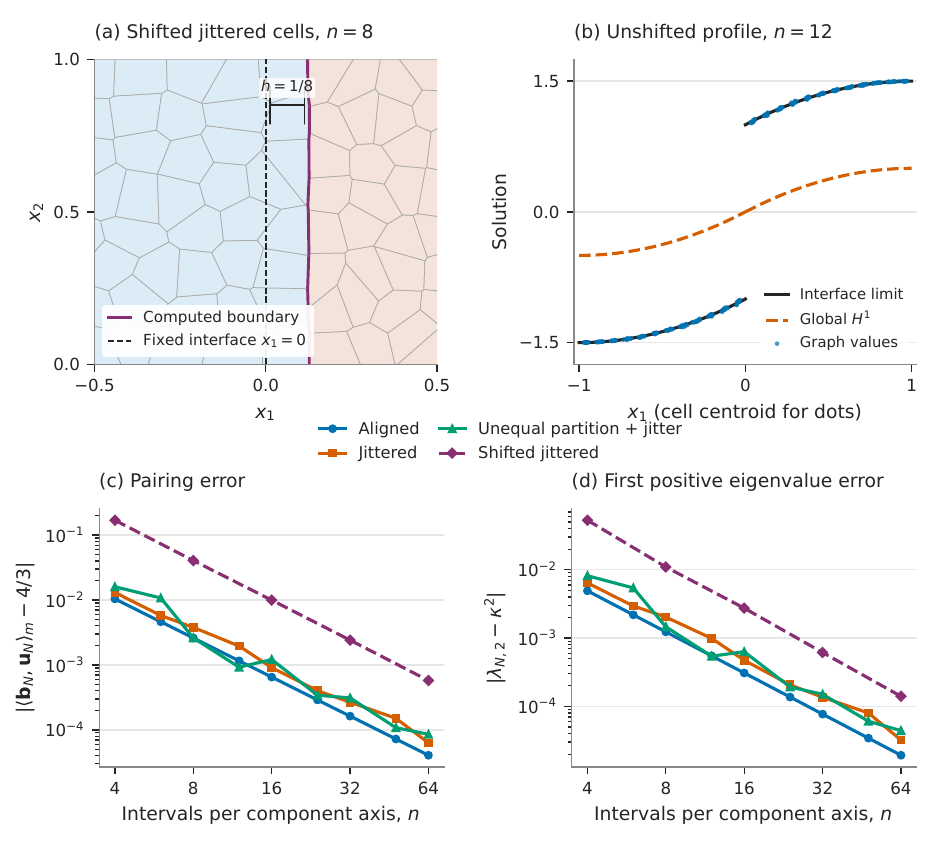}
\caption{Interface limit on irregular grids with $2n^2$ cells. (a) Shifted-mass cells at $n=8$ on the central half of $\X$, coloured by component, with the discrete interface in purple and $\Sigma$ dashed. (b) Unshifted $n=12$ profile at cell centroids versus the interface limit and global $H^1$ solution. (c,d) Errors against the exact pairing $4/3$ and eigenvalue $\kappa^2$. Curves show deterministic errors for ``Aligned'', root mean square errors over eleven realisations for ``Jittered'' and ``Unequal partition + jitter'', and one perturbed grid per $n$ for the shifted series.}
\label{fig:interface-limit}
\end{figure}

As shown in \Cref{fig:interface-limit}, even when misaligned Laguerre facets do not coincide with $\Sigma$, the discrete profile matches the discontinuous limit rather than the global $H^1$ solution, and both energy-pairing and eigenvalue errors decay across all families. Shifting the masses displaces the computed boundary by $O(h)$ in \Cref{fig:interface-limit}(a) and increases the energy-pairing and eigenvalue error constants without preventing convergence. Moving a jump of size $2$ across a strip of width $h$ at density $1/2$ contributes $2h$ to the squared $L^2(\mu)$ error, matching the slower decay observed for $\norm{I_N\b{u}_N-u}_{L^2(\mu)}$, which reaches $0.177$ at $n=64$ on the shifted grids.

\subsubsection*{Setup and checks for the 2D Monge--Ampère gravity illustration (\Cref{fig:intro-mag})}
To model the cosmic-web example in \Cref{sec:introduction}, we take $\X=[0,1]^2$ with uniform background $\d\mu=\d\b{x}$ and $N=n^2$ equal-mass galaxies $\nu_N(t)=\frac1N\sum_{i=1}^N\delta_{\b{z}^i(t)}$. Writing $\b{g}^i(t)$ for the centroid of the optimal Laguerre cell $L^i(\b{w}(t))$, the semi-discrete Monge--Ampère gravity equations \cite{Levy:2024} in logarithmic time $t\geq 0$ are
\begin{align}\label{eq:mag-eds-ode}
    \ddot{\b{z}}^i(t)+\frac12\dot{\b{z}}^i(t)=\frac32\bigl(\b{z}^i(t)-\b{g}^i(t)\bigr),
    \qquad i=1,\dots,N.
\end{align}
From cell centres $\b{q}^i$ of the uniform $n\times n$ grid, we apply a fixed smooth Zel'dovich perturbation $\b{z}^i(0)=\b{q}^i-\nabla\psi_0(\b{q}^i)$ and $\dot{\b{z}}^i(0)=-\nabla\psi_0(\b{q}^i)$, where
\[
    \psi_0(\b{x})=\sum_{3\leq\abs{\b{k}}\leq 10}c_{\b{k}}\cos(\pi k_1 x_1)\cos(\pi k_2 x_2)
\]
has independent decaying Gaussian coefficients rescaled to $\norm{\nabla\psi_0}_{L^2(\X)}=0.014$.

We integrate $52$ symplectic Euler steps with $\Delta t=0.065$, so $t\in[0,3.38]$, and reflecting walls on $\partial\X$ for $n\in\{8,12,16,20,28,40\}$. At each step we compute $\b{w}(t)$ by damped Newton iteration solving linear systems with $L_N$.

At frozen $t$, perturbing masses along $m^i(s)=m^i(1+sb^i)$ with $\bar{\b{b}}=0$ and differentiating the optimal transport cost $C_N(s)=\frac12\sum_i\int_{L^i(\b{w}(s))}\abs{\b{z}^i-\b{x}}^2\d\mu$ twice via \Cref{lem:review-discrete-derivative} gives
\begin{align}\label{eq:mag-cost-curvature}
    C_N''(0)=\langle\b{b},\b{u}_N\rangle_m=Q_N(\b{u}_N),
\end{align}
where $\b{u}_N$ is the mean-zero solution of $L_N\b{u}_N=M_N\b{b}$. Perturbations with $\norm{\b{b}}_m=1$ thus achieve maximum curvature $1/\lambda_{N,2}$ on the $\lambda_{N,2}$-eigenspace.

The evolved cosmic web lies outside \ref{hyp:J}: because the filaments form a connected support, opening voids produce tears with free ends where $\abs{[\nabla\varphi]}\to 0$ and the surface weight $\rho/\abs{[\nabla\varphi]}$ degenerates. Moreover, convergence of $\lambda_{N,2}(t)$ across $n$ involves the coupled $N$-body dynamics rather than our static theorems alone.

Even so, \Cref{fig:intro-mag} qualitatively mirrors both \Cref{thm:main}, with early-time values just below $\pi^2$, and \Cref{thm:jumps}. As voids widen and the largest seed separation $\max_{i\sim j}\abs{\b{z}^j-\b{z}^i}$ between Laguerre neighbours grows from $0.047$ to $0.440$, the cell function $I_N\b{e}_{N,2}$ jumps sharply across voids, $\lambda_{N,2}(t)$ drops further below $\pi^2$, and the curves collapse onto a common trajectory across $n$. Specifically, $\max_t\abs{\lambda_{n^2,2}(t)-\lambda_{40^2,2}(t)}$ falls from $0.131$ at $n=8$ to $0.014$ at $n=28$.

As a non-linear check at $t=3.12$ with $N=1600$, centred second differences of $C_N(\pm s)$ along $\b{b}=\b{e}_{N,k}$ at $s=10^{-3}$ match $1/\lambda_{N,k}$ to relative error $1.2\times 10^{-6}$ for $k=2,3$. Moreover, a single linearised Newton step for the mass perturbation $0.05\,M_N\b{e}_{N,2}$ reduces the $\ell^1$ cell-mass error $\tfrac12\sum_{i=1}^N\abs{\mu(L^i)-m^i}$ from $2.06\%$ to $0.047\%$.
\FloatBarrier

\subsection{Backward-in-time Bayesian density recovery}\label{sec:mag-bayesian-2d}

To illustrate \Cref{thm:derivatives} and \Cref{cor:gaussian-inference}, we consider backward-in-time Monge--Ampère--Kantorovich reconstruction \cite{Levy:2024} on large quasi-linear scales. Unlike the small-scale non-linear collapse with empty voids in \Cref{sec:interface-experiment}, both densities remain smooth and strictly positive here. Reversing the transport direction, we take $\X=[0,1]^2$ to represent the present-day volume with known non-uniform density $\d\mu=\rho(\b{x})\d\b{x}$ and $Y=[0,1]^2$ an earlier epoch with unknown smoother density $\nu_{\b{\theta}}=p_{\b{\theta}}(\b{y})\d\b{y}$.

Let $\phi_\ell(\b{y}):=c_\ell\cos(\pi k_{\ell,1}y_1)\cos(\pi k_{\ell,2}y_2)$, with $c_\ell\in\{\sqrt{2},2\}$, be the eight $L^2(Y)$-orthonormal Neumann modes ordered by $\b{k}_\ell\in\{(1,0),(0,1),(1,1),(2,0),(0,2),(2,1),(1,2),(2,2)\}$, and set
\begin{align}\label{eq:mag-2d-density}
    \rho(\b{x})=1+\sum_{\ell=1}^8 \gamma_\ell\,\phi_\ell(\b{x}),
    \qquad
    p_{\b{\theta}}(\b{y})=1+\sum_{\ell=1}^8 \theta_\ell\,\phi_\ell(\b{y}),
\end{align}
with $\b{\gamma}=(0.13,-0.11,0.14,-0.08,0.09,0.06,-0.06,0.05)^\top$, so $\rho\in[0.32,1.46]$. The cosine expansions \eqref{eq:mag-2d-density} define smooth positive densities on the torus $\R^2/(2\mathbb{Z})^2$ that are invariant under reflections across the sides of $[0,1]^2$. By uniqueness, the periodic optimal map commutes with those reflections, so it maps $[0,1]^2$ onto itself and its restriction is the Euclidean optimal map between the restricted densities. Periodic regularity \cite{CorderoErausquin1999,AmbrosioColomboDePhilippisFigalli2012} then gives \ref{hyp:R} for every $\b{\theta}\in D:=\{\b{\theta}\in\R^8:\min_Y p_{\b{\theta}}>0\}$, which suffices directly for \Cref{thm:derivatives}.

Since $\b{T}_{\b{\theta}}:\X\to Y$ maps each present-day point to its earlier position, the mass-weighted bulk flow in a survey patch $\alpha_m\in C_c^2(\inter\X)$ for $1\leq m\leq 9$ is
\[
    \b{V}_m(\b{\theta}):=\int_{\X}\alpha_m(\b{x})\bigl(\b{x}-\b{T}_{\b{\theta}}(\b{x})\bigr)\d\mu(\b{x}),
\]
which equals a $\b{\theta}$-independent constant minus $\int_{\X}\alpha_m\b{T}_{\b{\theta}}\d\mu$, whose components have the form in \Cref{lem:review-observations}. We place a $3\times 3$ grid of patches at centres $\b{c}_m=(c_{m,1},c_{m,2})\in\{0.20,0.50,0.80\}^2$ with half-width $R=0.16$ and weights
\[
    \alpha_m(\b{x})=\qty(\frac{35}{32R})^2\beta\qty(\frac{x_1-c_{m,1}}{R})\beta\qty(\frac{x_2-c_{m,2}}{R}),
    \qquad
    \beta(s):=\1_{\abs{s}<1}(1-s^2)^3,
\]
stacking $\b{V}_1(\b{\theta}),\dots,\b{V}_9(\b{\theta})$ into $18$ scalar observations $\b{V}(\b{\theta})\in\R^{18}$, with discrete patch components $\b{V}_{N,m}(\b{\theta})$.

When we linearise around the uniform prior mean $\bar{\b{\theta}}=\b{0}$, where $p_{\b{0}}\equiv 1$, the non-uniform source $\rho\neq 1$ makes $H=D^2\varphi_{\b{0}}$ spatially varying and anisotropic, so the limit operator is $-\rho^{-1}\nabla\cdot(\rho H^{-1}\nabla u)$. Note that this linearisation at $\bar{\b{\theta}}=\b{0}$ coincides with that of the globally positive exponential family $p_{\b{\theta}}\propto\exp(\sum_\ell\theta_\ell\phi_\ell)$ on $D=\R^8$.

On an $n\times n$ target grid with $N=n^2$ and analytically integrated cell masses $m^i(\b{\theta})=\int_{P_N^i}p_{\b{\theta}}\d\b{y}$, as in \Cref{rmk:review-quadrature}(a) with $m^i(\b{0})=1/N$, solving $L_N\b{u}_{N,\ell}=\partial_{\theta_\ell}\b{m}_N(\b{0})$ with $\bar{\b{u}}_{N,\ell}=0$ yields the exact discrete Jacobian
\begin{align*}
    (J_N)_{(m,k),\,\ell}=\sum_{i=1}^N u_{N,\ell}^i\int_{L^i}\partial_{x_k}\bigl(\rho(\b{x})\alpha_m(\b{x})\bigr)\d\b{x},
    \qquad k\in\{1,2\},
\end{align*}
confirmed against finite differences at $n=12$ to error $8.1\times 10^{-11}$.

We generate one noisy dataset $\b{y}_{\mathrm{obs}}=\b{V}_{N_{\mathrm{ref}}}(\b{\theta}_\star)+\b{\eta}$, with patch blocks $\b{y}_{\mathrm{obs},m}\in\R^2$, from
\[
    \b{\theta}_\star=(-0.045,0.055,-0.050,0.040,-0.035,0.032,0.030,-0.028)^\top,
\]
with $p_{\b{\theta}_\star}\in[0.71,1.33]$ and $\norm{\b{\theta}_\star}_2=0.114$, by solving the full non-linear semi-discrete optimal transport problem at $n_{\mathrm{ref}}=64$, so $N_{\mathrm{ref}}=4096$. The noiseless signal norm is $\norm{\b{V}_{N_{\mathrm{ref}}}(\b{\theta}_\star)-\b{V}_{N_{\mathrm{ref}}}(\b{0})}_2=0.0891$, and we add noise $\b{\eta}\sim\mathcal{N}(\b{0},\sigma^2 I_{18})$ with $\sigma=2.5\times 10^{-3}$, giving signal-to-noise ratio about $8.4$. Under the Gaussian prior $\b{\theta}\sim\mathcal{N}(\b{0},\tau^2 I_8)$ with $\tau=0.08$, \eqref{eq:affine-posterior} gives the linearised Gaussian approximation $\mathcal{N}(\widehat{\b{\theta}}_N,C_N)$,
\begin{align}\label{eq:mag-2d-posterior}
    C_N=\qty(\tau^{-2}I_8+\sigma^{-2}J_N^\top J_N)^{-1},
    \qquad
    \widehat{\b{\theta}}_N=\sigma^{-2}C_N J_N^\top\bigl(\b{y}_{\mathrm{obs}}-\b{V}_N(\b{0})\bigr).
\end{align}
Write $\widehat{\b{\theta}}_{\mathrm{ref}}:=\widehat{\b{\theta}}_{N_{\mathrm{ref}}}$ and $C_{\mathrm{ref}}:=C_{N_{\mathrm{ref}}}$. By $L^2(Y)$-orthonormality of $\{\phi_\ell\}$, $\norm{p_{\b{\theta}}-p_{\b{\theta}'}}_{L^2(Y)}=\norm{\b{\theta}-\b{\theta}'}_2$. As shown in \Cref{fig:mag-bayesian-2d}, the $n=48$ posterior mean reduces this error from $0.114$ to $0.0128$, comparable to the posterior root-mean-square spread $\sqrt{\tr(C_{\mathrm{ref}})}=0.0147$. Meanwhile, $\widehat{\b{\theta}}_N$ and $C_N$ converge towards the $n_{\mathrm{ref}}=64$ reference at an observed rate of roughly $O(n^{-2})$ across $n\in\{6,8,12,16,24,32,48\}$, with the steeper final drop at $n=48$ reflecting the finite-reference factor $n^{-2}-n_{\mathrm{ref}}^{-2}$.

Replacing $J_{N_{\mathrm{ref}}}$, while keeping $\b{V}_{N_{\mathrm{ref}}}(\b{0})$ fixed, with the constant-coefficient Jacobian computed at $n_{\mathrm{ref}}=64$ for $\rho\equiv 1$ and $H=I$ yields a flat-Laplacian posterior mean $\widehat{\b{\theta}}_{\mathrm{flat}}$ with persistent discrepancy $\|\widehat{\b{\theta}}_{\mathrm{flat}}-\widehat{\b{\theta}}_{\mathrm{ref}}\|_2=0.0609$ (\Cref{fig:mag-bayesian-2d-c}).

Averaged over $2000$ independent noise realisations $\b{\eta}\sim\mathcal{N}(\b{0},\sigma^2 I_{18})$ at $n_{\mathrm{ref}}=64$ for the same $\b{\theta}_\star$, the root mean square $L^2(Y)$ reconstruction error increases fourfold under this constant-coefficient approximation, from $0.0172$ to $0.0711$. The modest excess of $0.0172$ over $\sqrt{\tr(C_{\mathrm{ref}})}=0.0147$ reflects linearisation and prior-shrinkage bias from expanding at $\bar{\b{\theta}}=\b{0}$ rather than $\b{\theta}_{N,\mathrm{MAP}}$. As noted in \Cref{sec:review-inference}, \crefpart{cor:gaussian-inference}{cor:gaussian-inference:iii} controls the discretisation error of the linearised Gaussian approximation \eqref{eq:mag-2d-posterior} as $N\to\infty$, not its discrepancy from the exact non-linear posterior.

\input{figures/mag_bayesian_2d_fig}

\FloatBarrier

%% file: figures/mag_bayesian_2d_fig.tex
\begin{figure}[!htbp]
\centering
\begin{subfigure}[t]{0.295\textwidth}
  \centering
  \begin{tikzpicture}[baseline=(box.north)]
    \node[inner sep=0pt, anchor=north] (box) {\includegraphics[width=42mm,height=42mm]{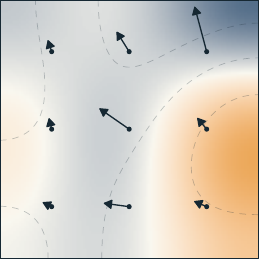}};
    \node[anchor=north, font=\scriptsize, text=magmuted] at ([yshift=-2.6mm]box.south) {$9$ patches ($18$ obs.), dashed: $\rho$};
    \path ([yshift=-9.6mm]box.south);
  \end{tikzpicture}
  \caption{Truth and bulk flows}\label{fig:mag-bayesian-2d-a}
\end{subfigure}%
\hfill
\begin{subfigure}[t]{0.295\textwidth}
  \centering
  \begin{tikzpicture}[baseline=(box.north)]
    \node[inner sep=0pt, anchor=north] (box) {\includegraphics[width=42mm,height=42mm]{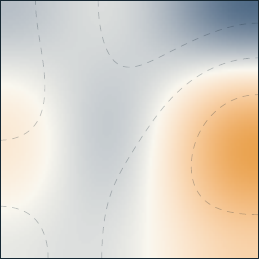}};
    \node[inner sep=0pt, anchor=north] (cb) at ([yshift=-1.7mm]box.south) {\includegraphics[width=42mm,height=2.0mm]{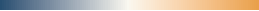}};
    \node[anchor=north west, inner sep=0pt, font=\scriptsize, text=magmuted] at ([yshift=-1.1mm]cb.south west) {$-0.36$};
    \node[anchor=north,      inner sep=0pt, font=\scriptsize, text=magmuted] at ([yshift=-1.1mm]cb.south)      {$0$};
    \node[anchor=north east, inner sep=0pt, font=\scriptsize, text=magmuted] at ([yshift=-1.1mm]cb.south east) {$+0.36$};
    \path ([yshift=-9.6mm]box.south);
  \end{tikzpicture}
  \caption{Posterior mean ($n=48$)}\label{fig:mag-bayesian-2d-b}
\end{subfigure}%
\hfill
\begin{subfigure}[t]{0.37\textwidth}
  \centering
  \begin{tikzpicture}[baseline=(ax.north)]
    \begin{loglogaxis}[
      name=ax,
      width=45mm,
      height=42mm,
      scale only axis,
      xmin=5.5, xmax=54,
      ymin=2.8e-5, ymax=2.8e-1,
      axis x line*=bottom,
      axis y line*=left,
      axis line style={magink, line width=0.6pt},
      tick align=outside,
      major tick length=2.4pt,
      minor tick num=0,
      tick style={magink, line width=0.5pt},
      tick label style={font=\scriptsize, text=magmuted},
      xtick={6, 12, 24, 48},
      xticklabels={$6$, $12$, $24$, $48$},
      ytick={1e-4, 1e-3, 1e-2, 1e-1},
      ymajorgrids=true,
      grid style={maggrid, line width=0.4pt},
      xlabel={Grid resolution $n$ (log scale)},
      xlabel style={font=\scriptsize, text=magink, yshift=1pt},
      legend pos=south west,
      legend cell align=left,
      legend style={
        draw=none,
        fill=none,
        font=\tiny,
        row sep=1pt,
        inner sep=1pt,
        at={(0.02,0.03)},
        anchor=south west,
      },
      clip=false,
    ]
      \addplot[magcool, line width=1.3pt, mark=*, mark size=1.5pt,
               mark options={fill=magcool, draw=magcool}]
        coordinates {(6,2.505111e-02) (8,3.596022e-03) (12,1.990524e-03) (16,9.121163e-04) (24,3.830359e-04) (32,1.787123e-04) (48,4.651206e-05)};
      \addlegendentry{$\|\widehat{\b{\theta}}_N-\widehat{\b{\theta}}_{\mathrm{ref}}\|_2$}

      \addplot[magwarm, line width=1.2pt, mark=triangle*, mark size=1.75pt,
               mark options={fill=white, draw=magwarm, line width=0.75pt}]
        coordinates {(6,1.665082e-01) (8,6.882403e-02) (12,2.743716e-02) (16,1.299731e-02) (24,5.327283e-03) (32,2.613827e-03) (48,6.710131e-04)};
      \addlegendentry{$\|C_N-C_{\mathrm{ref}}\|_F/\|C_{\mathrm{ref}}\|_F$}

      \addplot[magrust, dashed, line width=0.8pt, domain=5.5:54, forget plot] {6.085392e-02};
      \node[anchor=south east, font=\scriptsize, text=magrust, inner sep=1pt]
        at (axis cs:52.5, 7.2e-2) {Flat $\rho\equiv 1$, $H=I$ error};

      \addplot[maglam3, dotted, line width=0.85pt, forget plot] coordinates {(18, 1.6e-3) (44, 2.67769e-4)};
      \node[anchor=south, font=\scriptsize, text=magmuted, inner sep=1pt]
        at (axis cs:27, 1.15e-3) {$n^{-2}$};
    \end{loglogaxis}
    \path ([yshift=-9.6mm]ax.south);
  \end{tikzpicture}
  \captionsetup{margin={6mm,0mm}}
  \caption{Posterior convergence}\label{fig:mag-bayesian-2d-c}
\end{subfigure}
\caption{Backward-in-time Bayesian recovery of $p_{\b{\theta}_\star}-1$ given present-day density $\rho$, with dashed contours at $0.6,1.0,1.3$. \subref{fig:mag-bayesian-2d-a} True fluctuation and noisy bulk-flow residuals $\b{y}_{\mathrm{obs},m}-\b{V}_{N_{\mathrm{ref}},m}(\b{0})$ at the $9$ patch centres, with arrows scaled by $3.1$. \subref{fig:mag-bayesian-2d-b} Posterior mean $p_{\widehat{\b{\theta}}_N}-1$ at $n=48$, so $N=2304$, on the same scale. \subref{fig:mag-bayesian-2d-c} Convergence towards $n_{\mathrm{ref}}=64$ for $\|\widehat{\b{\theta}}_N-\widehat{\b{\theta}}_{\mathrm{ref}}\|_2$ and $\|C_N-C_{\mathrm{ref}}\|_F/\|C_{\mathrm{ref}}\|_F$, versus the constant-coefficient $\rho\equiv 1$, $H=I$ discrepancy $\|\widehat{\b{\theta}}_{\mathrm{flat}}-\widehat{\b{\theta}}_{\mathrm{ref}}\|_2$.}
\label{fig:mag-bayesian-2d}
\end{figure}
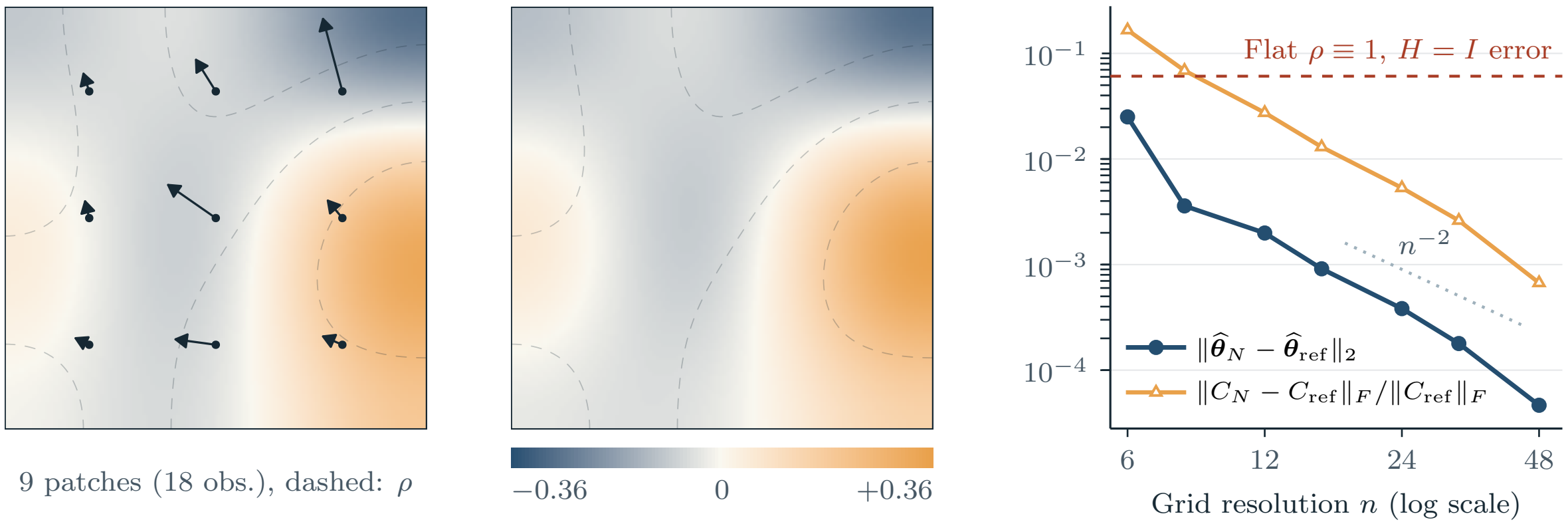